\documentclass[11pt]{article}
\usepackage{graphicx,comment} 
\usepackage{amsmath}
\usepackage{amssymb}
\usepackage{amsthm}
\usepackage{amsfonts}
\usepackage[
backend=biber,
style=alphabetic,
sorting=ynt
]{biblatex} 
\usepackage[center]{titlesec}
\usepackage[T1]{fontenc} 
\usepackage{newpxtext, newpxmath}
\usepackage[a4paper, total={6in, 9.5in}]{geometry}
\usepackage{parskip}
\usepackage[normalem]{ulem}
\usepackage{xcolor}
\usepackage{caption}
\usepackage{hyperref}
\usepackage{cleveref}
\usepackage{float}

\newtheorem{theorem}{Theorem}[section]
\newtheorem{corollary}[theorem]{Corollary}
\newtheorem{lemma}[theorem]{Lemma}
\newtheorem{proposition}[theorem]{Proposition}
\theoremstyle{definition}
\newtheorem{definition}[theorem]{Definition}
\theoremstyle{remark}
\newtheorem{remark}[theorem]{Remark}

\newcommand{\Mod}[1]{\ (\mathrm{mod}\ #1)}

\title{Certifying the maximal stretch ratio for a pair of convex cocompact Fuchsian free group representations\thanks{All four authors acknowledge support from the Texas Experimental Geometry Lab, funded by NSF DMS 1945493. A. Benda was also supported by the UT Austin Groups and Dynamics RTG, NSF DMS 1937215.}}
\author{Aaron Benda, Joseph Hummel, Kaius Noble, and Prajith Velicheti}
\date{December 1, 2026}

\usepackage[twoside]{fancyhdr}
\begin{document}

\maketitle

\begin{abstract}
    A basic way to compare two hyperbolic structures on a common surface is to compare their geodesic length functions. Thurston \cite{thurston_minimal_1986} introduced an asymmetric metric on the Teichm\"uller space of a closed surface $S$, defined in terms of the supremum of the geodesic length ratio over all closed curves. A closed curve realizing this supremum, which exists with probability one, is called a maximally stretched curve. This paper is motivated by the natural question of how to certify that a curve is maximally stretched, and hence calculate the supremal length ratio. We work in the simplified setting of convex cocompact hyperbolic structures on a surface of finite type with free fundamental group. We develop an algorithm to find and certify the maximally stretched curve, and furthermore prove that under reasonable assumptions, the algorithm will terminate. We implement the algorithm and use it to certify the maximally stretched curve in several examples. Our methods are inspired by the construction of Markov codings for geodesic flows, and are fundamentally combinatorial in nature. The approach we adopt makes extensive use of the fellow traveling property in hyperbolic geometry and a version of the Anosov closing lemma.
\end{abstract}

\tableofcontents

\section{Introduction}

Fix a surface $S$ of finite type with two hyperbolic structures, determined by discrete and faithful representations $\rho_i: \pi_1(S) \to \mathbf{PSL}_2(\mathbb{R})$, $i = 1,2$. Letting $[\pi_1 (S)]$ denote the collection of conjugacy classes in $\pi_1(S)$, each hyperbolic structure determines a length function $\ell_i : [\pi_1(S)] \to \mathbb{R}^{\geq 0}$ giving the length of the unique closed geodesic in the free homotopy class of $\gamma \in [\pi_1(S)]$. We call the quantity $\ell_2(\gamma)/\ell_1(\gamma)$ the {\it stretch ratio} for the curve $\gamma$. Define
\[
K(\rho_1, \rho_2) = \sup_{\gamma \in [\pi_1(S)] \setminus \{e\}} \frac{\ell_2(\gamma)}{\ell_1(\gamma)},
\]
the supremal stretch ratio between the two hyperbolic structures. One basic question is how to determine which (if any) curves $\gamma^\ast \in [\pi_1(S)]$ are maximally stretched, i.e. satisfy that $K = \ell_2(\gamma^\ast)/\ell_1(\gamma^\ast)$? We call such a curve an {\it optimizer}.

In the context that $S$ is closed, \cite{thurston_minimal_1986}, Thurston studies the geometry of Teichm\"uller space of $S$ via the quantity $K$ (always $>1$ here for distinct structures). There, he introduced the following asymmetric metric $d_{\text{Th}}$ on the Teichm\"uller space:
\[
d_{\text{Th}}(\rho_1, \rho_2) = \log (K(\rho_1, \rho_2)) =  \sup_{\gamma \in [\pi_1(S)] \setminus \{e\} } \log \left( \frac{\ell_2(\gamma)}{\ell_1(\gamma)} \right).
\]
Among many compelling properties, Thurston proved that with probability one, this supremum is in fact a maximum, and in this case is always achieved by a simple closed curve (or a union of disjoint ones). Even when there are no maximum-realizing group elements, optimizers may nevertheless be understood as geodesic laminations (unions/limits of sequences of geodesics), and are sometimes referred to as the {\it stretch locus}. This metric has been carefully studied by others (\cite{pan_geometry_2023}, \cite{gueritaud_maximally_2017}, \cite{dumas_coarse_2020}, \cite{bar-natan_geodesic_2023}, \cite{choi_comparison_2007}) and generalized to new settings (\cite{kassel_2009}, \cite{gueritaud_maximally_2017}, \cite{carvajales_thurstons_2024}, \cite{shi_thurstons_2026}, \cite{saglam_thurstons_2024}, \cite{sapir_extension_2023}).

When $S$ is of finite type (rather than closed), much less is known about the structure of optimizers. One immediate difference is that $K$ can be $< 1$, which never happens for closed surfaces. Kassel \cite{kassel_2009} generalizes some of Thurston's work to include the case where $S$ is of finite type and $\rho_1, \rho_2$ are {\it convex cocompact} representations. Further, Gu\'eritaud and Kassel \cite{gueritaud_maximally_2017} consider the case of {\it geometrically finite} representations into $\text{Isom}^+(\mathbb{H}^n)$. In that context, they prove that when $K > 1$, the stretch locus is once again a geodesic lamination. On the other hand, their work provides less understanding when $K < 1$. Another mysterious situation is when the target group is instead a higher-rank semisimple Lie group (e.g. $\mathbf{SL}_n(\mathbb{R})$ for $n \geq 3$) with a choice of length function, and the representations are {\it Anosov}, as developed in \cite{carvajales_thurstons_2024}.

Here, we work in the setting of convex cocompact representations for surfaces of finite type, with free fundamental group. We produce an algorithm to systematically determine and verify optimizers in this setting. Importantly, the structure theory developed by Thurston and Gu\'eritaud-Kassel for the stretch locus plays no role in our work. This enables us to probe the structure of optimizers when $K<1$. We also have work in progress towards developing a similar algorithm in more general (Anosov/higher-rank) settings, in which there is no known structure for optimizers.

\subsection{Connections and Background}

While our motivation and presentation is geometric in nature, there is a purely dynamical angle on this question. Locating our desired optimzer curves may be understood as a problem in the area of {\it ergodic optimization} (\cite{bochi_ergodic_2018}, \cite{jenkinson_ergodic_2019}), using the language of {\it geodesic currents}. Our methods are also directly inspired by a classical construction for {\it Markov codings} of geodesic flows, introduced and studied by Series (\cite{series_symbolic_1981}, \cite{series_geometrical_1986}). Under this lens, optimizers are periodic orbits in a symbolic system which maximize the value of ergodic sums for a particular observable. We use a symbolic coding and do almost all of our work on the symbolic side.

In the context of this paper, we only consider surfaces $S$ of finite type with $\chi(S) < 0$ and $\pi_1(S) \cong \mathbb{F}_n$, the free group on $n$ generators (e.g. $S^2$ with $n+1$ punctures or boundary components). The methods herein only handle free groups; our approach is considerably more challenging to carry out in cases where $\pi_1(S)$ has nontrivial relations. Future work (in progress) will handle some such cases.

In this situation, we develop an algorithm to locate and verify which curve is the optimizer. We find a finite condition which certifies that a given curve is in fact an optimizer. We furthermore establish (under a necessary but mild assumption) that our algorithm to check this condition will terminate. In principle, the algorithm is a partial function, but in practice we find it typically halts (and does so in very reasonable time).

The fellow traveling property is the key idea in hyperbolic geometry which enables us to find a finite condition like this. Roughly speaking, our strategy is to collect all (pointed, oriented) closed geodesics on the surface into a finite number of boxes (based on combinatorics) within which any two geodesics travel exponentially closely to one another for some definite distance. We then argue all at once about the infinite collection by considering the most extreme possible scenario within each given box, and develop appropriate bounds.

There is one main obstruction we encounter, though: if $\gamma$ is the optimizer, we can construct words where the length ratio is arbitrarily close to that of $\gamma$ by taking high powers of $\gamma$ and then slightly deviating. To remedy this situation, another key input is a version of the Anosov closing lemma. This lemma allows us to perform a surgery argument effectively decomposing a curve into two pieces we can then argue about separately at the cost of incurring some small error.

\subsection{Formal Statements and Results}

Fix two convex cocompact representations $\rho_1, \rho_2: \pi_1(S) \to \mathbf{PSL}_2(\mathbb{R})$ (these are {\it Fuchsian} representations, i.e. discrete and faithful, which have no parabolics in the image), and write $\boldsymbol{\rho} = \rho_1 \times \rho_2$. Suppose $u \in \pi_1(S)$ is a candidate optimizer, and define the function $\beta_u: \pi_1(S) \to \mathbb{R}$ by
\[
\beta_u(z) = \begin{bmatrix} \log \Lambda(\rho_1 (z)) \\ \log \Lambda(\rho_2 (z)) \end{bmatrix} \cdot \begin{bmatrix} -\log \Lambda(\rho_2 (u)) \\ \log \Lambda(\rho_1 (u)) \end{bmatrix} = \boldsymbol{\lambda}(\boldsymbol{\rho}(z)) \cdot \boldsymbol{\lambda}(\boldsymbol{\rho}(u))^{\perp},
\]
where $\Lambda( \cdot)$ denotes the absolute value of the eigenvalue of largest modulus (geometrically, $2 \log \Lambda( \rho_i(\cdot)) = \ell_i(\cdot)$ gives the length of the corresponding closed geodesic in the hyperbolic structure $\rho_i$), and $\boldsymbol{\lambda}( \cdot )$ is the {\it Jordan projection} $(\mathbf{PSL}_2(\mathbb{R}))^2 \to \mathbb{R}^2$ yielding this vector of logs of top eigenvalues. $\beta_u$ measures the signed orthogonal distance of the Jordan projection of $z$ to that of $u$. The element $u$ is indeed an optimizer precisely when $\beta_u(z) \leq 0$ for every $z \in \pi_1(S)$ (\Cref{C(u)=optimizers}).

Once we have a guess $u$ for the optimizer in hand, we are concerned with approximating the function $\beta = \beta_u$ and demonstrating that it must take only nonpositive values. Most of the paper is devoted to bounding/accurately approximating $\beta$ by computing approximate lengths of geodesic segments through fundamental domains in the universal cover.

We define a function $\beta^G_{u,k}: \pi_1(S) \to \mathbb{R}$ which dominates $\beta_u$ (roughly speaking, this is done by stringing together worst-case local approximations on every finite window, using only information from subwords of length $k$; see \Cref{betaG def}). We also define a function $\Xi: \pi_1(S) \to \mathbb{Z}^{\geq 0}$ (\Cref{function Xi def}) which counts the number of times it may be necessary to perform the surgery argument using the closing lemma (\Cref{extended-preprocessing-closing-lemma}), and a constant incurred error $\beta^{\epsilon, u}$ (\Cref{betaU def}) from performing the surgery each time.

With this notation fixed, our condition can be phrased as simply checking that
\[
\beta^G_{u,k}(f) + \Xi(f) \cdot \beta^{\epsilon, u} < 0,
\]
for all finite words $f$ of a given length which do not see the supposed optimizer as a repeated subword in too lengthy a contiguous string.

One small annoyance is that in $\mathbb{F}_n$, given one optimizer, there are a few ways to produce other equivalent ones (namely by taking inverses, cyclic permutations, or powers). We call $\Omega(u)$ the set of "variants" of $u$, i.e. all words in $\mathbb{F}_n$ which are equivalent to $u$ in this sense.

Our main theorems are as follows (see \Cref{main-theorem}, \Cref{main-converse} for precise statements).

\begin{theorem}[Optimizer Certification]
    Suppose $\rho_1, \rho_2: \mathbb{F}_n \to \mathbf{PSL}_2(\mathbb{R})$ are convex cocompact. Fix $u \in \mathbb{F}_n$ and $k,m \in \mathbb{Z}^+$. There is a finite set of words $\digamma_u(k,m)$ (all of length $k + m - 1$, see \Cref{digamma}) so that if for any $f \in \digamma_u(k,m)$, we have
    \[
    \beta^G_{u,k}(f) + \Xi(f) \cdot \beta^{\epsilon, u} < 0,
    \]
    then $\Omega(u)$ is exactly the collection of optimizing group elements for the pair $(\rho_1, \rho_2)$.
\end{theorem}

One may wonder whether it is practically possible to check the given finite condition. We prove that there is an algorithm which will (under an assumption we believe is mild) eventually verify the condition to be satisfied and terminate in finite time. We also provide sample computations where the condition is indeed checked (see the \hyperref[sec:Appendix]{appendix}).

\begin{theorem}[Condition Verification]
    Suppose $\rho_1, \rho_2: \mathbb{F}_n \to \mathbf{PSL}_2(\mathbb{R})$ are convex cocompact and that there is some $\delta > 0$ so that for any $\gamma \in \mathbb{F}_n$, $\beta(\gamma) = 0$ or $\beta(\gamma) < - \delta$. There is an algorithm (necessarily terminating in finite time) which identifies $u \in \mathbb{F}_n$, and $k, m \in \mathbb{Z}^+$ (and therefore the set $\digamma_u(k,m)$) such that for any $f \in \digamma_u(k,m)$, we indeed do have
    \[
    \beta^G_{u,k}(f) + \Xi(f) \cdot \beta^{\epsilon, u} < 0.
    \]
\end{theorem}

\begin{figure}[ht!]
    \centering
    \includegraphics[width=0.5\textwidth]{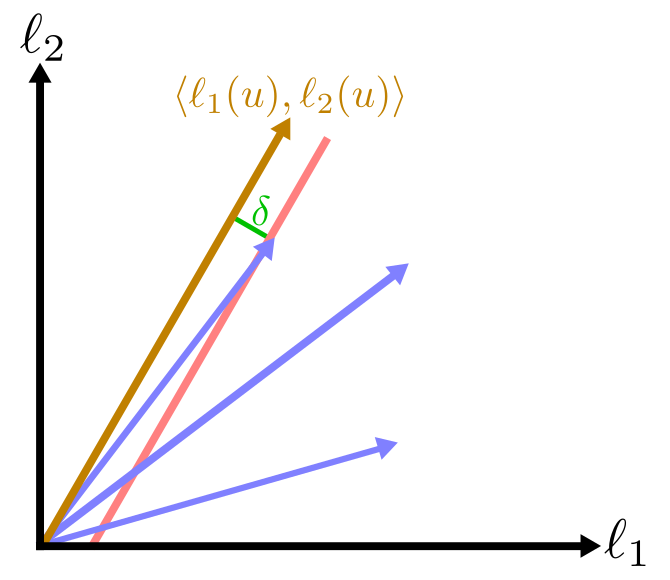}
    \caption{Delta gap visualized}
    \label{delta gap}
\end{figure}

The condition that $\beta(\gamma) = 0$ or $\beta(\gamma) < - \delta$ for any $\gamma \in \pi_1(S)$ amounts to asserting the existence of an additive $\delta$ gap in the boundary of the associated Jordan projection (\Cref{delta gap}). It is important to note that our algorithm will succeed exactly when this condition is satisfied. Though we do not formally prove this, it seems no total algorithm exists; if there is no optimizer or if there are sequences of group elements with $\beta$ always negative but tending to $0$, it seems unlikely a finite condition to verify those situations exists. We also note Thurston proves that when $S$ is closed, this condition is generically satisfied. It seems likely that this is also generically true in our situation (for a pair of convex cocompact representations $(\rho_1, \rho_2)$), particularly when the stretch ratio is $>1$, but we do not prove this.

The primary difficulty and interest in these results is that {\it a priori}, it requires verifying an infinite number of inequalities to check that a given curve indeed realizes the maximal stretch ratio. Our conditions, however, provide a finite list of computations which suffice to guarantee the optimal ratio is attained by a particular curve.

{\bf Acknowledgement:} This project was completed as part of the Texas Experimental Geometry Lab at the University of Texas at Austin. The authors would like to thank Jeffrey Danciger for his guidance throughout the project and Toby Aldape for many helpful discussions.

{\bf AI statement:} No AI was used to aid in the completion of the mathematics in this project. All the proofs and writing are entirely human made. Claude and ChatGPT were used sparingly to perform literature searches related to this work.

\section{Background and Setup}

Here, we collect basic facts about hyperbolic geometry, Teichm\"uller space, Thurston's asymmetric metric, and fundamental domains for geometric group actions in our context. The content in the next few subsections should be largely familiar to experts; anyone with a basic background in hyperbolic structures on surfaces can safely skip to \autoref{sec:Thurston}. The end of this section concludes with some key observations about geodesics passing through fundamental domains, and underpins the combinatorial nature of our approach. For more thorough treatments of these topics, see \cite{lee_introduction_2018}, \cite{katok_introduction_1995}, \cite{goldman_geometric_2022}, \cite{ratcliffe_foundations_2019}, \cite{canary_anosov_2025}.

\subsection{Hyperbolic Geometry}

The hyperbolic plane $\mathbb{H}^2$ is (up to isometry) the unique simply connected, complete Riemannian 2-manifold of constant curvature $-1$. At times, we will refer to the following three models for the hyperbolic plane: the upper half-plane model, the Poincar\'e disk model, and the projective model (also known as the Beltrami-Klein model).

\textbf{The Upper Half Plane Model}: let $\mathcal{U} = \{ z = x+iy \in \mathbb{C} \mid \Im(z) = y > 0 \}$, and equip $\mathcal{U}$ with the Riemannian metric $g_1 = \frac{1}{y^2} (dx^2 + dy^2)$. We call $(\mathcal{U},g_1)$ the upper half plane. In this model, one can readily check that $\text{Isom}^+(\mathcal{U}) = \mathbf{PSL}_2(\mathbb{R})$, where the action $\mathbf{PSL}_2(\mathbb{R}) \curvearrowright \mathcal{U}$ is given by M\"obius transformations,
\[
\begin{pmatrix}a&b\\c&d\end{pmatrix} \cdot z = \frac{az+b}{cz+d}.
\]
This action is transitive, and point stabilizers are $\text{stab}(z) \cong \mathbf{SO}(2)$; therefore we have $\mathcal{U} \cong \mathbf{PSL}_2(\mathbb{R})/\mathbf{SO}(2)$ (in other words, $\mathcal{U}$ is the {\it symmetric space} for the Lie group $\mathbf{PSL}_2(\mathbb{R})$). Let $T^1\mathcal{U}$ denote the unit tangent bundle of $\mathcal{U}$, and in fact the action $\mathbf{PSL}_2(\mathbb{R}) \curvearrowright T^1 \mathcal{U}$ is free and transitive, hence there is an identification $\mathbf{PSL}_2(\mathbb{R}) \cong T^1 \mathcal{U}$ via the map $A \mapsto A \cdot (i,i)$.

The unparameterized geodesics in $\mathcal{U}$ are arcs of Euclidean circles intersecting $\{ y=0 \}$ perpendicularly, or vertical lines. Let $\mathcal{G}(\mathcal{U}) = \{ \gamma: \mathbb{R} \to \mathcal{U} \mid \gamma \text{ is a unit speed geodesic} \}$, and there is an identification $\mathcal{G}(\mathcal{U}) \cong T^1 \mathcal{U}$ via the map $\gamma \mapsto (\gamma(0), \dot \gamma(0))$.

\textbf{The Poincar\'e Disk Model}: let $\mathcal{D} = \{ z = x+iy \in \mathbb{C} \mid  \Vert z \Vert = \sqrt{x^2 + y^2} < 1\}$, and equip $\mathcal{D}$ with the Riemannian metric $g_2 = \frac{4}{1-\Vert z \Vert^2} (dx^2 + dy^2)$. We call $(\mathcal{D}, g_2)$ the (Poincar\'e) disk model. The Cayley transformation $z \mapsto \frac{z-i}{z+i}$ defines a map $\mathcal{U} \to \mathcal{D}$ which is an isometry. In this model, unparameterized geodesics are again arcs of Euclidean circles intersecting the boundary $\Vert z \Vert = 1$ perpendicularly, and diameters of the disk. Many pictures throughout the paper will be in this model, as it is conformal and nice to draw compactly.

\textbf{The Projective (Beltrami-Klein) model}: the underlying space for the projective model is $\mathcal{D}$, just as for the Poincar\'e disk, but we now equip it with a different metric. Define the diffeomorphism $f: \mathcal{D} \to \mathcal{D}$ by $z \mapsto \frac{ 1 }{1 + \sqrt{ 1 - \Vert z \Vert^2}} z$. The pullback of $g_2$ under $f$ yields $g_3 := f_\ast g_2$, and defines a Riemannian metric on $\mathcal{D}$. We call $(\mathcal{D}, g_3)$ the projective model. By construction, $f$ defines an isometry $f: (\mathcal{D}, g_3) \to (\mathcal{D}, g_2)$. In this model, unparameterized geodesics are Euclidean lines, enabling some easier computations for the computer. The downside for visualizations is that this model is not conformal, unlike the other two.

Throughout the paper, by abuse of notation, we use $\mathbb{H}^2$ to refer to any of the above models, and we consider $\text{Isom}^+(\mathbb{H}^2) = \mathbf{PSL}_2(\mathbb{R})$.

\textbf{The boundary and limit sets}: The boundary of $\mathbb{H}^2$, denoted $\partial \mathbb{H}^2$, is by definition the collection of asymptotic geodesic rays in $\mathbb{H}^2$. Formally, one writes
\[
\partial \mathbb{H}^2 = \{ c: [0, \infty) \to \mathbb{H}^2 \mid c \text{ a local isometry} \} / \sim, \; \text{ where } c \sim c' \text{ if } \sup_{t \in [0, \infty)} d(c(t), c'(t)) < \infty.
\]
Topologically, $\partial \mathbb{H}^2$ is a circle. In the Poincar\'e or Beltrami-Klein models, we have $\partial \mathbb{H}^2 \cong \partial \mathcal{D} = S^1 \subseteq \mathbb{C}$. Given a group $\Gamma \leqslant \mathbf{PSL}_2(\mathbb{R})$, its {\it limit set} $\Lambda( \Gamma)$ is the set of accumulation points in $\partial \mathbb{H}^2$ for orbits of the action $\Gamma \curvearrowright \mathbb{H}^2$. In our context, all limit sets are Cantor sets (as they are identified with the boundary of a free group), and all geodesics are asymptotic to some point in the relevant limit set.

\subsection{Hyperbolic Surfaces and Fricke-Teichm\"uller Space}

A {\it hyperbolic metric} on a manifold $M$ is a Riemannian metric $g$ of constant sectional curvature $-1$. A surface endowed with a hyperbolic metric is called a {\it hyperbolic surface}. Suppose $\Gamma \leqslant \mathbf{PSL}_2(\mathbb{R})$ is a discrete group of isometries acting freely on $\mathbb{H}^2$; the quotient $S' = \mathbb{H}^2 / \Gamma$ is a surface which inherits a hyperbolic metric from $\mathbb{H}^2$ via the quotient map, and has $\pi_1(S') \cong \Gamma$. For a surface $S$ of a fixed topological type, to build a hyperbolic surface diffeomorphic to $S$, it therefore suffices to provide a faithful representation $\rho: \pi_1(S) \to \mathbf{PSL}_2 (\mathbb{R})$ with discrete image. For surfaces $S$ with $\chi(S)  \geq 0$, such representations cannot exist (by the Gauss-Bonnet Theorem), but if $\chi(S) < 0$, indeed they do (by the Uniformization Theorem).

Let $S$ be a surface. Suppose $X$ is a hyperbolic surface, with $S \cong X$. A {\it marked hyperbolic structure} $(X,f)$ on $S$ is a particular diffeomorphism $f: S \to X$; such a diffeomorphism endows $S$ with a hyperbolic metric by pulling back from $X$. Two marked hyperbolic structures $(X_1, f_1)$ and $(X_2, f_2)$ are equivalent (denoted with $\sim$) if there is an isometry $h: X_2 \to X_1$ such that the map $f_2^{-1} \circ h \circ f_1: S \to S$ is isotopic (or, equivalently, homotopic) to the identity (in other words, this map is a representative of the trivial {\it mapping class} of $S$).

The {\it Fricke-Teichm\"uller space} of a surface $S$ is the deformation space of isotopy classes of hyperbolic metrics on $S$. We will provide two different definitions, which often coincide. Using the more convenient language of marked hyperbolic structures, define
\[
\mathcal{T}(S) = \{ (X,f) \mid f: S \to X \text{ a marked hyperbolic structure} \} / \sim,
\]
and we call $\mathcal{T}(S)$ the {\it Teichm\"uller space} of $S$. 

Now let $\Gamma$ be a finitely generated {\it hyperbolic group} (e.g. the fundamental group of a hyperbolic surface). A representation $\rho: \Gamma \to \mathbf{PSL}_2(\mathbb{R})$ which is discrete and faithful is called {\it Fuchsian}. We are interested in restricting to cases when we can naturally associate a compact hyperbolic surface to such a representation. For this reason, we must insist the representations $\rho$ we consider are furthermore {\it convex cocompact}, meaning that the surface $\text{CH}(\Lambda(\rho(\Gamma)))/\rho(\Gamma)$ (the quotient of the convex hull of the limit set, which is called the {\it convex core} of the surface $\mathbb{H}^2 / \rho(\Gamma)$) is compact. There are many equivalent conditions for a Fuchsian representation to be convex cocompact (for instance that there are no parabolics in the image, or that the orbit map is a quasi-isometry; see \cite{canary_anosov_2025}). When $\Gamma$ is the fundamental group of a closed surface, any Fuchsian representation is automatically convex cocompact.

We call the space
\[
CC(\Gamma) = \{ \rho: \Gamma \to \mathbf{PSL}_2(\mathbb{R}) \mid \rho \text{ is convex cocompact} \} / \mathbf{PSL}_2 (\mathbb{R}),
\]
the {\it Fricke space} of $\Gamma$ (where the quotient is under the action $\mathbf{PSL}_2(\mathbb{R}) \curvearrowright \text{Hom}(\Gamma, \mathbf{PSL}_2(\mathbb{R}))$ by conjugation). Throughout the paper, we are concerned with convex cocompact representations of the group $\Gamma = \mathbb{F}_n$, the free group on $n$ generators (called {\it Schottky groups}, \cite{maskit_characterization_1967}). Abusing notation, we sometimes write $\rho \in CC(\pi_1(S))$ and talk about fixed representations $\rho$ as being in the Fricke space when in reality we are referring to the equivalence class $[\rho]$.

For arbitrary $S$, $\Gamma$, the spaces $\mathcal{T}(S)$ and $CC(\Gamma)$ have their own topologies. In the case that $S$ is closed (with genus $g$) and $\Gamma = \pi_1(S)$, there is a homeomorphism
\[
\mathcal{T}(S) \cong CC(\pi_1(S)) \cong \mathbb{R}^{6g-6}.
\]
Historically, Fricke was the first to study the Teichm\"uller space of closed surfaces from this point of view, as a subset (in that case, connected component) of $\text{Hom}(\pi_1(S), \mathbf{PSL}_2(\mathbb{R}))/ \mathbf{PSL}_2(\mathbb{R})$, hence the naming convention.

In the language of $(G,X)$-{\it structures}, a marked hyperbolic structure on a compact surface $S$ is precisely a $(\mathbf{PSL}_2(\mathbb{R}), \mathbb{H}^2)$ structure, and a choice $\rho: \pi_1(S) \to \mathbf{PSL}_2(\mathbb{R})$ of the corresponding class of representations $[\rho] \in CC(\pi_1(S))$, is called a {\it holonomy representation} for this structure (in general, these are only well-defined up to conjugation in $G$). In particular, of note is the fact that a choice of holonomy representation $\rho: \pi_1(S) \to \mathbf{PSL}_2(\mathbb{R})$ yields a $\rho$-equivariant {\it developing map} $\text{dev}: \tilde{S} \to \mathbb{H}^2$, which in the context of this paper is an embedding. Changing the representative $\rho' \in [\rho]$ by conjugation corresponds to changing the developing map $\text{dev}$ by post-composition with a global isometry. For more details on $(G,X)$-structures, see the book \cite{goldman_geometric_2022}.

\subsection{Length Functions on Hyperbolic Surfaces}

Let $S$ be a compact surface with $\chi(S)<0$, and let $\gamma \in \pi_1(S)$. In the presence of a hyperbolic metric $g$ on $S$, there is a unique geodesic representative in the free homotopy class of $\gamma$, so long as $\gamma \neq \text{id} \in \pi_1(S)$. We define the quantity $\ell_g(\gamma)$ to be the length of the geodesic representative representative curve $\gamma_g \in [\gamma]$. We call $\ell_g: \pi_1(S) \to \mathbb{R}^{\geq 0}$ the {\it length function} for the metric $g$, and note that $\ell_g(\gamma) = 0 \iff \gamma = \text{id} \in \pi_1(S)$.

Now fix a convex cocompact representation $\rho: \pi_1(S) \to \mathbf{PSL}_2(\mathbb{R})$ and some element $\gamma \in \pi_1(S)$; let $\Lambda(\rho(\gamma))$ denote the eigenvalue of largest absolute value for the matrix $\rho(\gamma)$. The {\it translation length} of $\rho(\gamma)$ is defined by
\[
\ell_\rho(\gamma) = \inf \{d(x, \rho(\gamma) \cdot x) \mid x \in \mathbb{H}^2 \} = 2 \log( \Lambda(\rho(\gamma))),
\]
and is readily seen to be the same as the length $\ell_g(\gamma)$, where $g$ is the induced hyperbolic metric in the quotient $S \cong \mathbb{H}^2/\rho(\pi_1(S))$; we call $\ell_{\rho}: \pi_1(S) \to \mathbb{R}^{\geq 0}$ the {\it length function} for the representation $\rho$. If $\rho, \rho'$ are two convex cocompact representations, $\ell_\rho \equiv \ell_{\rho}'$ if and only if $\rho, \rho'$ are conjugate; thus the parameters of these functions are really points in $CC(\pi_1(S))$. Also, note that the infinimum in the above expression is actually a minimum, and the collection of points $x \in \mathbb{H}^2$ obtaining this mimimum form an unparameterized geodesic in $\mathbb{H}^2$; this geodesic is called the {\it axis of} $\rho(\gamma)$, denoted by $\text{axis}(\rho(\gamma))$.

This passing back and forth between convex cocompact representations and their geometric interpretation will be important for us. In particular, while we may define the quantity of interest purely algebraically in terms of eigenvalues of elements under fixed representations, we will analyze the problem through the lens of studying lengths of geodesic segments in the hyperbolic plane.

\subsection{Thurston's Asymmetric Metric and Optimizers}
\label{sec:Thurston}

Below, we define the central object of study for this paper: {\it Thurston's asymmetric metric}, denoted by $d_{\text{Th}}$. We collect a few important facts about this object and formally state the main question we seek to address in this paper. We roughly follow \cite{gueritaud_maximally_2017}.

The idea behind this metric is a natural one: given two hyperbolic structures on a fixed surface $S$, how do lengths of geodesic curves in one structure compare to the corresponding lengths in the other? The specific quantity we are interested in to define this notion of distance between hyperbolic structures is the supremum of the ratio of these lengths in the two structures. See a precise definition below.

\begin{definition}[Thurston's Asymmetric Metric]
    Let $S$ be a compact surface with $\chi(S) < 0$. Let $\rho_1, \rho_2 \in CC(\pi_1(S))$ be arbitrary, and set $\ell_1 := \ell_{\rho_1}, \ell_2 := \ell_{\rho_2}$. {\it Thurston's asymmetric metric} on $CC(\pi_1(S))$ is the map $d_{\text{Th}}: CC(\pi_1(S)) \times CC(\pi_1(S)) \to \mathbb{R}$ defined by
    \[
    d_{\text{Th}}(\rho_1, \rho_2) = \log \left( \sup_{\gamma \in [\pi_1(S)] \setminus \{e\}} \frac{\ell_2(\gamma)}{\ell_1(\gamma)} \right) = \log \left( \sup_{\gamma \in [\pi_1(S)] \setminus \{e\}} \frac{\Lambda(\rho_2(\gamma))}{\Lambda(\rho_1(\gamma))} \right).
    \]
\end{definition}

\begin{remark}
    In \cite{thurston_minimal_1986}, Thurston showed that when $S$ is a closed surface, the map $d_{\text{Th}}: \mathcal{T}(S) \times \mathcal{T}(S) \to \mathbb{R}$ has all the properties of a metric, except for that it is not symmetric. In particular, we have $d_{\text{Th}}( \rho_1, \rho_2) \geq 0$ with equality exactly when $\rho_1 = \rho_2 \in CC(\pi_1(S))$, and that $d_{\text{Th}}(\rho_1, \rho_2) \leq d_{\text{Th}}(\rho_1, \rho') + d_{\text{Th}}(\rho', \rho_2)$. However, in the case that $S$ is not closed, it is possible that $d_{\text{Th}}( \rho_1, \rho_2) < 0$ (meaning for all $\gamma \in \pi_1(S)$, $\ell_1(\gamma) > \ell_2(\gamma)$); this issue may be fixed via renormalizing by the relevant entropies, as is carried out in \cite{carvajales_thurstons_2024}, but this is not necessary in the current context.
\end{remark}

Thurston remarkably demonstrated that almost surely, there are curves $\gamma_\ast \in \pi_1(S)$ with
\[
\log\left( \frac{\ell_2(\gamma_\ast)}{\ell_1(\gamma_\ast)} \right) = d_{\text{Th}}(\rho_1, \rho_2).
\]
To find such a curve, it suffices to maximize the stretch/length ratio. That is, we are concerned with finding $\gamma_\ast \in \pi_1(S)$ for which
\[
\frac{\ell_2(\gamma_\ast)}{\ell_1(\gamma_\ast)} = \sup_{\gamma \in \pi_1(S)} \frac{\ell_2(\gamma)}{\ell_1(\gamma)}.
\]
We call any $\gamma_\ast \in \pi_1(S)$ satisfying the above an {\it optimizer} for the ordered pair $(\rho_1, \rho_2)$. Note that if $\gamma_\ast$ satisfies the above, then so too will $\gamma_\ast^r$, for any $r \in \mathbb{Z} \setminus \{0 \}$.

Any other words corresponding the same periodic orbit for the geodesic flow on the surface will also yield optimizers; this includes cyclic permutations of a given word in $\mathbb{F}_n$.

\subsection{Fundamental Domains in the Universal Cover}

Suppose $(\text{dev}, \rho)$ is a development/holonomy pair for a hyperbolic structure on a surface $S$, with $ \rho(\pi_1(S)) = \Gamma \leqslant \mathbf{PSL}_2(\mathbb{R})$. If $X \subseteq \mathbb{H}^2$, let $\partial X$ denote its boundary and $X^\circ = X \setminus \partial X$ be its interior. A {\it fundamental domain} for the action $\Gamma \curvearrowright \mathbb{H}^2$ is a connected, closed subset $X \subseteq \text{dev}(\tilde S) \subseteq \mathbb{H}^2$ for which the following holds:
\begin{enumerate}
    \item $\Gamma \cdot X = \text{dev}(\tilde S)$;
    \item $\partial X$ is a finite union of geodesic segments;
    \item $(\gamma \cdot X^\circ) \cap X = \emptyset$ for any $\gamma \neq \text{id} \in \Gamma$.
\end{enumerate}

Given a representation $\rho \in CC(\mathbb{F}_n)$, we describe how to construct a fundamental domain for the action $\rho(\mathbb{F}_n) = \Gamma \curvearrowright \mathbb{H}^2$. {\bf Note that the procedure here is not at all canonical; different fundamental domains may influence the time it takes our algorithm to terminate.} We use {\it Dirichlet domains}. Pick a point $o \in \text{dev}(\tilde S)$, and for each $\gamma \in \Gamma$, define the half-space $H_\gamma = \{ p \in \text{dev}(\tilde S) \mid d(p,o) \leq d(p, \gamma \cdot o)\}$. Note each $H_\gamma$ is a closed, connected set with geodesic boundary, and contains the point $o$. Then $D = \cap_{\gamma \in \Gamma} H_\gamma$ is a closed subset satisfying the conditions to be a fundamental domain for the action $\Gamma \curvearrowright \mathbb{H}^2$. We call a {\it wall} of $D$ one of the geodesic segments in $\partial D \cap (\gamma \cdot \partial D)$ for some $\gamma$ (in Figure \ref{dirichlet}, the red and blue geodesic segments are walls, while purple geodesics are lifts of the boundary component).

Thus, the action $\pi_1(S)\curvearrowright\mathbb{H}^2$ by $\rho$ takes fundamental domains to fundamental domains and walls to other walls. For a closed hyperbolic surface of genus $g \geq 2$, Dirichlet domains are hyperbolic $4g$-gons which tile $\mathbb{H}^2$, where opposite sides of a given polygon are identified according to the action of $\pi_1(S)$. In the case of a one holed torus with geodesic boundary, the fundamental domains are hyperbolic octagons, and they tile $\text{dev}(\tilde{S}) \subseteq \mathbb{H}^2$; in Figure \ref{dirichlet}, the white region is the convex core, and the gray portion $\mathbb{H}^2 \setminus \text{dev}(\tilde{S})$ is outside of it.

\begin{center}
    \begin{minipage}{0.45\textwidth}
        \includegraphics[width=\textwidth]{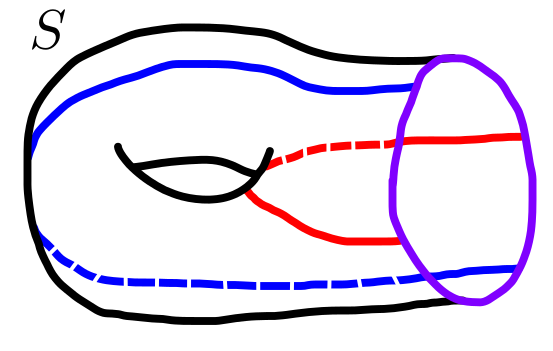}
        \captionof{figure}{$S$, a genus one surface with one geodesic boundary component}
        \label{punctured torus}
    \end{minipage}
    \hspace{32pt}
    \begin{minipage}{0.45\textwidth}
        \includegraphics[width=\textwidth]{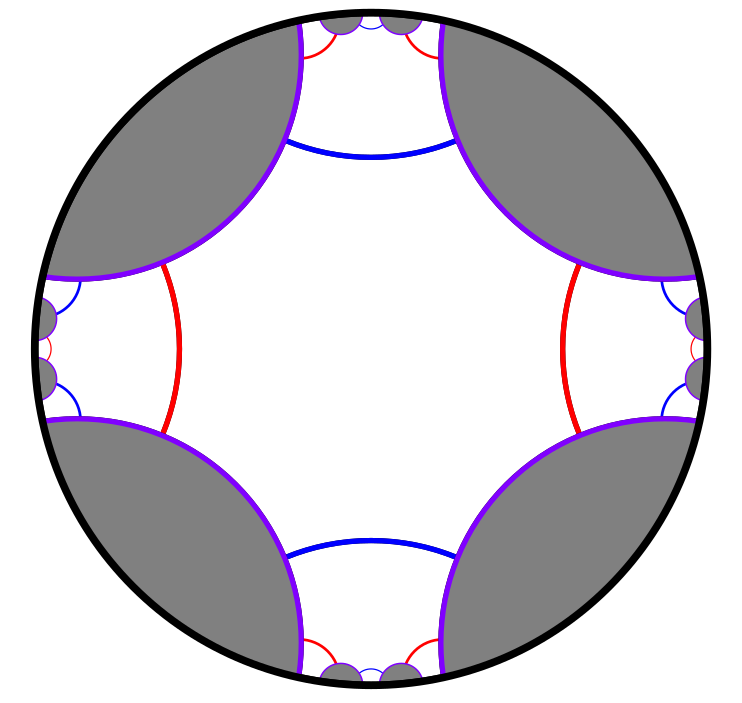}
        \captionof{figure}{$\text{dev}(\tilde{S})$, with Dirichlet domains}
        \label{dirichlet}
    \end{minipage}
\end{center}

Throughout the paper, for simplicity, when we give accompanying pictures or example calculations, we will use $\mathbb{F}_2 = \langle a, b \rangle$, and set $A: = a^{-1}$ and $B := b^{-1}$, respectively.

\subsection{Correspondence between Geodesics, Walls, and Words}

Here, we outline a fundamentally important correspondence to this work: geodesics on a hyperbolic $S$ with $\pi_1(S) \cong \mathbb{F}_n$ correspond to bi-infinite sequences of walls for fundamental domains in the universal cover, which in turn correspond to bi-infinite sequences in the (symmetric) generators of $\mathbb{F}_n$. We utilize this correspondence frequently and implicitly, often using words in $\mathbb{F}_n$ to refer to sequences of walls and to geodesics passing through those walls. What we describe below may be thought of as a {\it Markov coding} for the geodesic flow on the surfaces we consider. We follow the work of Series \cite{series_geometrical_1986}.

\begin{center}
    \begin{minipage}{0.42\textwidth}
        \includegraphics[width=\textwidth]{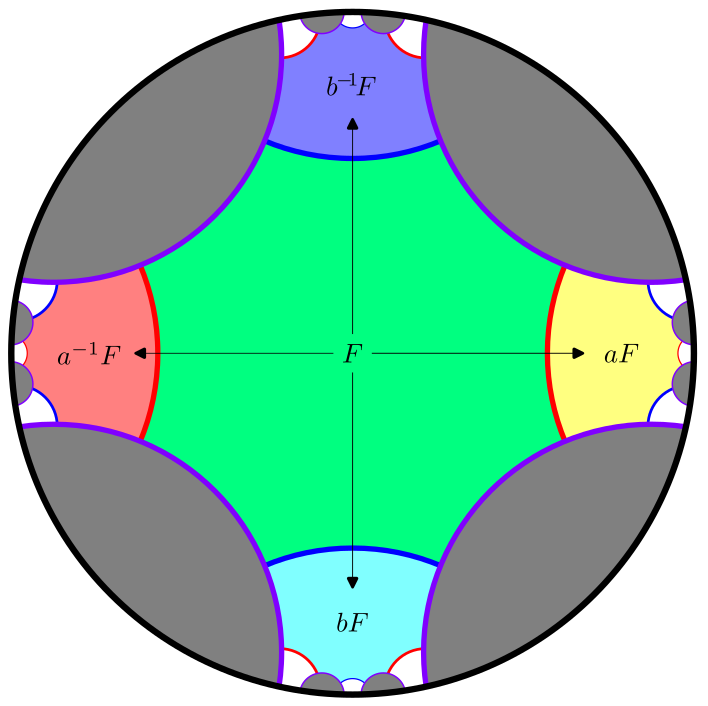}{}
        \captionof{figure}{Action of $\pi_1(S) \cong \mathbb{F}_2$}   
    \end{minipage}
    \hspace{32pt}
    \begin{minipage}{0.45\textwidth}
        \includegraphics[width=\textwidth]{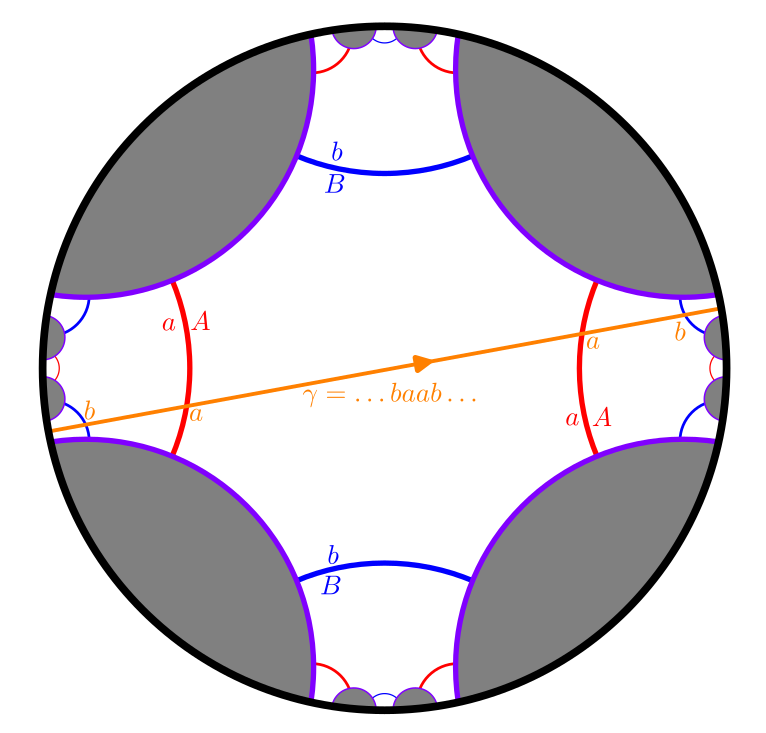}
        \captionof{figure}{Example geodesic to word}
        \label{wall letter}
    \end{minipage}
\end{center}

First, we outline the correspondence between words in the generators (and inverses) of $\mathbb{F}_n = \langle w_1, \dots, w_n \rangle$ and (transversely oriented) sequences of walls. For a fixed Dirichlet domain $D$, $\partial D$ is a union of $2n$ geodesic segments. For each $i$, $\rho(w_i)$ maps exactly one wall of the domain $D$ to another. Set $\partial_i = \partial H_{\rho(w_i)} \cap D$ and $\partial_i' = \partial H_{\rho(w_i^{-1})} \cap D$. Then $\rho(w_i) \cdot \partial_i' = \partial_i$ and $\rho(w_i^{-1}) \cdot \partial_i = \partial_i'$. Note that there is a unique wall in the intersection $D \cap \rho(w_i) D$; this wall receives the label $\partial_i$ from $D$, but the label $\partial_i'$ from $\rho(w_i) D$; the perceived label depends on which side of the wall you are on, i.e. whether you look from $D$ or $\rho(w_i)D$. Thus, each wall {\it with transverse orientation} corresponds to a unique member of the set $\{ w_1, ..., w_n, w_1^{-1}, ..., w_n^{-1} \}$. In Figure \ref{wall letter}, this is demonstrated with the appropriate letter on each side of a given wall.

Now, given a parameterized geodesic on the hyperbolic surface $S$ we produce a corresponding bi-infinite word in the letters $\{ w_1, ..., w_n, w_1^{-1}, ..., w_n^{-1} \}$: given a geodesic $\gamma$ on $S$, choose a lift $\tilde{\gamma}$ to $\tilde S$, and record the bi-infinite sequence of walls the geodesic passes through (transversely) under the geodesic flow; as the walls recorded with transverse orientation are in correspondence with elements of $\{ w_1, ..., w_n, w_1^{-1}, ..., w_n^{-1} \}$, we are done. The point $\tilde \gamma(0)$ on the geodesic determines a "center" of the bi-infinite sequence of letters. Note that a choice of different lift of a geodesic does not change the associated sequence of letters. Performing the geodesic flow for a certain amount of time shifts the bi-infinite sequence.

Time reversing the parametrization of the geodesic just amounts to instead taking the inverses of the original corresponding letters in sequence (and doing so in reverse order); in other words, giving the inverse bi-infinite word. Furthermore note that closed geodesics correspond precisely to the periodic bi-infinite words.

\section{Approach}
\label{sec:Approach}

For the rest of this section, let $S$ be a path-connected surface whose fundamental group $\pi_1 (S)$ is isomorphic to the free group on finitely many generators, and let $\rho : \pi_1(S) \to \mathbf{PSL}_2(\mathbb{R})$ be a convex cocompact representation. 

Since there are infinitely many reduced bi-infinite periodic words, a computational approach cannot find, in finite time, the lengths of all geodesics corresponding to these words. Thus, the motivation of the approach is to do computations on words of a fixed length, and use these smaller words to derive information about reduced bi-infinite periodic words of arbitrarily large period. The following proposition is a key fact about hyperbolic geometry which motivates our entire approach.

In words, geodesics that remain {\it uniformly} close over some interval in fact actually must travel {\it exponentially} closely together in the middle part of that interval. The longer a pair of geodesics remain within a fixed distance of one another, the closer and longer their close pass must be. Similar statements appear elsewhere (\cite{cantat_normal_2013}, lemma 3.1; \cite{kahn_good_2015}, lemma 5.1; \cite{buser_quantifying_2018}, lemma 3.9).

\begin{proposition}[Fellow Traveling Property]
    \label{fellow-traveling-property}
    Fix $L,C > 0$. Let $\gamma \subseteq \mathbb{H}^2$ be an (unparametrized) geodesic segment of length $L$, and let $\gamma_1, \gamma_2 \in \mathbb{H}^2$ be its endpoints. Suppose $\eta_1, \eta_2 \in \mathbb{H}^2$ such that $d(\gamma_i, \eta_i) \leq C$, and let $\eta \subseteq \mathbb{H}^2$ be the (unparametrized) geodesic segment joining $\eta_1$ and $\eta_2$. Fix $\gamma^\ast \in \gamma$ such that $d(\gamma^\ast, \gamma_i) \geq L/4$. Then there is some point $\eta^\ast \in \eta$ such that
    \[
    d(\gamma^\ast, \eta^\ast) \leq A e^{-L/4},
    \]
    where $A$ is a constant (dependent only on $C$).
\end{proposition}

\begin{figure}[ht!]
    \centering
    \includegraphics[width=0.8\textwidth]{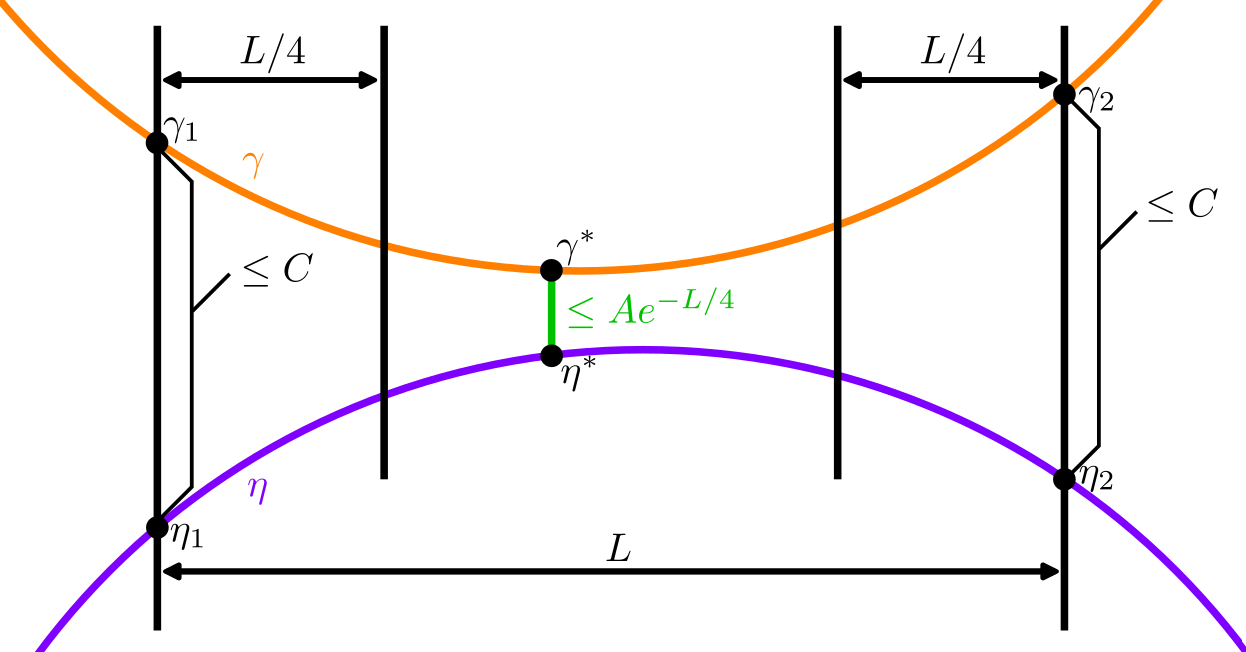}
    \caption{Fellow Traveling Property visualized}
    \label{fig:Fellow Traveling Proporty}
\end{figure}

\begin{proof}({\it Sketch})
    Extend $\gamma, \eta$ to geodesic lines. There are three possibilities: they are ultraparallel, they intersect, or they are asymptotic. If they are ultraparallel, there is a unique perpendicular bisecting segment, and one can use it to form a Saccheri quadrilateral, then use the formula $\sinh(s/2) = \cosh(l) \sinh(b/2)$, where $s,l,b$ are the summit, leg, and base lengths. If they intersect, use the hyperbolic law of cosines. If they are asymptotic, use the horospherical parametrization; work in $\mathcal{U}$, and a direct calculation for lengths of horizontal line segments at variable height $y$ proves the result (e.g. as done in \cite{katok_introduction_1995}).
\end{proof}

For a fixed closed geodesic $\gamma$ in $S$, each portion of a lift $\tilde{\gamma}$ of $\gamma$ contained in a particular fundamental domain has a length, and the sum of all lengths is the total length of $\gamma$. We then have the local problem of computing the length of the portion of a geodesic crossing one fundamental domain, and we use a method of approximation. For example, consider a reduced bi-infinite periodic word 
\begin{align*}
    w := \cdots w_{-3} w_{-2} w_{-1} w_0 w_1 w_2 w_3 w_4 \cdots.
\end{align*}
Let $\gamma(w)$ be the geodesic in $S$ associated with $w$ in $\rho$. Let $\ell_w$ be the length of the portion of $\gamma(w)$ between the walls in $S$ associated with $w_0$ and $w_1$. Now consider the set $U$ of reduced bi-infinite words of the form
\begin{align*}
    \cdots *** w_{-1} w_0 w_1 w_2 *** \cdots,
\end{align*}
where the asterisks denote arbitrary letters such that the bi-infinite word is reduced. For any $u \in U$, let $\ell_u$ be the length of $\gamma(u)$ between the walls in $S$ associated with $w_0$ and $w_1$, and define $L := \{\ell_u : u \in U\}$. Since $w \in U$,
\begin{align*}
    \inf L \leq \ell_w \leq \sup L,
\end{align*}
so we can approximate $\ell_w$ via $\inf L$ and $\sup L$. Moreover, consider the set $U'$ of reduced bi-infinite words of the form
\begin{align*}
    \cdots *** w_{-2} w_{-1} w_0 w_1 w_2 w_{3} *** \cdots,
\end{align*}
and define $L'$ analogously. In particular, $U' \subset U$, so $L' \subset L$. Then
\begin{align*}
    \inf L \leq \inf L' \leq \ell_w \leq \sup L' \leq \sup L,
\end{align*}
so $L'$ provides an approximation of $\ell_w$ at least as precise as $L$. 

In fact, by the fellow traveling property, as we linearly increase the size of the word that we require to be common to both $w$ and all elements of $U$ (for instance, the ``common word'' is $w_{-2} w_{-1} w_0 w_1 w_2 w_{3}$ in the latter case), our approximation becomes better by an exponential factor.

Thus, the set of ``common words'' of a fixed length and the associated set of ranges $L$ can be used to approximate the length of the geodesic corresponding to a bi-infinite periodic word with arbitrarily long period. In particular, the groups we consider are finitely generated, so the number of common words of a fixed length is finite. In the next section, these words will be referred to as \textit{preprocessed words}, since they are to be explicitly considered by an implementation. In the following sections, we demonstrate how computational results on preprocessed words can certify whether a particular set of words are the optimizers of the length ratio.

\section{Key Definitions and Tools}

For the rest of this paper, let $S$ be a connected, oriented surface of finite type with $\pi_1 (S)$ a free group on finitely many generators. Let $\rho_1 : \pi_1(S) \to \mathbf{PSL}_2(\mathbb{R})$ and $\rho_2 : \pi_1(S) \to \mathbf{PSL}_2(\mathbb{R})$ be convex cocompact; i.e. $\rho_1$ and $\rho_2$ are injective homomorphisms with discrete images that contain no parabolic elements. Pick generators for $\pi_1 (S)$, and let $X$ be the set of these generators along with their inverses. Whenever anything in this paper is defined as a word, it is implicit that its letters are in $X$.

\subsection{Initial Definitions}

For any integers $i, j$ and any word $x := x_0 \cdots x_{k - 1}$ with letters in $X$, let $x_{[i, j]}$ denote the word
\[
    x_{i \Mod{k}} \cdots x_{j \Mod{k}}.
\]
Let $W$ be the set of all \textit{cyclically reduced} words; that is, all reduced words whose cyclic permutations are all reduced. 

For any $w \in W$, let $\gamma_1 (w)$ and $\gamma_2 (w)$ denote the unique (closed) geodesics in $S$ associated with $w$ in $\rho_1$ and $\rho_2$, respectively. For any $w \in W$, let $\ell_1 (w)$ and $\ell_2 (w)$ denote the lengths of $\gamma_1 (w)$ and $\gamma_2 (w)$, respectively.

For any $w \in W$ and any positive integer $k$,
\begin{align*}
    \frac{\ell_2 (w)}{\ell_1 (w)} = \frac{\ell_2 (w^k)}{\ell_1 (w^k)}.
\end{align*}
In fact, $w^{-1}$, any cyclic permutation of $w$, and any cyclic permutation of $w^{-1}$ also have the same length ratio as $w$, which motivates the following definition.

\begin{definition}[Variants]
    \label{primitive variants}
    For any $w \in W$ of length $n$, define the set of \textit{primitive variants} of $w$ by
    \begin{align*}
        C(w) := \{(w_{[i, i + n - 1]})^{\pm 1} \mid i \in \{0, \dots, n - 1\}\}.
    \end{align*}
    \label{variants}
    Similarly, for any $w \in W$ of length $n$, define the set of \textit{variants} of $w$ by
    \begin{align*}
        \Omega(w) := \{(w'_{[i, i + n - 1]})^{p} \mid i \in \{0, \dots, n - 1\}, \ p\neq0\},
    \end{align*}
    where $(w')^k=w$ such that $k\in\mathbb{N}$ is maximal.
\end{definition}

Our goal involves certifying that a word in $W$ achieves the supremum in Thurston's asymmetric metric, which motivates the following terminology.

\begin{definition}[Optimizer]
    A word $u \in W$ is an \textit{optimizer} if
    \[
        \frac{\ell_2(u)}{\ell_1(u)} = \sup_{w\in W} \frac{\ell_2(w)}{\ell_1(w)}.
    \]
\end{definition}

Note that if $u \in W$ is an optimizer, any $v \in \Omega(u)$ is also an optimizer.

A key part of the approach is looking at the portion of a lift of a geodesic contained in a particular fundamental domain.

\begin{definition}[Crossing]
    Let $w := w_0 \cdots w_{k - 1} \in W$. The \textit{$i$-th crossing of $w$} (in representation $r \in \{1, 2\}$) is the segment of $\tilde{\gamma}_r(w)$ within the fundamental domain bounded by $w_{i \pmod k}$ and $w_{i + 1 \pmod k}$, where $\tilde{\gamma}_r(w)$ is a lift of $\gamma_r (w)$. If $k$ is even, the \textit{central crossing of $w$} is the $\left(\frac{k}{2} - 1\right)$-th crossing of $w$.
\end{definition} 

\begin{figure}[ht!]
    \centering
    \includegraphics[width=0.6\textwidth]{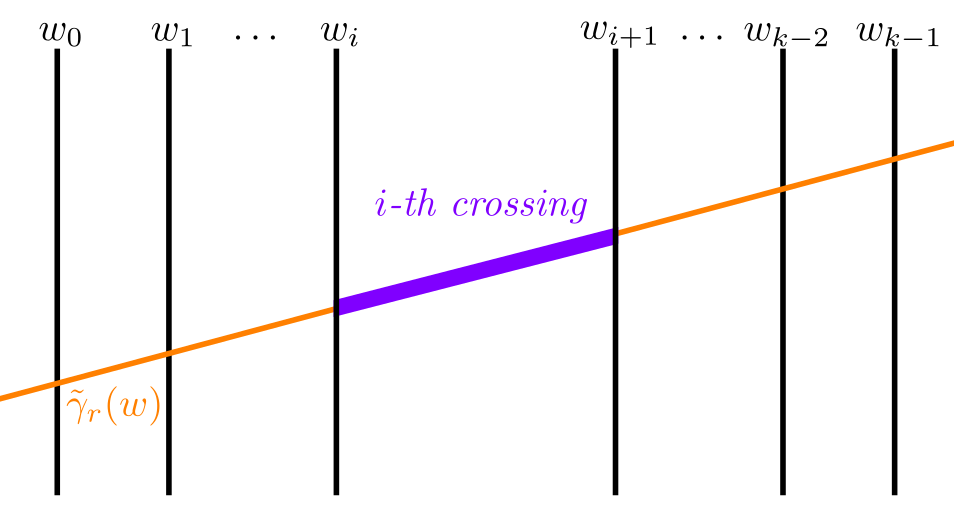}
    \caption{Crossing visualized}
    \label{fig:Example Crossing}
\end{figure}

\begin{definition}[Length of a Crossing]
    Let $w \in W$. For $r \in \{1, 2\}$, define $\ell_r (w, i)$ to be the length of the $i$-th crossing of $w$ in representation $r$, and define $\ell_r^C (w)$ to be the length of the central crossing of $w$ in representation $r$.
\end{definition}

The search space $W$ is an infinite set, but we would like to construct an algorithm that can verify whether a set of words is the set of optimizers in finite time. We use \textit{preprocessed words} to address this issue.

\begin{definition}[Preprocessed Word]
    Let $n$ be an even positive integer. A \textit{preprocessed word of length $n$} is a reduced word of length $n$. Let $P(n)$ denote the set of preprocessed words of length $n$.
\end{definition}

We can collect all words that contain a given preprocessed word as a subword. This collection of words corresponds to a set of geodesics, for which we can find the minimum and maximum of the set of lengths of their central crossings.

\begin{definition}[Approximation Interval]
    Let $n$ be an even positive integer, and let $p \in P(n)$. Let $W_p \subset W$ be the set of all words in $W$ such that $p$ is their central subword; that is, cyclically reduced words of the form
    \[
        w_1\dots w_kpw_{k+1}\dots w_{2k},
    \]
    where the $w_i$ are letters in $X$. For each $p \in P(n)$ and $r \in \{1, 2\}$, define the interval
    \[
        L_r (p) := \left[\inf_{w \in W_p} \ell_r^C (w), \ \sup_{w \in W_p} \ell_r^C (w)\right] \subset \mathbb{R}.
    \]
\end{definition}

We can use this definition to approximate geodesics within particular fundamental domains using the corresponding preprocessed word.

\begin{remark}
    Locally, it is entirely conceivable that some geodesic segments are more stretched than the optimizer. However, these curves must later venture to other regions of the surface in which they are less stretched than the optimizer. We therefore must develop a systematic way of combining these geodesic segments (while respecting the group combinatorics) to see that every other word is eventually outperformed by the optimizer, using only the approximate intervals we compute for each preprocessed word. The following definition is designed to handle this.
\end{remark}

\begin{definition}[Grouping]
    Let $m$ and $n$ be positive integers with $n$ even. A $(m, n)$-\textit{grouping} is a reduced word of length $m+n-1$. Let $G(m, n)$ denote the set of $(m, n)$-groupings.
\end{definition}

\begin{figure}[ht!]
    \centering
    \includegraphics[width=0.6\textwidth]{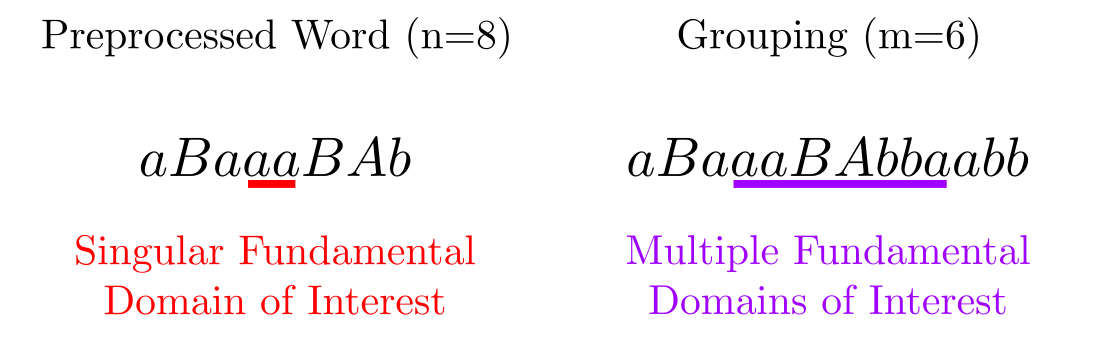}
    \caption{Example grouping}
    \label{fig:Example Crossing}
\end{figure}

Conceptually, this definition is so we may use multiple (in particular $m$) preprocessed words positioned next to each other to approximate the middle $m$ crossings of the word. As sets, $P(n) = G(1, n)$ for any even positive integer $n$. Unlike preprocessed words, however, groupings are also defined for all positive integers $m$, rather than just even positive integers.

\subsection{The Function $\beta$}

For the rest of this section, let $m$ and $n$ be positive integers with $n$ even, and let $u \in W$ be a guess for the optimizer. In what follows, we aim to construct conditions on $u$ that, if true, imply that $\Omega(u)$ (see \Cref{variants}) is the set of all optimizers.

\begin{definition}[Beta]
    \label{beta-definition}
    For each $z \in W$, define 
    \[
        \beta(z) := \begin{bmatrix}\ell_1 (z)\\\ell_2 (z)\end{bmatrix} \cdot \begin{bmatrix}-\ell_2 (u)\\\ell_1 (u)\end{bmatrix}.
    \]
\end{definition}

Conceptually, $\beta(z)$ is used to measure how far $z$ is from being an optimizer. Since the optimizer should have the greatest length ratio, it will have the greatest slope when graphed using its lengths in representations 1 and 2 as the $x$ and $y$ axes, respectively. The above definition of $\beta$ will give us the perpendicular distance from a word $z$ graphed in this setting, and the guessed optimizer, as seen in the image below.

\begin{figure}[ht!]
    \centering
    \includegraphics[width=0.4\textwidth]{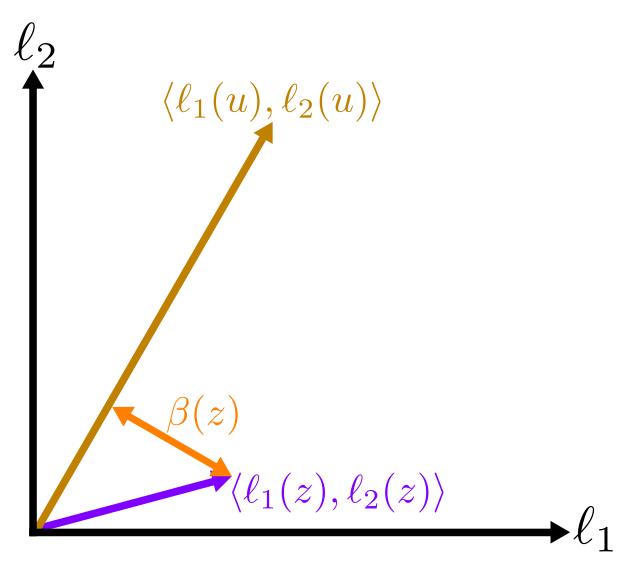}
    \caption{Vector visualization of Beta function}
    \label{fig:Example Crossing}
\end{figure}

The above definition is motivated by the following lemma.

\begin{lemma}
    \label{C(u)=optimizers}
    The set of all optimizers is $\Omega(u)$ if and only if $\beta (z) < 0$ for all $z \in W - \Omega(u)$.
\end{lemma}

\begin{proof} 
    We begin with the reverse direction. For any $z \in W - \Omega(u)$,
    \begin{align*}
        0 &> \beta (z) \\
        &= \begin{bmatrix}\ell_1 (z)\\\ell_2 (z)\end{bmatrix} \cdot \begin{bmatrix}-\ell_2 (u)\\\ell_1 (u)\end{bmatrix} \\
        &= \ell_1 (z) \cdot (-\ell_2 (u)) + \ell_2 (z) \cdot \ell_1 (u),
    \end{align*}
    so
    \begin{align*}
        \ell_1 (z) \cdot \ell_2 (u) &> \ell_2 (z) \cdot \ell_1 (u) \\
        \frac{\ell_2 (u)}{\ell_1 (u)} &> \frac{\ell_2 (z)}{\ell_1 (z)}.
    \end{align*}
    Then
    \[
        \frac{\ell_2 (u)}{\ell_1 (u)} \geq \sup_{w\in W} \frac{\ell_2(w)}{\ell_1(w)}.
    \]
    Note that all the steps above are reversible, so we conclude the forwards direction as well.
\end{proof}

In practice, a computational approach cannot compute $\beta (w)$ for all $w$ in the infinite set $W$. The consistent theme throughout the next several definitions is defining quantities analogous to $\beta(z)$ that an implementation could compute in finite time. These analogous quantities are labeled with superscripts, whose implied meanings are listed below.
\begin{center}
    • P (preprocessed word) \qquad
    • W (word in $W$) \qquad
    • G (grouping)
\end{center}
To motivate the preprocessed case, let $p \in P(n)$, and let $w \in W$ contain $p$ as a subword. Consider the crossing of $w$ associated with the center of $p$, and let $i$ be the index associated with this crossing. Then
\begin{align*}
    \ell_1(w, i) \in L_1(p) \text{ and } \ell_2(w, i) \in L_2(p),
\end{align*}
so
\[
    \frac{\ell_2(w, i)}{\ell_1(w, i)} \leq \frac{\max(L_2 (p))}{\min(L_1 (p))}.
\]
This motivates a definition analogous to $\beta$ for preprocessed words, which indicates the degree to which a preprocessed word ``loses'' to a candidate optimizer on a particular crossing.

\begin{definition}
    For each $p \in P(n)$, define 
    \[
        V^P (p) := \begin{bmatrix}\min(L_1 (p))\\\max(L_2 (p))\end{bmatrix}
    \]
    and
    \[
        \beta^P(p) := V^P (p) \cdot \begin{bmatrix}-\ell_2 (u)\\\ell_1 (u)\end{bmatrix}.
    \]
\end{definition}

Using preprocessed words, we can extend this definition to words in $W$ and groupings.

\begin{figure}[ht!]
    \centering
    \includegraphics[width=0.4\textwidth]{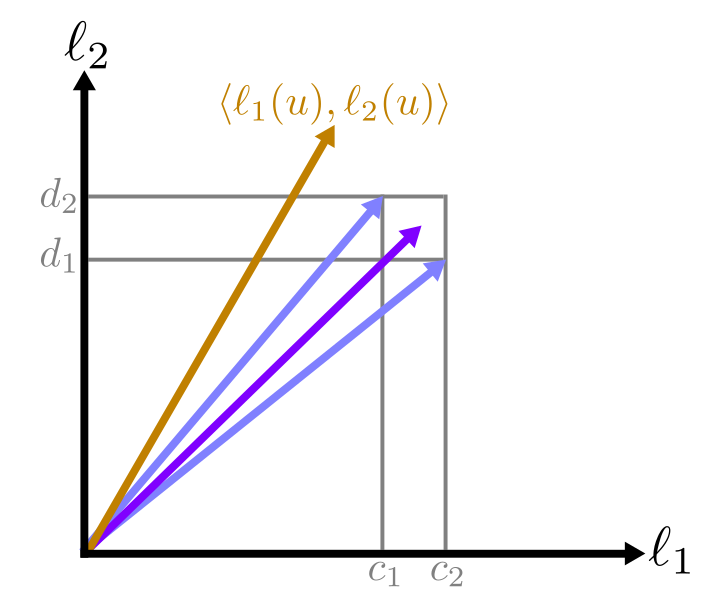}
    \caption{Possible range of length ratio vectors. $[c_1, c_2]$ and $[d_1,d_2]$ are the length ranges in representation 1 and 2 respectively.}
\end{figure}

\begin{definition}
    \label{betaG def}
    For each $w := w_0 \dots w_{k - 1} \in W$ and $g := g_0 \dots g_{m + n - 2} \in G(m, n)$, define
    \begin{alignat*}{2}
        V^W (w) &:= \sum_{i=0}^{k - 1} V^P (w_{[i,i+n-1]}) \qquad
        V^G (g) &&:= \sum_{i=0}^{m - 1} V^P (g_{[i,i+n-1]}) \\
        \beta^W(w) &:= \sum_{i=0}^{k - 1} \beta^P(w_{[i,i+n-1]}) \qquad
        \beta^G(g) &&:= \sum_{i=0}^{m-1}\beta^P(g_{[i,i+n-1]})
    \end{alignat*}
\end{definition}

\begin{figure}[ht!]
    \centering
    \includegraphics[width=0.8\textwidth]{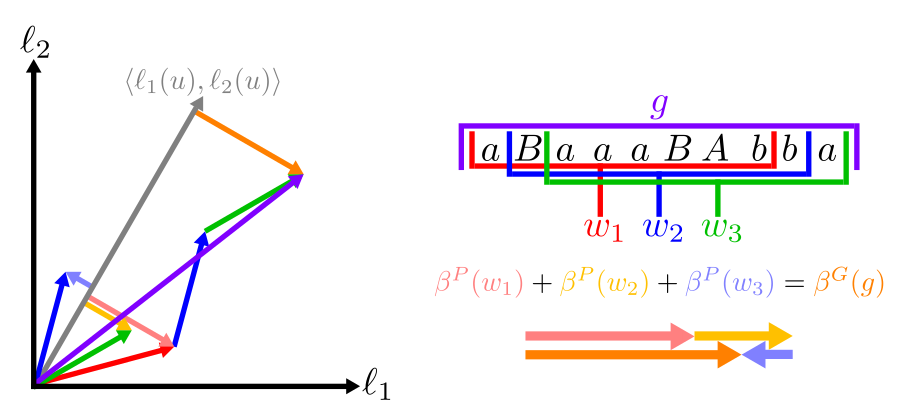}
    \caption{Vector visualization of $\beta^G(g)$}
    \label{fig:Example Crossing}
\end{figure}

Note that $\beta$ is a theoretical quantity, and $\beta^W$ is a quantity derived from $\beta^P$, the latter of which should be computed in an implementation. The following lemma provides the crucial connection between these theoretical and practical quantities.

\begin{lemma}
    Let $z := z_0 \dots z_{k - 1} \in W$. Then $\beta (z) \leq \beta^W (z)$.
\end{lemma}

\begin{proof}
    We have
    \begin{align*}
        \beta (z) &= \begin{bmatrix}\ell_1 (z)\\\ell_2 (z)\end{bmatrix} \cdot \begin{bmatrix}-\ell_2 (u)\\\ell_1 (u)\end{bmatrix} \\
        &= \begin{bmatrix}\sum_{i = 0}^{k - 1} \ell_1 (z, i)\\[6pt]\sum_{i = 0}^{k - 1} \ell_2 (z, i)\end{bmatrix} \cdot \begin{bmatrix}-\ell_2 (u)\\\ell_1 (u)\end{bmatrix} \\
        &= -\ell_2 (u) \cdot \sum_{i = 0}^{k - 1} \ell_1 (z, i) + \ell_1 (u) \cdot \sum_{i = 0}^{k - 1} \ell_2 (z, i) \\
        &\leq -\ell_2 (u) \cdot \sum_{i = 0}^{k - 1} \min(L_1 (z_{[i, i + n - 1]})) + \ell_1 (u) \cdot \sum_{i = 0}^{k - 1} \max(L_2 (z_{[i, i + n - 1]})) \\
        &= \begin{bmatrix}\sum_{i = 0}^{k - 1} \min(L_1 (z_{[i, i + n - 1]})) \\[6pt]\sum_{i = 0}^{k - 1} \max(L_2 (z_{[i, i + n - 1]}))\end{bmatrix} \cdot \begin{bmatrix}-\ell_2 (u)\\\ell_1 (u)\end{bmatrix} \\
        &= \sum_{i = 0}^{k - 1} V^P (z_{[i, i + n - 1]}) \cdot \begin{bmatrix}-\ell_2 (u)\\\ell_1 (u)\end{bmatrix} \\
        &= \sum_{i=0}^{k - 1} \beta^P(z_{[i,i+n-1]}) \\
        &= \beta^W (z).
    \end{align*}
\end{proof}

\subsection{A Version of the Closing Lemma}

This section develops results used to resolve the following issue. Because we are only approximating the lengths, and because we are taking the worst case estimate, our calculated betas will always be greater than their true values. As a result, we can always find $z \in W$ with $\beta^W (z) > 0$. For example, consider the case in which $n = 6$, $a,b \in X$, and $a$ is an optimizer. Then 
\begin{align*}
    \beta (aaaaaa) = 0,
\end{align*}
which means
\begin{align*}
    \beta^P (aaaaaa) > 0.
\end{align*}
If $z$ is not actually the optimizer, even if it contains the subword $aaaaaa$, it  must contain letters other than $a$, so it might contain subwords like $aaaaab$.\hspace{4pt}Hence, if we consider $z := a^{M + 5}b \in W$ for some $M$, the values
\begin{alignat*}{4}
    &\beta^P (aaaaab) \quad &&\beta^P (aaaaba) \quad &&&\beta^P (aaabaa) \\
    &\beta^P (aabaaa) \quad &&\beta^P (abaaaa) \quad &&&\beta^P (baaaaa)
\end{alignat*}
are all negative, and one would hope that these negative values are sufficient to counteract the positive contribution of $\beta^P(aaaaaa)$. However, letting $C$ be the minimum among these values, it is possible to increase $M$ such that
\begin{align*}
    M \cdot \beta^P (aaaaaa) + 6C > 0,
\end{align*}
resulting in
\begin{align*}
    \beta^W(z) = \sum_{i=0}^{k - 1} \beta^P (z_{[i,i+6-1]}) \geq M \cdot \beta^P (aaaaaa) + 6C > 0.
\end{align*}
Thus, by constructing a $z \in W$ with sufficiently many consecutive repetitions of an optimizer, we cannot avoid cases where $\beta^W (z) > 0$. The rest of this section (inspired by the classical Anosov closing lemma, see \cite{katok_introduction_1995}) is devoted to solving this issue.

The following geometric construction will be useful in the following statements.

\begin{definition}[$\zeta_r$]
     Let $r \in \{1, 2\}$, $p = p_0\dots p_{n-1} \in P(n)$ be a prepreprocessed word, and consider any $w,z\in W$ such that $p$ is a subword of $w,z$. Let $W_0,\dots,W_{n-1}$ be consecutive walls associated with  corresponding letters $p_0,\dots,p_{n-1}$ and $\tilde\gamma_r(w),\tilde\gamma_r(z)$ be the unique lifts that pass through the walls $W_0,\dots,W_{n-1}$. Let $\lambda_{r,w},\lambda_{r,z}$ be $\tilde\gamma_r(w)\cap W_{n/2-1}$ and $\tilde\gamma_r(z)\cap W_{n/2-1}$ respectively. We define $\zeta_r(p)=\sup_{w,z}||\lambda_{r,w}-\lambda_{r,z}||$.
\end{definition}

\begin{figure}[ht!]
    \centering
    \includegraphics[width=0.75\textwidth]{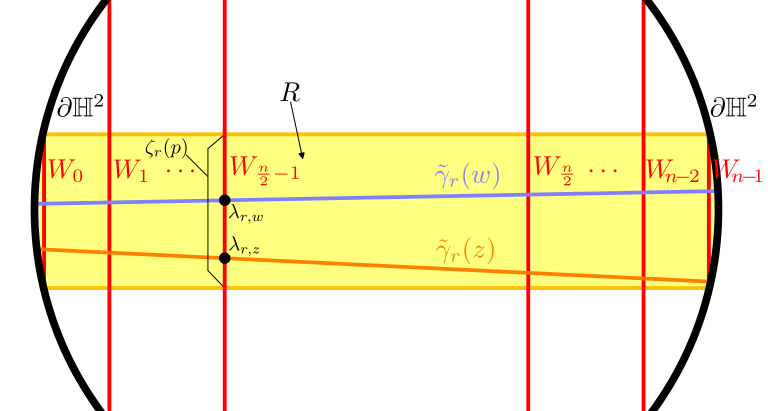}
    \caption{The region $R$ bounded by geodesics connecting the end points of $W_0$ and $W_{n-1}$}
\end{figure}

The value $\zeta_r(p)$ tells us how ``far apart'' two geodesics associated to the same preprocessed word can be in the central fundamental domain. A particularly nice bound for $\zeta_r(p)$ can be created by first defining the region $R$ bounded by the points where $W_{0}$ and $W_{n-1}$ walls intersect $\partial\mathbb{H}^2$. We note that any geodesic lift $\tilde\gamma_r(z)$ that passes through the walls $W_0,\dots,W_{n-1}$ must be contained in $R$ and thus $\lambda_{r,z}=\tilde\gamma(z)\cap R\in W_{n/2-1}\cap R$. Thus $\zeta_r(p)\leq\mu$ where $\mu$ is the largest distance between two points on $W_{n/2-1}\cap R$, which is upper bounded by the length of $W_{n/2-1}\cap R$. If the preprocessed word $p$ is obvious we will write $\zeta_r$.

\begin{lemma}[The Preprocessing Closing Lemma]
    \label{preprocessing-closing-lemma}
    Let $z,z',w\in W$ with:
    \[z:= z_{i_0}\dots z_{i_1} w_0\dots w_{n-1}z_{i_2}\dots z_{i_3}w_0\dots w_{n-1}\]
    \[z':= z_{i_0}\dots z_{i_1} w_0\dots w_{n-1}\]
    \[w:= w_0\dots w_{n-1}z_{i_2}\dots z_{i_3}\]
    
    for some positive even integer $n$. For each $r\in\{1,2\}$:
    \[\ell_r(z') + \ell_r(w)-4\zeta_r(w_0 \cdots w_{n - 1}) \leq \ell_r(z)\leq \ell_r(z')+\ell_r(w)+4\zeta_r(w_0 \cdots w_{n - 1})\]
\end{lemma}

In concept, what we are doing is taking a section where the word $z$ passes very close to itself, and approximating $z$ by the two words obtained by ``switching tracks'' in this section. As $n$ gets sufficiently large, the error introduced by this process will get sufficiently small.

\begin{figure}[ht!]
    \centering
    \includegraphics[width=0.8\textwidth]{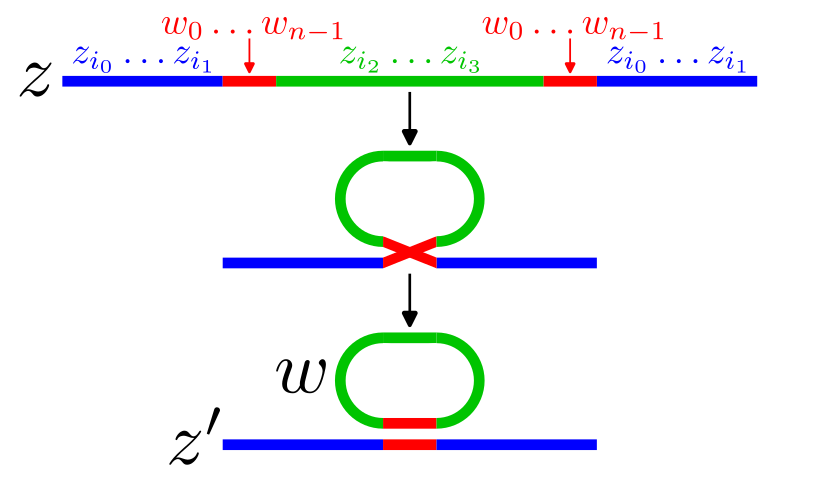}
    \caption{Closing Lemma visualized}
\end{figure}

\begin{proof}
    Let $r \in \{1, 2\}$. We will work in the Klein-Beltrami model of the hyperbolic plane. Fix a fundamental domain $F$ and let $W_0,\dots,W_{n-1},Z_{i_2},\dots,Z_{i_3},W'_0,\dots,W'_{n-1}$ be the walls of the fundamental domain associated with the corresponding letters $w_0\dots w_{n-1}z_{i_2}\dots z_{i_3}w_0\dots w_{n-1}$. More exactly, consider the unique lifts $\tilde{\gamma}_r (z)$ and $\tilde{\gamma}_r (w)$ of $\gamma_r(z)$ and $\gamma_r(w)$, respectively, such that both lifts enter $F$ through wall $W_{n/2-1}$ and travel through the same walls from the first wall $W_0$ through the final wall $W'_{n-1}$. 

    Because the geodesics $\tilde{\gamma}_r(z), \tilde{\gamma}_r(w)$ consecutively pass through the walls $W_0,\dots,W_{n-1}$ and $W_0',\dots,W_{n-1}'$, then defining:
    \[a=\tilde{\gamma}_r(z)\cap W_{n/2-1}\quad b=\tilde{\gamma}_r(w)\cap W_{n/2-1}\quad a'=\tilde{\gamma}_r(z)\cap W_{n/2-1}'\quad b'=\tilde{\gamma}_r(w)\cap W_{n/2-1}'\]
    and
    \[\lambda_r=||a-b||\qquad\lambda_r'=||a'-b'||\]
    we get $\lambda_r,\lambda_r'\leq\zeta_r:= \zeta_r(w_0 \cdots w_{n - 1})$. Define $\kappa_r$ to be the length of $\tilde{\gamma}_r(z)$ between the walls $W_{n/2-1}$ and $W_{n/2-1}'$, and define $\kappa_r'=\ell_r(z)-\kappa_r$.

\begin{figure}[ht!]
    \centering
    \includegraphics[width=0.6\textwidth]{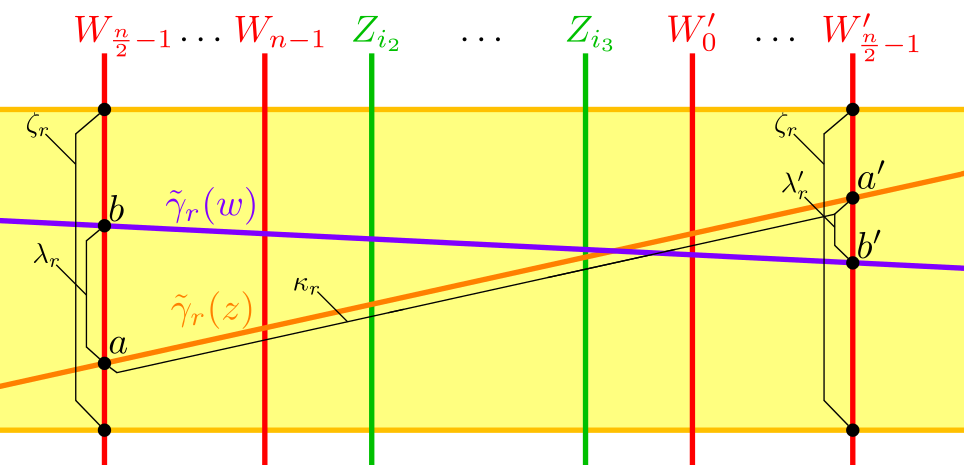}
    \caption{Triangle inequality error visualized for the cutout section}
\end{figure}
      
    We know from the triangle inequality that:
    \[\ell_r(w)=||b-b'||\leq ||b-a||+||a-a'||+||a'-b'||=\lambda_r+\kappa_r+\lambda_r'\]
    \[\kappa_r=||a-a'||\leq ||a-b||+||b-b'||+||b'-a'||=\lambda_r+\ell_r(w)+\lambda_r',\]
    so
    \[|\kappa_r-\ell_r(w)|\leq\lambda_r+\lambda_r'\leq2\zeta_r.\]

    We can apply this same argument to $\tilde{\gamma}_r(z)$ and $\tilde{\gamma}_r(z')$ by considering the permutation $z=z_{i_2}\dots z_{i_3}w_0\dots w_{n-1}z_{i_0}\dots z_{i_1} w_0\dots w_{n-1}$ to get:
    \[|\kappa_r'-\ell_r(z')|\leq2\zeta_r\]

\begin{figure}[ht!]
    \centering
    \includegraphics[width=0.6\textwidth]{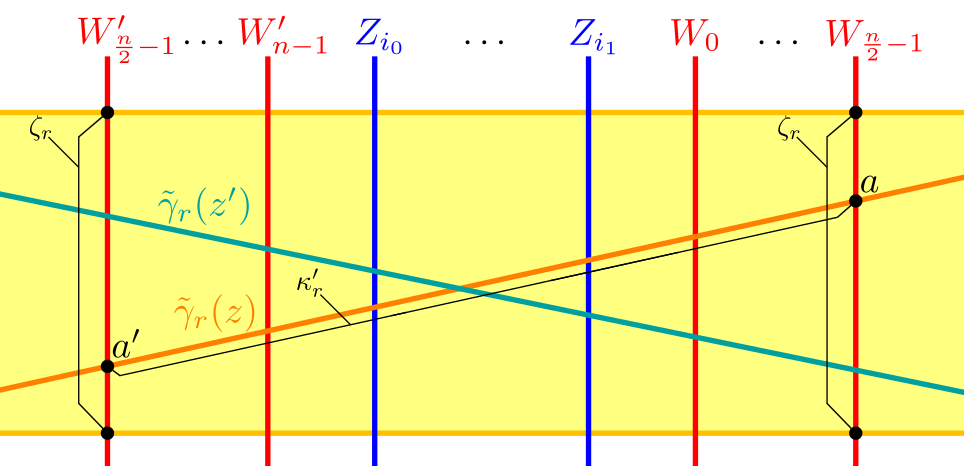}
    \caption{Triangle inequality error visualized for the uncutout section}
\end{figure}

    Since $\kappa_r+\kappa_r'=\ell_r(z)$, it follows that:
    \[|\ell_r(z)-(\ell_r(w)+\ell(z'))|=|(\kappa_r-\ell_r(w))+(\kappa_r'-\ell(z'))|\leq|\kappa_r-\ell_r(w)|+|\kappa_r'-\ell(z')|\leq\ 4\zeta_r\]
    \[\ell_r(w)+\ell_r(z')-4\zeta_r\leq\ell_r(z)\leq\ell_r(w)+\ell_r(z')+4\zeta_r.\]
\end{proof}

However, we would also like to apply this lemma to cases in which the intermediate segment of $z_i$'s (between the two appearances of the preprocessed word $w_0 \cdots w_{n - 1}$) does not exist, and in which the two appearances of $w_0 \cdots w_{n - 1}$ may even overlap. To account for these cases, we slightly extend the formulation of \Cref{preprocessing-closing-lemma} as follows, whose proof is similar.

\begin{lemma}[The Extended Preprocessing Closing Lemma]
    \label{extended-preprocessing-closing-lemma}
    Let $n$ be a positive even integer, and let $z,t\in W$ with:
    \[z:= z_{i_0}\dots z_{i_1} t\]
    such that $t_{[0, n - 1]}= t_{[-n, -1]}$. Then define
    \begin{align*}
        z' := z_{i_0}\dots z_{i_1} t_{[0, n - 1]}\\
        w:= t_{[n/2-1, -(n/2+1)]}.
    \end{align*}
    Then for each $r\in\{1,2\}$:
    \[\ell_r(z') + \ell_r(w)-4\zeta_r(t_{[0, n - 1]}) \leq \ell_r(z)\leq \ell_r(z')+\ell_r(w)+4\zeta_r(t_{[0, n - 1]}).\]
\end{lemma}

The following definition makes precise the ``cost'' of performing this closing up.

\begin{definition}[$\beta^\epsilon$]
    Let $p$ be a preprocessed word. We define:
    \[
            \beta^\epsilon(p) := \begin{bmatrix}-\ell_2 (u)\\\ell_1 (u)\end{bmatrix}\cdot\begin{bmatrix}-4\zeta_1(p)\\4\zeta_2(p)\end{bmatrix}.
        \]
\end{definition}

\begin{corollary}
    \label{preprocessed-closing-lemma-corollary}
    Let $w := w_0 \dots w_{k - 1} \in W$, and let $z \in W$ with
    \[
        z = z_{i_0}\dots z_{i_1} w^{n/k+\alpha}
    \]
    for positive integers $n, \alpha$ where $n$ is even and $k \mid n$. Then let $z' \in W$ with
    \[
        z' = z_{i_0}\dots z_{i_1} w^{n/k}
    \]
    Then the following are true:
    \begin{enumerate}
        \item For each $r \in \{1, 2\}$,
        \begin{align*}
            \ell_r(z') + \alpha \cdot \ell_r(w)-4\zeta_r(w^{n/k}) &\leq \ell_r(z)\leq \ell_r(z')+\alpha \cdot \ell_r(w)+4\zeta_r(w^{n/k}).
        \end{align*}
        \item It follows that $\beta(z)\leq\beta(z')+\alpha\cdot\beta(w)+\beta^\epsilon(w^{n/k})$. In particular, if $w$ is the optimizer then $\beta(z)\leq\beta(z')+\beta^\epsilon(w^{n/k})$.
    \end{enumerate}
\end{corollary}

\begin{proof}
    Fix $r\in\{1,2\}$. We can restructure $z = z_{i_0}\dots z_{i_1} w^{n/k+\alpha}$ as:
    \[z = z_{i_0}\dots z_{i_1} w^{n/k} w^{\alpha} \qquad \text{and} \quad z = z_{i_0}\dots z_{i_1} w^{\alpha} w^{n/k}.\]
    It follows from \Cref{extended-preprocessing-closing-lemma} that:
    \[\ell_r(z')+\ell_r(w^{\alpha})-4\zeta_r\leq\ell_r(z)\leq \ell_r(z')+\ell_r(w^{\alpha})+4\zeta_r.\]
    where $\zeta_r:=\zeta_r(w^{n/k})$. Then
    \[
        \ell_r(z') + \alpha \cdot \ell_r(w)-4\zeta_r\leq \ell_r(z)\leq \ell_r(z')+\alpha \cdot \ell_r(w)+4\zeta_r.
    \]
    Then $\ell_1(z) \geq \ell_1(z')+\alpha \cdot \ell_1(w)-4\zeta_1$, so
    \begin{align*}
        -\ell_2(u) \cdot \ell_1(z) \leq -\ell_2(u) \cdot (\ell_1(z')+\alpha \cdot \ell_1(w)-4\zeta_1),
    \end{align*}
    and $\ell_2(z) \leq \ell_2(z')+\alpha \cdot \ell_2(w)+4\zeta_2$, so
    \begin{align*}
        \ell_1(u) \cdot \ell_2(z) \leq \ell_1(u) \cdot (\ell_2(z')+\alpha \cdot \ell_2(w)+4\zeta_2).
    \end{align*}
    Summing these inequalities, we obtain
    \begin{align*}
        -\ell_2(u) \cdot \ell_1(z)+\ell_1(u) \cdot \ell_2(z)
        &\leq 
        -\ell_2(u) \cdot (\ell_1(z')+\alpha \cdot \ell_1(w)-4\zeta_1)\\ 
        &\quad + \ell_1(u) \cdot (\ell_2(z')+\alpha \cdot \ell_2(w)+4\zeta_2),
    \end{align*}
    so
    \begin{align*}
        \beta(z)=\begin{bmatrix}-\ell_2(u)\\\ell_1(u)\end{bmatrix}\cdot\begin{bmatrix}\ell_1(z)\\\ell_2(z)\end{bmatrix}&\leq
        \begin{bmatrix}-\ell_2(u)\\\ell_1(u)\end{bmatrix}\cdot\begin{bmatrix}\ell_1(z')+\alpha \cdot \ell_1(w)-4\zeta_1\\\ell_2(z')+\alpha \cdot \ell_2(w)+4\zeta_2\end{bmatrix}
    \end{align*}
    We can further decompose the right hand side to get
    \begin{align*}
        \beta(z)&\leq \begin{bmatrix}-\ell_2(u)\\\ell_1(u)\end{bmatrix}\cdot\begin{bmatrix}\ell_1(z')+\alpha \cdot \ell_1(w)-4\zeta_1\\\ell_2(z')+\alpha \cdot \ell_2(w)+4\zeta_2\end{bmatrix}\\
        &=\begin{bmatrix}-\ell_2(u)\\\ell_1(u)\end{bmatrix}\cdot\begin{bmatrix}\ell_1(z')\\\ell_2(z')\end{bmatrix}+\alpha\begin{bmatrix}-\ell_2(u)\\\ell_1(u)\end{bmatrix}\cdot\begin{bmatrix}\ell_1(w)\\\ell_2(w)\end{bmatrix}+\begin{bmatrix}-\ell_2(u)\\\ell_1(u)\end{bmatrix}\cdot\begin{bmatrix}-4\zeta_1\\4\zeta_2\end{bmatrix}\\
        &=\beta(z')+\alpha\cdot\beta(w)+\beta^\epsilon(w^{n/k}).
    \end{align*}
    In particular, if $w$ is the optimizer then $\beta(w)=0$ and we get:
    \begin{align*}
        \beta(z)&\leq\beta(z')+\beta^\epsilon(w^{n/k}).
    \end{align*}
\end{proof}

\section{Condition for Optimizer Certification}

For the rest of this section, let $n,m\in\mathbb{Z}^+$ such that $n$ is even.

While exploring, a general phenomenon we observed is that the set of positive groupings converges to the optimizer in the middle portion of the word as you increase $m$, given that you are preprocessing with a sufficiently high $n$ and your length approximations are accurate enough. This makes sense because, while a section of geodesic can outperform the optimizer, when you consider longer and longer sections of a geodesic, the only way to perform better than the optimizer is to look very similar to it. Otherwise, there is a good chance you do not have the correct optimizer. This observation is made more clear in \Cref{converse}. The main idea behind the following section follows from the principle that we can increase $m$ until all of the positive groupings have a significant portion of the optimizer, and then use tools like \Cref{preprocessed-closing-lemma-corollary} to ``ignore'' groupings that have a significant portion of the optimizer.

Let $u \in W$ be of length $k$.

Using \Cref{preprocessed-closing-lemma-corollary}, we show that any arbitrarily large number of repetitions of the optimizer may be shortened to only a prepossessed word's length by adding some small error. This means that we need only consider words that do not contain variants of $u^{n/k+\alpha}$ where $\alpha$ is a positive integer. However, this shortening process introduces an error, which we must make sure does not overpower the beta of the resulting word. To do this, we require the following definitions.

\begin{definition}
    \label{digamma}
    Let $\digamma(m,n) \subset G(m,n)$ be the set of all $g\in G(m,n)$ such that for all $i\leq m-k$ and all $v\in \Omega(u)$, $g_{[i,i+n+k]}$ is not a subword of $v$. Equivalently, $\digamma(m,n)$ is the set of all $g\in G(m,n)$ such that for every $v\in C(u)$, $v^{n/k+1}$ is not a subword of $g$.
\end{definition}

\begin{definition}
    \label{function Xi def}
    For any $f\in\digamma(m,n)$, let $\Sigma(f) = \{i \mid i\leq m-k, f_{[i,i+n-1]}$ is a substring of $v$ for some $v\in \Omega(u)\}$, and let $\sigma(f)$ be a maximal subset of $\Sigma(f)$ such that for all $i,j\in\sigma(f), [i,i+n-1]\cap[j,j+n-1]=\emptyset$. Define $\Xi(f)=|\sigma(f)|$.
\end{definition}

    $\digamma(m,n)$ is the set of words we need to consider after our shortening argument has been performed. $\Sigma(f)$ and $\sigma(f)$ are constructions used to define $\Xi(f)$, which measures the maximum number of times that \Cref{preprocessed-closing-lemma-corollary} could have been performed on a $g \in G(m, n)$ to result in $f$. In other words, $\Xi(f)$ tells us how many error terms we need to account for.
    
    \begin{definition}
        \label{betaU def}
        The induced error ($\beta^\epsilon$) from shortening a word via \Cref{preprocessed-closing-lemma-corollary} need not be the same for all elements of $\Omega(u)$. We want to consider the worst case scenario, so it is useful for us to define a special value
        $$\beta^{\epsilon, u} = \max\{\beta^\epsilon(v^{n/k}) \ | \ v\in \Omega(u)\}$$ 
    \end{definition}

    This allows us to create the following condition, sufficient for certification.

\begin{theorem}
    \label{main-theorem}
    $\Omega(u)$ is the set of all optimizers if there exist $m, n \in \mathbb{N}$ (with $n$ even, and $k \mid n$) such that for all $f\in\digamma(m,n)$
    $$\beta^G(f) + \Xi(f)\cdot\beta^{\epsilon, u} < 0$$
\end{theorem}

In the following proof, it is convenient to think of preprocessed words and subgroupings $z_{[a,a+b]}$ of $z$ as the same if and only if they are the same up to their position in the word. For example, let $z:=ababBababA$. Previously, we would consider $z_{[0,3]}=z_{[5,8]}$ as combinatorically they are both $abab$. However, now we will think of them as distinct. This will allow us to break up $z$ into distinct collections of groupings that we will use to cancel out distinct shortening errors $\epsilon$.

\begin{proof}
    Let $m, n \in \mathbb{N}$ (with $n$ even, and $k \mid n$) such that the above condition is true, and let $z := z_0 \cdots z_{l - 1} \in W - \Omega(u)$ be an arbitrary word that is not a variant of the optimizer. We begin by splitting the proof into two cases to show that $\beta (z) < 0$. The first case handles words that do not contain long sections of the optimizer, and the second case handles those that do. When we use the term long to refer to a length of an optimizer section, we are referring to an integer number of periods of the optimizer such that the total length of that section is greater than $n$. 
    \begin{enumerate}
        \item Suppose that for every $v \in C(u)$, $v^{n/k + 1}$ is not a subword of $z$. Then, for all $0\leq i\leq l-1$, $z_{[i,i+m+n-2]}\in\digamma(m,n)$. Thus, for all $i$,
        $$\beta^G(z_{[i,i+m+n-2]})+\Xi(z_{[i,i+m+n-2]})\cdot\beta^{\epsilon, u}<0.$$
        Since both $\Xi(z_{[i,i+m+n-2]})$ and $\beta^{\epsilon, u}$ are positive,
        $$\beta^G(z_{[i,i+m+n-2]})<0.$$
        So,
        \begin{align*}
            0 &> \sum_{i=0}^{l - 1}\beta^G(z_{[i,i+m+n-2]})\\
            &= \sum_{i=0}^{l - 1}m\cdot\beta^P(z_{[i,i+n-1]}) \quad \text{each crossing is counted $m$ times}\\
            &= m \sum_{i=0}^{l - 1} \beta^P(z_{[i,i+n-1]})\\
            &= m\cdot\beta^W(z).
        \end{align*}
        
        Then since $m>0$, $\beta(z)\leq\beta^W(z)<0$.
        
        \item Now suppose that there exists a $v \in C(u)$ such that $v^{n/k + 1}$ is a subword of $z$. In this case, $z$ has the form
        \[
            z = z_0 \dots v_1^{a_1} \dots v_j^{a_j} \dots z_{l-1},
        \]
        where $v_p \in C(u)$ for each integer $p$ with $1 \leq p \leq j$ and $a_p>n/k$ and $v_i^{a_1}$ and $v_{i+1}^{a_{i+1}}$ may not be adjacent. Now consider the word
        \[
            z' := z_0 \dots v_1^{n/k} \dots v_j^{n/k} \dots z_{l'-1}.
        \]
        Which is obtained by shortening each long section of the optimizer to a length of $n/k$. By induction using \Cref{preprocessed-closing-lemma-corollary},
        \begin{align*}
            \beta(z) &\leq \beta(z')+\beta^\epsilon(v_1^{n/k})+\cdots+\beta^\epsilon(v_j^{n/k})\\
            &\leq \beta^W(z')+\beta^\epsilon(v_1^{n/k})+\cdots+\beta^\epsilon(v_j^{n/k})\\
            &\leq\beta^W(z')+j\cdot\beta^{\epsilon, u}
        \end{align*}
        Now consider the following groupings that are subwords of $z'$ for $0\leq i'\leq l'-1$:
        \[
            z'_{[i',i'+m+n-2]} := z_i' \dots v_{i'_1}^{n/k} \dots v_{i'_q}^{n/k} \dots z_{i'+m+n-2}.
        \]
        By definition, $z'_{[i',i'+m+n-2]}\in\digamma(m,n)$ for all $i'$, so
        $$\beta(z'_{[i',i'+m+n-2]})+\Xi(z_{[i',i'+m+n-2]})\cdot\beta^{\epsilon, u}<0$$
        Furthermore,
        \begin{align*}
            0 &> \sum_{i'=0}^{l' - 1}\big(\beta^G(z'_{[i',i'+m+n-2]})+\Xi(z'_{[i',i'+m+n-2]})\cdot\beta^{\epsilon, u}\big)\\
            &= \sum_{i'=0}^{l' - 1}m\cdot\beta^P(z'_{[i',i'+n-1]}) +\big(\sum_{i'=0}^{l'-1}\Xi(z'_{[i',i'+m+n-2]})\big)\cdot\beta^{\epsilon, u}\quad\\
            &= m\cdot\beta^W(z')+\big(\sum_{i'=0}^{l'-1}\Xi(z'_{[i',i'+m+n-2]})\big)\cdot\beta^{\epsilon, u}.
        \end{align*}
        The function $\Xi$ counts only the periodic optimizer sections that are of length at least $n$, and by construction, $z'$ has no periodic repetitions of the optimizer longer than $n$. Additionally, note that each $z'_{[i',i'+m+n-2]}$ has length $m+n-1$, so each string of $n$ consecutive letters in $z'$ will be contained in exactly $m$ of the $z'_{[i',i'+m+n-2]}$. Therefore, computing the sums of all $\Xi(z'_{[i',i'+m+n-2]})$ will count each of the $j$ $v_p^{n/k}$ exactly $m$ times. So,
        $$\sum_{i'=0}^{l'-1}\Xi(z'_{[i',i'+m+n-2]})= jm.$$   
        
        Thus,
        \begin{align*}
            0 &> m\cdot\beta^W(z')+\big(\sum_{i'=0}^{l'-1}\Xi(z'_{[i',i'+m+n-2]})\big)\cdot\beta^{\epsilon, u}\\
            &\geq m\cdot\beta^W(z')+jm\cdot\beta^{\epsilon, u}\\
            &=m\cdot\big(\beta^W(z')+j\cdot\beta^{\epsilon, u}\big)\\
            &\geq m\cdot\beta(z).
        \end{align*}
        Thus, because $m>0$, $\beta(z) < 0$ for all $z \in W - \Omega(u)$.
    \end{enumerate}
Therefore, $\beta(z) < 0$ for all $z \in W - \Omega(u)$. Hence by \Cref{C(u)=optimizers}, $\Omega(u)$ is the set of all optimizers.

\end{proof}

The above proof requires that there is a unique optimizer, for example, $\Omega(u)$ is the set of all optimizers for some $u\in W$. However, the conditions and proof can be modified to handle the case where there are multiple distinct optimizers, for example, $\Omega(u_1)\cup \Omega(u_2)$ is the set of all optimizers for $u_1,u_2\in W$. For simplicity, we excluded this case.

\section{Converse Statement}
\label{converse}

\subsection{The Fellow Traveling Property}

In this section, we show that the algorithm we describe will eventually work, in any case where it is computationally possible to verify the condition in \Cref{main-theorem} (applying the algorithm for sufficiently large preprocessing and grouping lengths). In \Cref{sec:Approach}, we mentioned that the fellow traveling property (\Cref{fellow-traveling-property}) is key to our approach. However, we need a discretized version to apply this result easily to our context, working with words in the free group as opposed to geodesics on the surface. Below, we prove several corollaries that are needed for the rest of the section.

\begin{corollary}[Fellow Traveling Property]
    \label{fellow-traveling-property-pre-corollary}
    There exists constants $M', A > 0$ such that, for all sufficiently large even positive integers $n$, any $r \in \{1, 2\}$, and any $p \in P(n)$,
    \begin{align*}
        \zeta_r(p) \leq M'e^{-\frac{A(n - 1)}{4}}.
    \end{align*}
\end{corollary}

\begin{proof}
    Let $\gamma$ be a closed geodesic in $S$, and let $\tilde{\gamma}_1$ and $\tilde{\gamma}_2$ be lifts of $\gamma$ to the universal cover corresponding to $\rho_1$ and $\rho_2$, respectively. Since $\rho_1$ and $\rho_2$ are convex cocompact representations, there exist constants $A, \alpha > 0$ (with $\alpha \leq \pi/2$) independent of $\gamma$ such that the portion of $\tilde{\gamma}_1$ and $\tilde{\gamma}_2$ contained in any fundamental domain in the universal covers corresponding to $\rho_1$ and $\rho_2$, respectively, has length bounded below by $A$; and the angle of intersection of $\tilde{\gamma}_1$ and $\tilde{\gamma}_2$ with any walls of any fundamental domain in the universal covers corresponding to $\rho_1$ and $\rho_2$, respectively, is bounded below by $\alpha$.

    Now let $p \in P(n)$, and let $w, z \in W$ such that they contain $p$ as a common subword. Fix a fundamental domain for each representation (each given by a Dirichlet domain), and let $D$ be the maximum side length over these two fundamental domains. 
    
    We first work in $\rho_1$. Let $\tilde{\gamma}_1(w)$ and $\tilde{\gamma}_1(z)$ be the lifts of $\gamma_1(w)$ and $\gamma_1(z)$ such that they pass through the common $n - 1$ fundamental domains associated with the aforementioned common $n$ letters, and let $p_w$ and $p_z$ be the intersections of $\tilde{\gamma}_1(w)$ and $\tilde{\gamma}_1(z)$, respectively, with the first common wall of these $n - 1$ fundamental domains they pass through. Define $q_w$ and $q_z$ similarly, but as their respective intersections with the \textit{last} common wall they pass through. Then
    \begin{align*}
        d(p_w, p_z) \leq D \ \text{and} \ d(q_w, q_z) \leq D.
    \end{align*}
    Now let $p_w^C$ and $p_z^C$ be the intersections of $\tilde{\gamma}_1(w)$ and $\tilde{\gamma}_1(z)$, respectively, with the first common wall they pass through in the \textit{central} fundamental domain, and define $q_w^C$ and $q_z^C$ as their respective intersections with the second wall they pass through in the central fundamental domain. 

    \begin{figure}[ht!]
    \centering
        \includegraphics[width=0.8\textwidth]{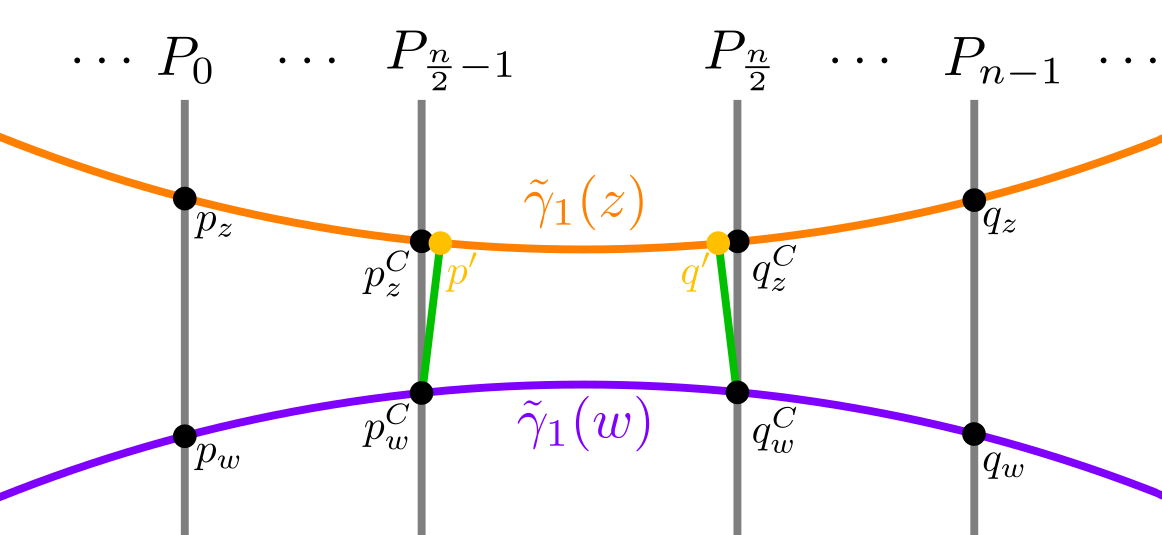}
        \caption{Corollary 6.1 construction visualized}
    \end{figure}
    
    For sufficiently large $n$, 
    \begin{align*}
        d(p_w^C, p_w), d(p_w^C, q_w), d(q_w^C, p_w), d(q_w^C, q_w) \geq d(p_w, q_w)/4.
    \end{align*}
    Then by \Cref{fellow-traveling-property}, there exist points $p_z'$ and $q_z'$ on $\tilde{\gamma}_1(z)$ such that
    \begin{align*}
        d(p_w^C, p_z') &\leq Me^{-d(p_w, q_w)/4} \leq Me^{-A(n - 1)/4} \\
        d(q_w^C, q_z') &\leq Me^{-d(p_w, q_w)/4} \leq Me^{-A(n - 1)/4},
    \end{align*}
    where $M := \max\{4\sinh(D/2), D\}$. Moreover, we can take these points $p_z'$ and $q_z'$ to be the nearest point projections of $p_w^C$ and $q_w^C$, respectively, onto $\tilde{\gamma}_1(z)$. Using the hyperbolic law of sines, and since the function $\sinh^{-1}\left(\frac{\sin(\pi/2)}{\sin(\alpha)}\sinh(x)\right)$ is concave for $x > 0$,
    \begin{align*}
        d(p_w^C, p_z^C) \leq \sinh^{-1}\left(\frac{\sin(\pi/2)}{\sin(\alpha)}\sinh(d(p_w^C, p_z'))\right) \leq \frac{1}{\sin(\alpha)} d(p_w^C, p_z'),
    \end{align*}
    so we can modify the earlier inequalities to use $p_z$ and $q_z$ instead of $p_z'$ and $q_z'$:
    \begin{align*}
        d(p_w^C, p_z^C) &\leq M'e^{-A(n - 1)/4} \\
        d(q_w^C, q_z^C) &\leq M'e^{-A(n - 1)/4},
    \end{align*}
    where $M' := \frac{1}{\sin(\alpha)} \max\{4\sinh(D/2), D\}$. Since $w, z \in W$ were chosen arbitrarily such that they contain the common subword $p$,
    \begin{align*}
        \zeta_1(p) \leq M'e^{-\frac{A(n - 1)}{4}}.
    \end{align*}
    Repeating the proof for $\rho_2$ gives $\zeta_2(p) \leq M'e^{-\frac{A(n - 1)}{4}}$ as well.
\end{proof}

\begin{corollary}[Fellow Traveling Property]
    \label{fellow-traveling-property-corollary-1}
    There exist constants $C, a > 0$ such that, for sufficiently large even positive integers $n$ (which is used to define $\beta^P$), any positive integer $k$, and any $z \in W$ of length at most $k$,
    \begin{align*}
        \beta^W(z) - \beta(z) \leq Cke^{-an}.
    \end{align*}
\end{corollary}

\begin{proof}
    We have
    \begin{align*}
        \beta^W(z) - \beta(z) &= -\beta(z) + \sum_{i=0}^{k - 1} \beta^P(z_{[i,i+n-1]}) \\
        &= -\begin{bmatrix}\ell_1 (z)\\\ell_2 (z)\end{bmatrix} \cdot \begin{bmatrix}-\ell_2 (u)\\\ell_1 (u)\end{bmatrix} + \sum_{i=0}^{k - 1} \begin{bmatrix}\min(L_1 (z_{[i,i+n-1]}))\\\max(L_2 (z_{[i,i+n-1]}))\end{bmatrix} \cdot \begin{bmatrix}-\ell_2 (u)\\\ell_1 (u)\end{bmatrix} \\
        &= \left(-\begin{bmatrix}\ell_1 (z)\\\ell_2 (z)\end{bmatrix} + \sum_{i=0}^{k - 1} \begin{bmatrix}\min(L_1 (z_{[i,i+n-1]}))\\\max(L_2 (z_{[i,i+n-1]}))\end{bmatrix} \right) \cdot \begin{bmatrix}-\ell_2 (u)\\\ell_1 (u)\end{bmatrix}
    \end{align*}
    Let $w \in W$ agree with $z$ on $n$ consecutive letters, and let $p \in P(n)$ be the preprocessed word corresponding to these $n$ letters. Let $\tilde{\gamma}_1(w)$ and $\tilde{\gamma}_1(z)$ be the lifts of $\gamma_1(w)$ and $\gamma_1(z)$ such that they pass through $n - 1$ consecutive fundamental domains in $\rho_1$ associated with these $n$ letters, and define $\tilde{\gamma}_2(w)$ and $\tilde{\gamma}_2(z)$ similarly. Let $\ell_{w, 1}^C$ denote the length of $\tilde{\gamma}_1(w)$ over the central fundamental domain of these $n - 1$ fundamental domains, and define $\ell_{z, 1}^C$, $\ell_{w, 2}^C$, and $\ell_{z, 2}^C$ similarly. Using \Cref{fellow-traveling-property-pre-corollary} and the triangle inequality, there exist constants $M', A > 0$ such that
    \begin{align*}
        |\ell_{w, r}^C - \ell_{z, r}^C| \leq \zeta_r(p) + \zeta_r(p) \leq 2M'e^{-\frac{A(n - 1)}{4}}
    \end{align*}
    for all sufficiently large even positive integers $n$ and for each $r \in \{1, 2\}$. Then
    \begin{align*}
        \beta^W(z) - \beta(z) &= \left(-\begin{bmatrix}\ell_1 (z)\\\ell_2 (z)\end{bmatrix} + \sum_{i=0}^{k - 1} \begin{bmatrix}\min(L_1 (z_{[i,i+n-1]}))\\\max(L_2 (z_{[i,i+n-1]}))\end{bmatrix} \right) \cdot \begin{bmatrix}-\ell_2 (u)\\\ell_1 (u)\end{bmatrix} \\
        &\leq \left(-\begin{bmatrix}\ell_1 (z)\\\ell_2 (z)\end{bmatrix} + \begin{bmatrix}\ell_1 (z) - k \cdot 2M'e^{-\frac{A(n - 1)}{4}}\\\ell_2 (z) + k \cdot 2M'e^{-\frac{A(n - 1)}{4}}\end{bmatrix} \right) \cdot \begin{bmatrix}-\ell_2 (u)\\\ell_1 (u)\end{bmatrix} \\
        &= 2M'(\ell_1 (u) + \ell_2 (u))ke^{-\frac{A(n - 1)}{4}} \\
        &= 2M'(\ell_1 (u) + \ell_2 (u))e^{\frac{A}{4}}ke^{-\frac{An}{4}}, 
    \end{align*}
    and setting $C := 2M'(\ell_1 (u) + \ell_2 (u))e^{\frac{A}{4}}$ and $a := \frac{A}{4}$ yields
    \begin{align*}
        \beta^W(w) - \beta(z) &\leq Cke^{-an}.
    \end{align*}
\end{proof}

\begin{corollary}[Fellow Traveling Property]
    \label{fellow-traveling-property-corollary-2}
    Let $n$ be an even positive integer, and let $p, q \in P(n)$ such that $p_{[-t + 1, t]} = q_{[-t + 1, t]}$ for some integer $1 \leq t \leq n/2$, where $p_{[0, 1]}$ and $q_{[0, 1]}$ correspond to the central crossings of $p$ and $q$, respectively. In other words, $p$ and $q$ have a common central subword of length $2t$. Then for $n$ and $t$ sufficiently large, there exist constants $C, a > 0$ independent of $n$ such that
    \begin{align*}
        |\beta^P(p) - \beta^P(q)| \leq Ce^{-at}.
    \end{align*}
\end{corollary}

\begin{proof}
    Using \Cref{fellow-traveling-property-pre-corollary} in a way similar to the proof of \Cref{fellow-traveling-property-corollary-1}, if the lifts of two geodesics agree on $2t$ letters, then in either representation, the maximum possible difference between their lengths over the central crossing corresponding to those $2t$ letters is at most $2M'e^{-\frac{A(2t - 1)}{4}}$ for sufficiently large $t$ (ensuring that $n$ also satisfies $n/2 > t$). Then
    \begin{align*}
        |\beta^P(p) - \beta^P(q)| &= \left|\left(\begin{bmatrix}\min(L_1 (p))\\\max(L_2 (p))\end{bmatrix} - \begin{bmatrix}\min(L_1 (q))\\\max(L_2 (q))\end{bmatrix} \right) \cdot \begin{bmatrix}-\ell_2 (u)\\\ell_1 (u)\end{bmatrix} \right| \\
        &\leq \left| \begin{bmatrix}- 2M'e^{-\frac{A(2t - 1)}{4}}\\2M'e^{-\frac{A(2t - 1)}{4}}\end{bmatrix} \cdot \begin{bmatrix}-\ell_2 (u)\\\ell_1 (u)\end{bmatrix} \right| \\
        &= 2M'(\ell_1 (u) + \ell_2(u))e^{-\frac{A(2t - 1)}{4}} \\
        &= 2M'(\ell_1 (u) + \ell_2(u))e^{\frac{A}{4}}e^{-\frac{At}{2}}.
    \end{align*}
    and setting $C := 2M'(\ell_1 (u) + \ell_2(u))e^{\frac{A}{4}}$ and $a := \frac{A}{2}$ yields
    \begin{align*}
        |\beta^P(p) - \beta^P(q)| \leq Ce^{-at}.
    \end{align*}
\end{proof}

\begin{corollary}[Fellow Traveling Property]
    \label{fellow-traveling-property-corollary-3}
    Let $n$ be a sufficiently large even positive integer. Then for any $p \in P(n)$,
    \begin{align*}
        \beta^{\epsilon}(p) \leq Ce^{-an}.
    \end{align*}
\end{corollary}

\begin{proof}
    Using \Cref{fellow-traveling-property-pre-corollary}, if $n$ a sufficiently large even positive integer, for any $p \in P(n)$,
    \begin{align*}
        \beta^{\epsilon}(p) &= \begin{bmatrix}-\ell_2 (u)\\\ell_1 (u)\end{bmatrix}\cdot\begin{bmatrix}-4\zeta_1(p)\\4\zeta_2(p)\end{bmatrix} \\
        &= 4\left(\ell_2(u) \cdot \zeta_1(p) + \ell_1(u) \cdot \zeta_2(p)\right) \\
        &\leq 4\left(\ell_2(u) \cdot M'e^{-\frac{A(n - 1)}{4}} + \ell_1(u) \cdot M'e^{-\frac{A(n - 1)}{4}}\right) \\
        &= 4M'(\ell_2(u) + \ell_1(u))e^{-\frac{A(n - 1)}{4}} \\ 
        &= 4M'(\ell_2(u) + \ell_1(u))e^{\frac{A}{4}} e^{-\frac{An}{4}},
    \end{align*}
    and setting $C := 4M'(\ell_1 (u) + \ell_2(u))e^{\frac{A}{4}}$ and $a := \frac{A}{4}$ yields
    \begin{align*}
        \beta^{\epsilon}(p) \leq Ce^{-an}.
    \end{align*}
\end{proof}

\subsection{Proof of the Converse Statement}

We now establish a converse statement to \Cref{main-theorem}.

\begin{theorem}[Converse]
    \label{main-converse}
    Suppose that there exists some $u \in W$ and some real number $\delta > 0$ such that for every $w \in W - \Omega(u)$, $\beta(w) \leq - \delta$. Letting $k$ be the length of $u$, there exist positive integers $m$ and $n$ with $k \mid n$ and $n$ even such that for all $f \in \digamma(m, n)$,
    \begin{align*}
        \beta^G(f) + \Xi(f)\cdot\beta^\epsilon(u^{n/k}) < 0.
    \end{align*}
\end{theorem}

The motivation for the proof of this theorem is the following: for a sufficiently large grouping $g$, a sufficiently small subword must appear at least twice in the grouping by the pigeonhole principle. Thinking of a grouping as a subword of some longer periodic word, the geodesic corresponding to this periodic word must pass close to itself twice, almost forming a closed trajectory for a certain duration. Thus, we can approximate this almost closed trajectory using a periodic word. Then, using the assumption that $\beta(w) \leq -\delta$ for all $w \in W - C(u)$, we aim to bound $\beta^G (g)$. This process of bounding $\beta^G (g)$ using a close pass is formalized by the following lemma.

\begin{lemma}
    \label{grouping-closing-lemma}
    There exists a real number $\delta' > 0$ and a positive integer $N$ such that the following holds: there exist arbitrarily large even positive integers $n \geq N$ with $k \mid n$ and corresponding positive integers $K(n)$ and $M(n)$, both $O\left(ne^{\ln{(|X| - 1)}\sqrt{n}}\right)$, such that for each integer $m \geq M(n)$ and each $f \in \digamma(m, n)$,
    \begin{align*}
        \beta^G(f) \leq \beta^G(f') - \delta'
    \end{align*}
    for some $f' \in \digamma(m', n)$ where $m'$ is an integer with $m - K(n) \leq m' < m$.
\end{lemma}

\begin{proof}
    Let $n$ be an even positive integer divisible by $k$, where $n$ is used to define $\beta^P$. We will also need another even positive integer $n'$, that will be used in the procedure of bounding $\beta^G(f)$ using a close pass.

    Suppose we first work in the case where $n' := n$. While this does not turn out to be sufficient to prove the lemma, this case is particularly nice and motivates the proof. Let $m$ be an integer, and let $f \in \digamma(m, n)$. If $m>\alpha|P(n)|$, then because there are only $|P(n)|$ preprocessed words of length $n$, it follows from the pigeonhole principle that some preprocessed word $w=w_1 \cdots w_n \in P(n)$ must occur in $f$ at least $\alpha$ times, for all $f\in \digamma(m, n)$. In particular, if we choose $\alpha=3n$, then we know that at least two of the $w_1 \cdots w_n$ occurrences must have a gap of length at least $2n$. Thus we can write:
    \begin{align*}
        x_1 \cdots x_p w_1 \cdots w_n y_1 \cdots y_q w_1 \cdots w_n z_1 \cdots z_r.
    \end{align*}
    where $2n\leq q\leq 3n|P(n)|-n$. Recall that $\beta^G(f)$ is given by the sum of the $\beta^P$ terms corresponding to the substrings of length $n$ in $f$. We can distribute these $\beta^P$ terms into two groups, each of which correspond to a $\beta^G$ term, as follows:
    \begin{align*}
        \beta^G(f) &= \beta^G(x_1 \cdots x_p w_1 \cdots w_n y_1 \cdots y_q w_1 \cdots w_n z_1 \cdots z_r) \\
        &= \beta^G(x_1 \cdots x_p w_1 \cdots w_{n} z_1 \cdots z_r) + \beta^G(w_1 \cdots w_{n} y_1 \cdots y_q w_1 \cdots w_{n - 1}) \\
        &= \beta^G(x_1 \cdots x_p w_1 \cdots w_{n} z_1 \cdots z_r) + \beta^W(w_1 \cdots w_{n} y_1 \cdots y_q).
    \end{align*}
    Assuming $n$ is sufficiently large, by \Cref{fellow-traveling-property-corollary-1}, there exist constants $C, a > 0$ (independent of $n$) such that for any $z \in W$ of length $j \leq 3n|P(n)|$,
    \begin{align*}
        \beta^W(z) - \beta(z) &\leq 3Cn|P(n)| e^{-an}.
    \end{align*}
    Since $q \leq 3n|P(n)| - n$, the length of $w_1 \cdots w_n y_1 \cdots y_q$ is at most $3n|P(n)|$. Then
    \begin{align*}
        \beta^G(f) &= \beta^G(x_1 \cdots x_p w_1 \cdots w_{n} z_1 \cdots z_r) + \beta^W(w_1 \cdots w_{n} y_1 \cdots y_q) \\
        &\leq \beta^G(x_1 \cdots x_p w_1 \cdots w_{n} z_1 \cdots z_r) + \beta(w_1 \cdots w_{n} y_1 \cdots y_q) + 3Cn|P(n)|e^{-an}.
    \end{align*}
    Because $w_1\cdots w_n y_1\cdot y_q$ has length at least $2n+n=3n$ and is a subword of $f$, then $f \in \digamma(m, n)$ implies $w_1 \cdots w_{n} y_1 \cdots y_q\notin \Omega(u)$. In particular, $\beta(w_1 \cdots w_{n} y_1 \cdots y_q) \leq -\delta$, so
    \begin{align*}
        \beta^G(f) &\leq \beta^G(x_1 \cdots x_p w_1 \cdots w_{n} z_1 \cdots z_r) - \delta + 3Cn|P(n)|e^{-an}
    \end{align*}
    If we could choose $n$ arbitrarily large such that $3Cn|P(n)|e^{-an} < \delta$, that would be a good step, since setting $f' := x_1 \cdots x_p w_1 \cdots w_{n} z_1 \cdots z_r$ and $\delta' := \delta - 3Cn|P(n)|e^{-an}$, we obtain $\delta' > 0$ and
    \begin{align*}
        \beta^G(f) &\leq \beta^G(f') - \delta'.
    \end{align*}
    However, $|P(n)| = |X|(|X| - 1)^{n - 1}$ grows exponentially in $n$, potentially canceling out the exponential decay from the term $e^{-an}$. Moreover, increasing $n$ eventually forces $m$ to increase exponentially in $n$, since $m$ crossings might no longer be enough to find two repeated preprocessed words.
    
    This is why, to resolve both of these issues simultaneously, we make the distinction between $n'$ and $n$. Now, $n$ will be used to compute $\beta^P$, but $n' < n$ will be used to find a repeated preprocessed word of length $n'$. Now we resume the proof with the original definition of $n'$. Thus we have that $f$ is of the form
    \begin{align*}
        x_1 \cdots x_p w_1 \cdots w_{n'} y_1 \cdots y_q w_1 \cdots w_{n'} z_1 \cdots z_r,
    \end{align*}
    with the $w_n$'s from the previous case now replaced by $w_{n'}$'s, and with $q \leq 3n|P(n')| - n'$. Note that the lower bound on $m$ to be able to apply this argument is $M'(n'):=3n|P(n')|+1$, which (besides the factor of $n$) scales exponentially in $n'$, but not in $n$.
    
    Unlike the case with $n' = n$, since $n' < n$, the expressions
    \begin{align*}
        \beta^G(f) \quad \text{and} \quad \beta^G(x_1 \cdots x_p w_1 \cdots w_{n'} z_1 \cdots z_r) + \beta^W(w_1 \cdots w_{n'} y_1 \cdots y_q)
    \end{align*}
    are no longer necessarily equal. For example, if $n = n' + 4$, the term
    \begin{align*}
        \beta^P(x_{p - 2} x_{p - 1} x_p w_1 \cdots w_{n'} z_1)
    \end{align*}
    appears in $\beta^G(x_1 \cdots x_p w_1 \cdots w_{n'} z_1 \cdots z_r)$, but not in $\beta^G(f)$. But even though a word like $x_{p - 2} x_{p - 1} x_p w_1 \cdots w_{n'} z_1$ does not necessarily appear in $f$, its central subword of length $n'$, namely $x_p w_1 \cdots w_{n' - 1}$, does appear in $f$. In particular, consider the terms
    \begin{align*}
        \beta^P(x_{p - 2} x_{p - 1} x_p w_1 \cdots w_{n'} z_1) \quad \text{and} \quad \beta^P(x_{p - 2} x_{p - 1} x_p w_1 \cdots w_{n'} y_1),
    \end{align*}
    from $\beta^G(x_1 \cdots x_p w_1 \cdots w_{n'} z_1 \cdots z_r)$ and $\beta^G(f)$, respectively. While not identical, these $\beta^P$ terms correspond to words with the \textit{same central subwords of length $n'$}. Thus, we can mitigate this fundamental difference between this case and the earlier $n' = n$ case using \Cref{fellow-traveling-property-corollary-2}, as follows.

\begin{figure}[ht!]
    \centering
    \includegraphics[width=0.8\textwidth]{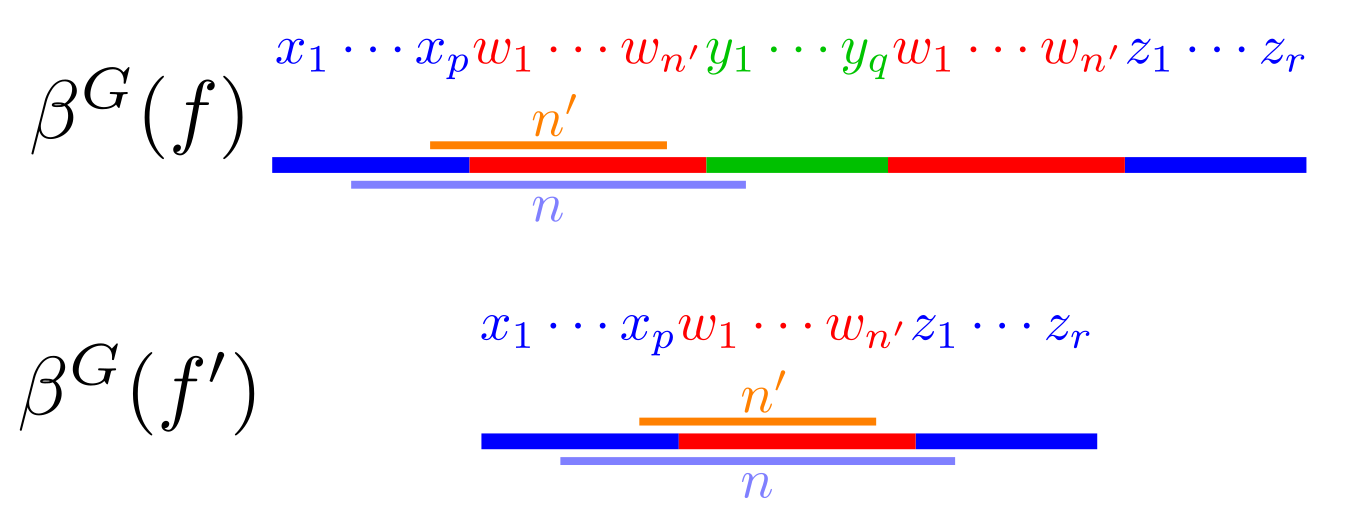}
    \caption{n vs n'}
    \label{fig:Example Crossing}
\end{figure}
    
    As we scan across $f$ in segments of length $n$, some of the $\beta^P$ terms in $\beta^G(f)$ are identical to $\beta^P$ terms in either 
    \begin{align*}
        \beta^G(x_1 \cdots x_p w_1 \cdots w_{n'} z_1 \cdots z_r) \quad \text{or} \quad \beta^W(w_1 \cdots w_{n'} y_1 \cdots y_q).
    \end{align*}
    However, while scanning across $f$, there are at most $2(n - n' - 1)$ instances of $\beta^P$ terms of $\beta^G(f)$ that do \textit{not} appear in either $\beta^G(x_1 \cdots x_p w_1 \cdots w_{n'} z_1 \cdots z_r)$ or $\beta^W(w_1 \cdots w_{n'} y_1 \cdots y_q)$. These are the preprocessed words in question: 
    \[x_{p-i+1}\cdots x_p w_1\cdots w_{n'}y_1\cdots y_{n-i-n'}\qquad y_{q-i+1}\cdots y_q w_1\cdots w_{n'}z_1\cdots z_{n-i-n'}\]
    which clearly don't appear. However, on their \textit{central subword of length} $n'$, these words will agree with corresponding $\beta^P$ terms in
    \begin{align*}
        \beta^G(x_1 \cdots x_p w_1 \cdots w_{n'} z_1 \cdots z_r) \quad \text{or} \quad \beta^W(w_1 \cdots w_{n'} y_1 \cdots y_q).
    \end{align*}
    Applying \Cref{fellow-traveling-property-corollary-2} to each of these at most $2(n - n' - 1)$ pairs, for constants $D, b > 0$ independent of $n$ and $n'$ we obtain
    \begin{align*}
        \beta^G(f) &\leq \beta^G(x_1 \cdots x_p w_1 \cdots w_{n'} z_1 \cdots z_r) + \beta^W(w_1 \cdots w_{n'} y_1 \cdots y_q) + D(n - n' - 1)e^{-bn'}.
    \end{align*}
    for sufficiently large $n$ and $n'$. 
    
    Define $f' := x_1 \cdots x_p w_1 \cdots w_{n'} z_1 \cdots z_r$. Since $2n\leq q \leq 3n|P(n')| - n'$, $f' \in G(m', n)$ for some integer $m'$ with $m - 3n|P(n')| \leq m' < m$. Moreover, since $f \in \digamma(m, n)$, our original choices of $w_1 \cdots w_{n'}$ can be done such that $v^{n/k+1}$ is not a subword of $f'$ for all $v\in C(u)$. 
    
    More specifically, let $h_i,h_i'$ be the subwords of length $n,n'$ respectively of $f$ centered around the $i$th fundamental domain and take $i,j$ such that $h_i'$ and $h_j'$ are the subwords of $w_1\cdots w_{n'}$ in question where $h_i'$ is earlier than $h_j'$ in $f$. If the left half of $h_i$ and the right half of $h_j$ are not subwords of any $v\in \Omega(u)$, then because $f'$ is the concatentation of the left side of $f$ until the $i$th fundamental domain and the $j$th fundamental domain until the end of $f$, we automatically have $f'$ does not contain the subword $v^{n/k+1}$ for all $v\in C(u)$. 
    
    Now, without loss of generality, assume the left half of $h_i$ is a subword of some $v\in\Omega(u)$. Let $\mu$ be such that the interval $h_{i-\mu}$ is a subword of some $v\in\Omega(u)$ but $h_{i-\mu-1}$ is either undefined as $h_{i-\mu}$ is the first subword of length $n$ or is not a subword of some $v\in\Omega(u)$. Since $f \in \digamma(m, n)$, it does not contain a long section of the optimizer. Then $\mu$ is at most $n$. Now pick $\nu$ to be the greatest number such that $h'_{i-\mu}=h'_{j+\nu}$ and $h'_\alpha$ is a subword of some $v\in\Omega(u)$ for all $\alpha$ between $j$ and $j+\nu$. Once again it follows that $\nu$ is at most $n$. If we were to perform the cutting with $h'_{i-\mu}$ and $h'_{j+\nu}$, then it follows that we would get a section of optimizer of length $\frac{n}{2}$ on from the left side of $h_{i-\mu}$ and a section of optimizer of length less than $\frac{n}{2}+k$ from the right side of $h_{j+\nu}$ (if there were a longer contiguous section of the optimizer of the right side, then $\nu$ is not maximal). Thus the resulting $f'$ has optimizer length less than $\frac{n}{2}+\frac{n}{2}+k=n+k$ and $f'\in \digamma(m',n)$. However, we increased our cutting length by $\mu+\nu\leq 2n$.
    
    Assuming sufficiently large $n$ and $n'$, we have
    \begin{align*}
        \beta^G(f) &\leq \beta^G(f') + \beta^W(w_1 \cdots w_{n'} y_1 \cdots y_q) + D(n - n' - 1)e^{-bn'},
    \end{align*}
    and using \Cref{fellow-traveling-property-corollary-1},
    \begin{align*}
        \beta^G(f) &\leq \beta^G(f') + \beta (w_1 \cdots w_{n'} y_1 \cdots y_q) + C (3n|P(n')| + 2n) e^{-an} + D(n - n' - 1)e^{-bn'} \\
        &\leq \beta^G(f') - \delta + C (3n|P(n')| + 2n) e^{-an} + D(n - n' - 1)e^{-bn'}.
    \end{align*}
    Now let $n'$ be the largest even multiple of $k$ less than or equal to $\sqrt{n}$. Since $0 \leq C (3n|P(n')| + 2n) e^{-an} + D(n - n' - 1)e^{-bn'}$ for all even positive integers $n$ and
    \begin{align*}
        &\lim_{n \to \infty} \left(C (3n|P(n')| + 2n) e^{-an} + D(n - n' - 1)e^{-bn'}\right) \\
        &= \lim_{n \to \infty} \left(C(3n|X|(|X| - 1)^{\sqrt{n} - 1} + 2n)e^{-an} + D(n - \sqrt{n} - 1)e^{-b\sqrt{n}}\right) \\ 
        &= 0,
    \end{align*}
    there exists a positive integer $N$ such that for all even positive integers $n \geq N$ with $k \mid n$,
    \begin{align*}
        0 \leq C (3n|P(n')| + 2n) e^{-an} + D(n - n' - 1)e^{-bn'} < \delta,
    \end{align*}
    and such that $n$ and $n'$ fit the assumptions of being sufficiently large made earlier in the proof. Letting $N'$ be the largest even multiple of $k$ less than or equal to $\sqrt{N}$, define $\delta' := \delta - C(3N|P(N')|+2N) e^{-aN} - D(N - N' - 1)e^{-bN'}$. Then $\delta' > 0$, and there exist arbitrarily large values of $n \geq N$ with $k \mid n$ such that
    \begin{align*}
        \delta' &\leq \delta - C (3n|P(n')| + 2n) e^{-an} - D(n - n' - 1)e^{-bn'}
    \end{align*}
    which yields
    \begin{align*}
        \beta^G(f) &\leq \beta^G(f') - \delta'.
    \end{align*}
    Define $K(n) := 3n|P(n')| + 2n$ and $M(n) := M'(n')$. Recall that $M'(n') = O\left(ne^{\ln{(|X| - 1)}n'}\right)$. Then $K(n)$ and $M(n)$ are both $O\left(ne^{\ln{(|X| - 1)}\sqrt{n}}\right)$, and we have shown the lemma.
\end{proof}

Now, we prove \Cref{main-converse}.

\begin{proof}[Proof of \Cref{main-converse}]
    Let $N$ and $\delta'$ satisfy \Cref{grouping-closing-lemma}, let $n \geq N$ be an even positive integer satisfying \Cref{grouping-closing-lemma} with $k \mid n$, and recall the corresponding $K(n)$ and $M(n)$. Using $n$ as the preprocessing length as usual, define
    \begin{align*}
        B(n) := \max\left(\{\beta^G (f) \mid f \in \digamma(m, n), M(n) \leq m < M(n) + K(n)\}\right).
    \end{align*}
    By \Cref{grouping-closing-lemma}, we can choose $n$ to be arbitrarily large. Moreover, by \Cref{fellow-traveling-property-corollary-3},$\beta^\epsilon(u^{n/k}) = O\left(e^{-n}\right)$, and by \Cref{grouping-closing-lemma}, $K(n) = O\left(ne^{\ln{(|X| - 1)}\sqrt{n}}\right)$. Then, in particular, let $n$ be large enough such that
    \begin{align*}
        \frac{\delta'}{K(n)} \geq \beta^\epsilon(u^{n/k}).
    \end{align*}
    Then we may let $m \geq M(n)$ be a positive integer that satisfies
    \begin{align*}
        \frac{m - M(n)}{K(n)} \cdot \delta' > B(n) + m\cdot\beta^\epsilon(u^{n/k}).
    \end{align*}
    Let $f \in \digamma(m, n)$. Inductively applying \Cref{grouping-closing-lemma} to $f$, there exists an integer $m'$ with $M(n) \leq m' < M(n) + K(n)$, an $f' \in \digamma(m', n)$, and an integer $t=\lceil\frac{m - M(n)}{K(n)}\rceil$ such that
    \begin{align*}
        \beta^G(f) \leq \beta^G(f') - t \delta',
    \end{align*}
    where $t$ represents the number of times \Cref{grouping-closing-lemma} is applied. In particular, $\beta^G (f') \leq B(n)$, so
    \begin{align*}
        \beta^G (f) + \Xi(f)\cdot\beta^\epsilon(u^{n/k}) &\leq \beta^G (f') - t \delta' + \Xi(f)\cdot\beta^\epsilon(u^{n/k}) \\
        &\leq B(n) - \frac{m - M(n)}{K(n)} \cdot \delta' + m\cdot\beta^\epsilon(u^{n/k}) \\
        &< 0.
    \end{align*}
\end{proof}

\section{Appendix}
\label{sec:Appendix}

\subsection{Numerically Certifying Optimizers}

The section that follows details a particular way to implement this algorithm to certify optimizers. In particular, consider the example where $S$ is a once punctured torus with a generating set $X=\{a,b,A,B\}$ for $\pi_1(S)$, where:
\[\rho_1(a)=\begin{bmatrix}2&3\\2&\frac{7}{2}\end{bmatrix} \qquad \rho_1(b)=\begin{bmatrix}1&-2\\-2&5\end{bmatrix} \qquad
\rho_2(a)=\begin{bmatrix}1&2\\2&5\end{bmatrix} \qquad \rho_2(b)=\begin{bmatrix}1&-2\\-2&5\end{bmatrix} \qquad\]
In this section, we will use the Beltrami-Klein Model because geodesics are lines and lines are easier for computers to work with than arcs. First, we will construct a fundamental domain for the representations $r_1$ and $r_2$. A natural way to do this is to pick a line $l_r^x\subset\mathbb{H}^2$ for each element $x\in X$ and consider $\rho_r(x)\cdot l_r^x$ by linear fractional transformations in the upper half plane. Because this operation will take lines to lines, then it suffices to apply this operation to two distinct points on $l_r^x$ to get your new line. It is important to note that to get a viable fundamental domain, each line $l_r^x$ must intersect the axis of the matrix $\rho_r(x)$, and to get a free group representation, none of the lines $l_r^x$ or $\rho_r(x)\cdot l_r^x$ must intersect. 

Another way to generate a fundamental domain known as a Dirichlet Domain is to apply each element $x\in X$ to $i\in\mathbb{H}^2$ by linear fractionals to get $\rho_r(x)\cdot i$ and $\rho_r(x)^{-1}\cdot i$. Then let $l_r^x$ and $l_r^{x^{-1}}$ be the perpendicular bisector between $i$ and $\rho_r(x)\cdot i$ and $i$ and $\rho_r(x)^{-1}\cdot i$ respectively. Because $\rho_r(x)$ and $\rho_r(x)^{-1}$ are isometries on $\mathbb{H}^2$, then it follows that $\rho_r(x)\cdot l_r^{x^{-1}}=l_r^x$ and $\rho_r(x)^{-1}\cdot l_r^x=l_r^{x^{-1}}$ and we have a well defined fundamental domain as long as none of the lines $l_r^x$ or $l_r^{x^{-1}}$ intersect. Using a Dirichlet Fundamental Domain, we get the following fundamental domains $F_1$ and $F_2$:

\begin{center}
    \begin{minipage}{0.45\textwidth}
        \includegraphics[width=\textwidth]{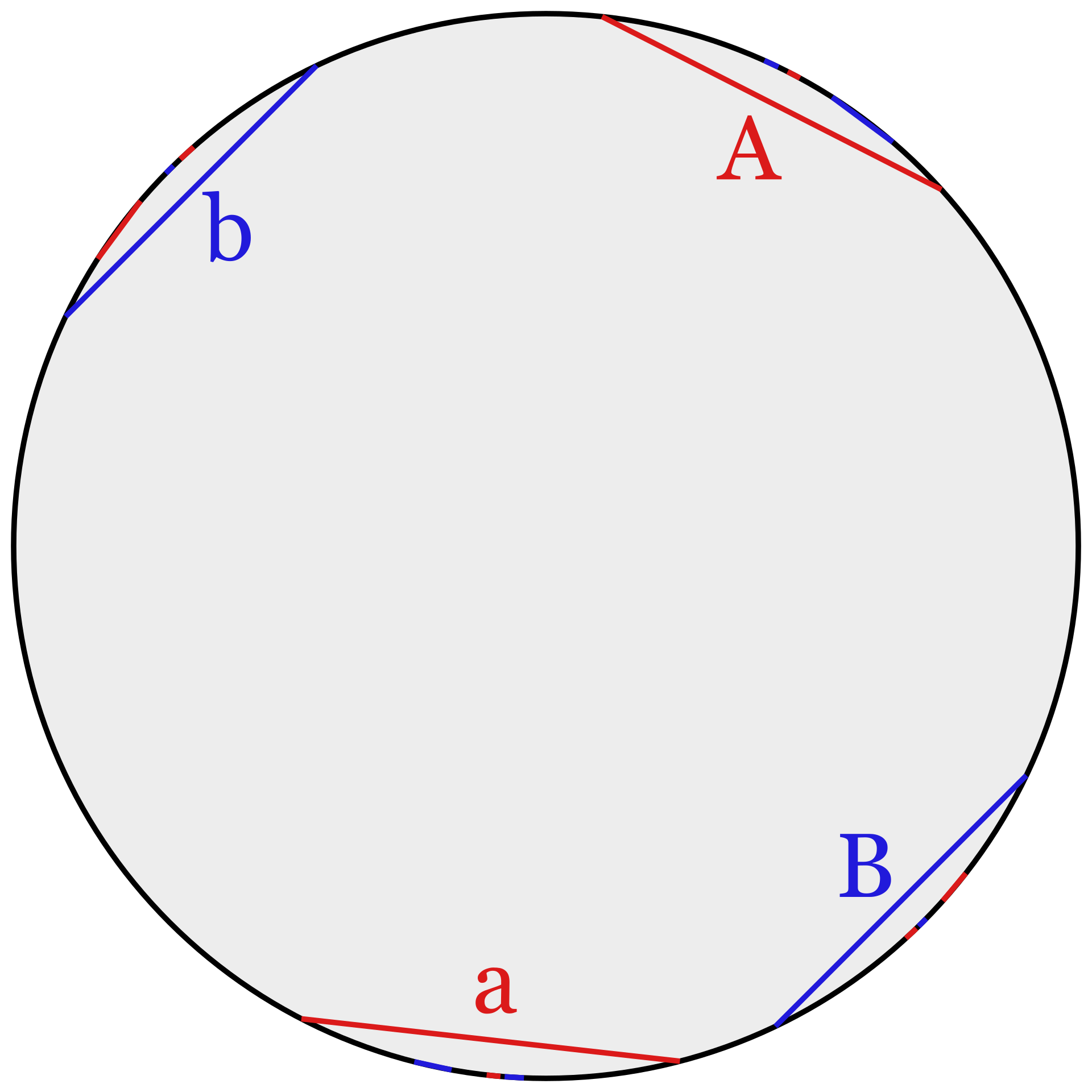}
        \captionof{figure}{$F_1$}
    \end{minipage}
    \hfill
    \begin{minipage}{0.45\textwidth}
        \includegraphics[width=\textwidth]{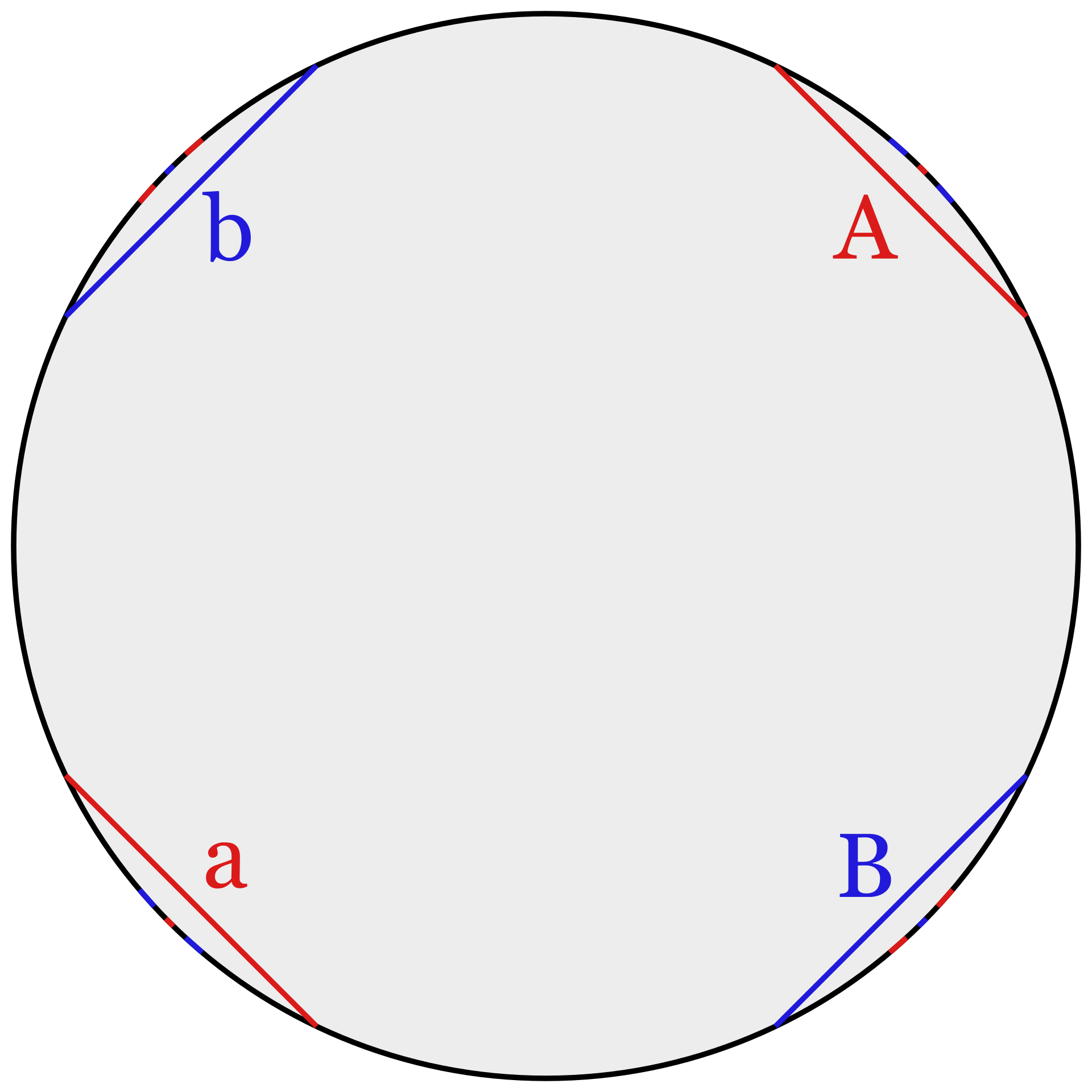}
        \captionof{figure}{$F_2$}
    \end{minipage}
\end{center}

When looking at the real values of $\lambda=l_2(\rho_2(w))/l_1(\rho_1(w)$ for $w\in (P(1)\cup P(2)\cup P(3)\cup P(4))/\sim$ where $w_1\sim w_2$ if $w_2$ is a cyclic permutation of $w_1$ or $w_1^{-1}$, we see the distribution:

\begin{center}
    \begin{minipage}{0.3\textwidth}
        \begin{center}
            \begin{tabular}{c|c}
                Word & $\lambda$ \\
                \hline
                $ab$ & $1.28895$ \\
                $aab$ & $1.20641$ \\
                $abb$ & $1.17346$\\
                $aaab$ & $1.16110$\\
                $aabb$ & $1.15242$ \\
                $abbb$ & $1.12009$ 
            \end{tabular}
        \end{center}
    \end{minipage}
    \begin{minipage}{0.3\textwidth}
        \begin{center}
            \begin{tabular}{c|c}
                Word & $\lambda$ \\
                \hline
                $abAB$ & $1.09242$ \\
                $abaB$ & $1.08141$ \\
                $abAb$ & $1.07527$\\
                $a$ & $1.05559$\\
                $b$ & $1.00000$\\
                $aaaB$ & $0.98507$
            \end{tabular}
        \end{center}
    \end{minipage}
    \begin{minipage}{0.3\textwidth}
        \begin{center}
            \begin{tabular}{c|c}
                Word & $\lambda$ \\
                \hline
                $aaBB$ & $0.96841$ \\
                $aaB$ & $0.96068$ \\
                $aBBB$ & $0.95735$\\
                $aBB$ & $0.94213$\\
                $aB$ & $0.91508$
            \end{tabular}
        \end{center}
    \end{minipage}
\end{center}

Based off of this small sample, let's guess the optimizer is $ab$. Now that we have fundamental domains $F_1$ and $F_2$, we can process our preprocessed words. Choose $n$ to be even and take any $p=p_0\dots p_{n-1}\in P(n)$. Let $W_i$ be the wall associated to $p_i$. We can get an approximation of $L_r(p)$ by considering any $v=v_1\dots v_kpv_{k+1}\dots v_{2k}\in V_p$ and taking the unique lift $\tilde{\gamma}_r(v)$ such that $\tilde{\gamma}_r(v)$ travels through the walls $W_0,\dots,W_{n/2-2}$ before entering $F_r$ through the wall $W_{n/2-1}$ and travel through the walls $W_{n/2+1},\dots,W_{n-1}$ after exiting $F_r$ through the wall $W_{n/2}$ as shown below:

\begin{figure}[ht!]
    \centering
    \includegraphics[width=0.95\textwidth]{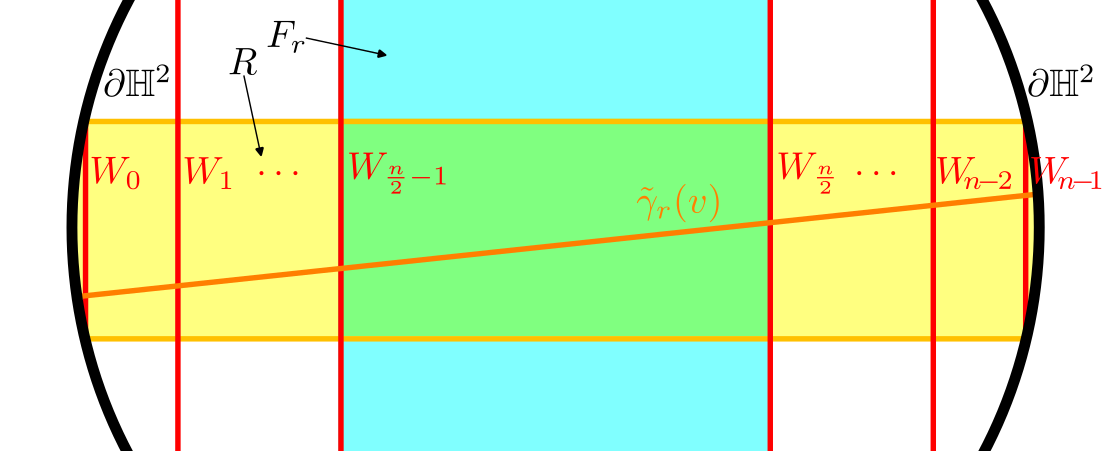}
    \caption{Bound on where $\tilde{\gamma}_r(v)$ can be in $F_r$}
\end{figure}

This tells us that $\gamma_r(v)$ must be contained by the region $R$ bounded by the points where the walls $W_0$ and $W_{n-1}$ intersect $\partial\mathbb{H}^2$. It follows that $\gamma_r(v)$ must pass through $W_{n/2-1}\cap R$ and $W_{n/2}\cap R$. Therefore, if we were to find the longest and shortest distance between $W_{n/2-1}\cap R$ and $W_{n/2}\cap R$, then we have bounded $L_r(p)$. We can use the following known theorem to efficiently bound $L_r(p)$.

\begin{theorem}
    Given two ultraparallel lines $l_1$ and $l_2$ and line segments $l'_1=(x,y)$ and $l'_2=(p,q)$ where $l_1'\subset l_1$ and $l_2'\subset l_2$ in the Beltrami-Klein Model $\mathbb{H}^2$, then for all $a\in l_1'$ and $b\in l_2'$ we have $\min S\leq||a-b||\leq \max S$ where:
    \[S=\{||x-p||,||x-q||,||y-p||,||y-q||\}\]
    or in the case where $l_1$ and $l_2$ have a common perpendicular $l_3$ that satisfies $l_3\cap l'_1=\{\alpha\}$ and $l_3\cap l'_2=\{\beta\}$:
    \[S=\{||x-p||,||x-q||,||y-p||,||y-q||,||\alpha-\beta||\}\]
\end{theorem}
\begin{figure}[ht!]
    \centering
    \includegraphics[width=0.4\textwidth]{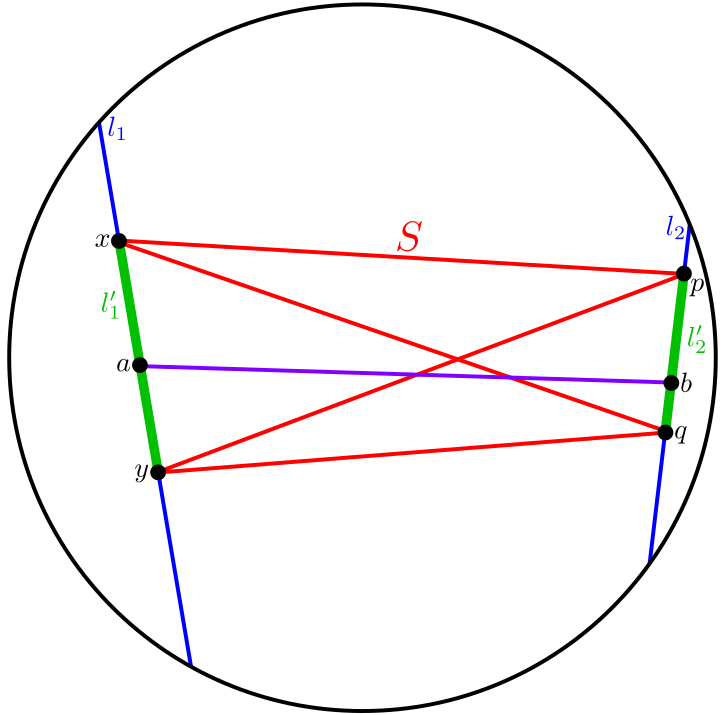}
    \caption{Set $S$ visualized}
\end{figure}

For example, take $n=4$ and consider the preprocessed word $p=abab$. For this preprocessed word, $L_1(p)=[1.80665, 2.07352]$ and $L_2(p)=[2.86092, 2.94937]$ as shown below.

\begin{center}
    \begin{minipage}{0.45\textwidth}
        \includegraphics[width=\textwidth]{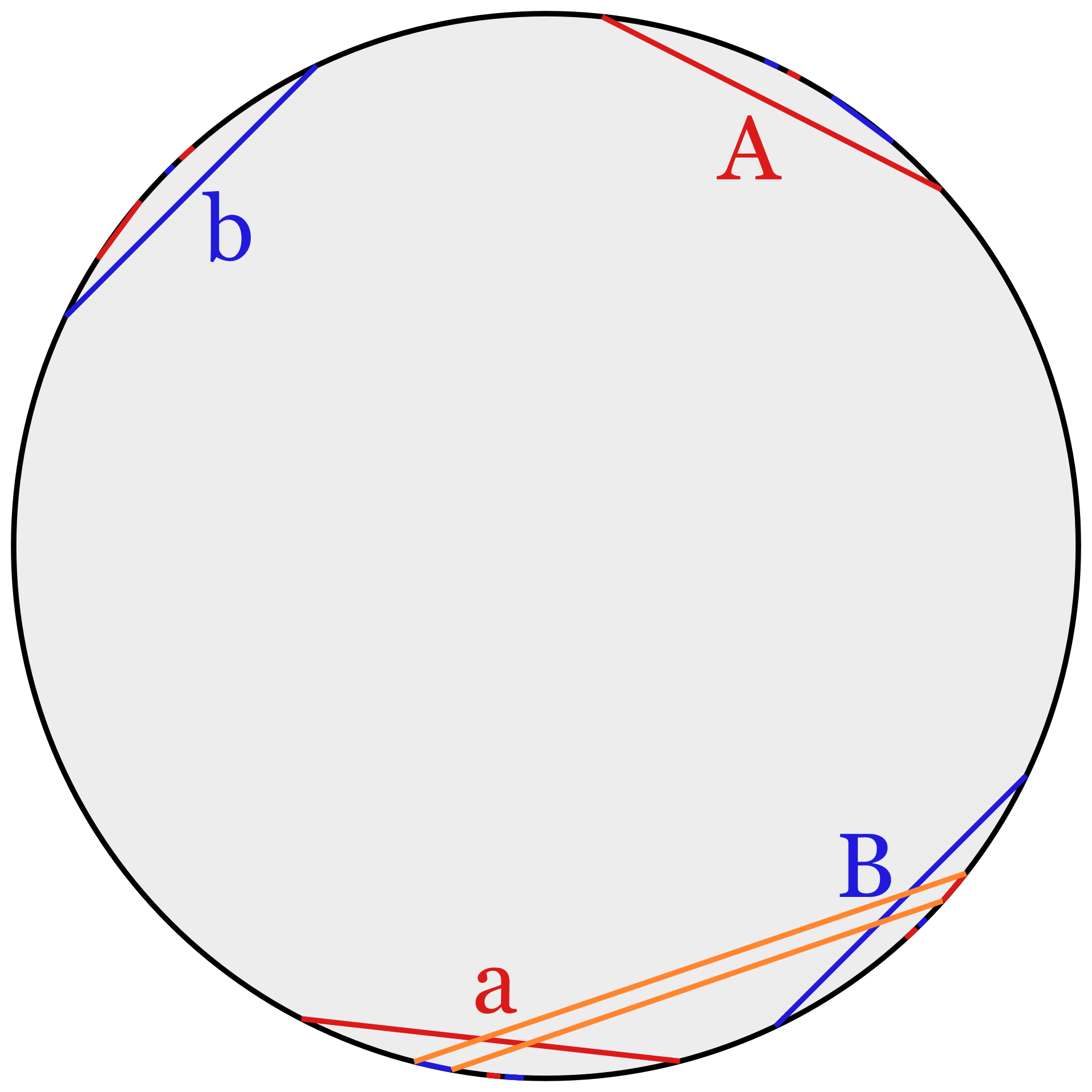}
        \captionof{figure}{$\gamma_1(abab)$}
    \end{minipage}
    \hfill
    \begin{minipage}{0.45\textwidth}
        \includegraphics[width=\textwidth]{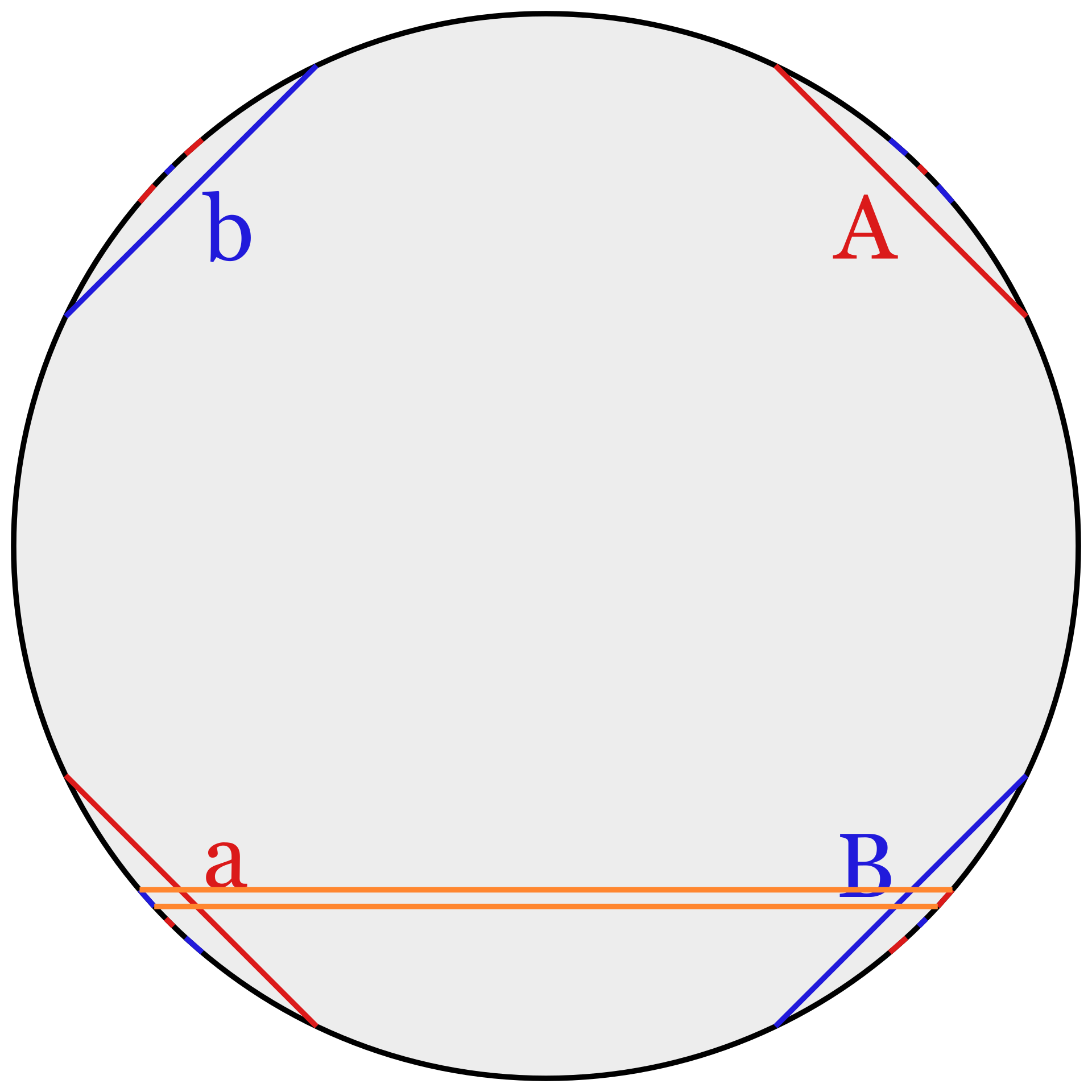}
        \captionof{figure}{$\gamma_2(abab)$}
    \end{minipage}
\end{center}

After collecting your preprocessed words, you can construct groupings and betas. For example:
\[\beta^P(abab)=\begin{bmatrix}\min(L_1(abab))\\\max(L_2(abab))\end{bmatrix}\cdot\begin{bmatrix}-l_2(ab)\\l_1(ab)\end{bmatrix}=\begin{bmatrix}1.80665\\2.94937\end{bmatrix}\cdot\begin{bmatrix}-5.77454\\4.48005\\\end{bmatrix}=2.78075\]
Take $n=6$ and $m=7$. For our particular representations, the preprocessed word betas are shown below:
\begin{center}
    \includegraphics[width=\textwidth]{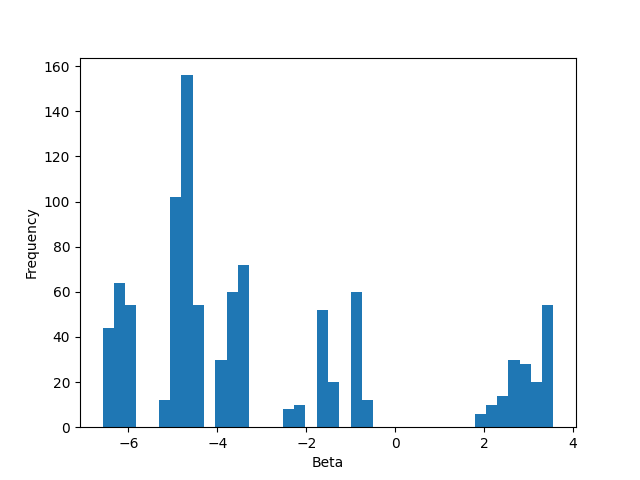}
    \captionof{figure}{Geodesic Beta Distribution}
\end{center}
Note how a large portion ($162/972=16.67\%$) of the geodesic betas are positive. Even though the optimizer is the best periodic geodesic, there are many ways to cross the fundamental domain to accrue a large positive beta. In fact, the preprocessed word with greatest beta is $abABab$ with $B^P(abABab)=3.55786$.
\begin{center}
    \begin{minipage}{0.45\textwidth}
        \includegraphics[width=\textwidth]{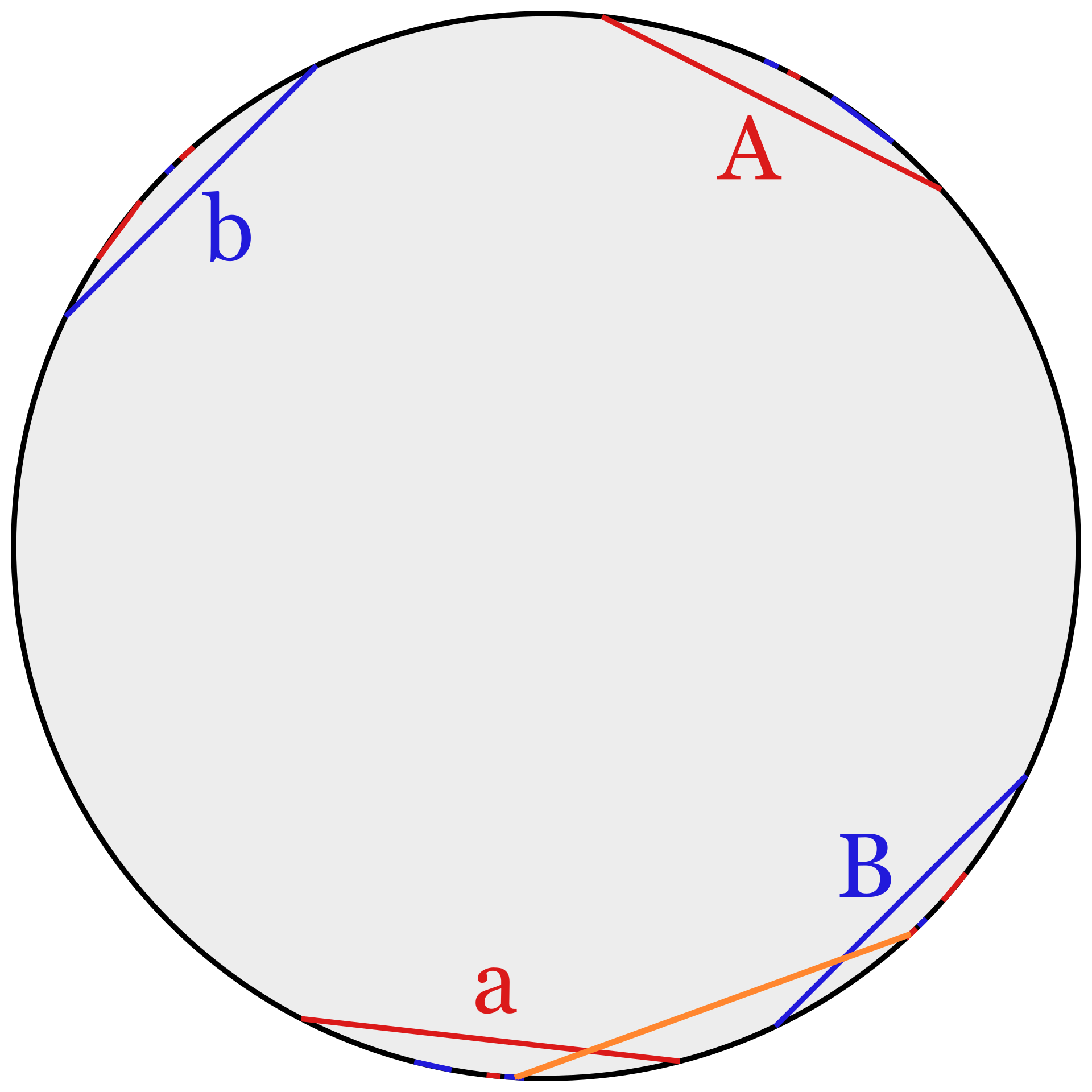}
        \captionof{figure}{$\gamma_1(abABab)$}
    \end{minipage}
    \hfill
    \begin{minipage}{0.45\textwidth}
        \includegraphics[width=\textwidth]{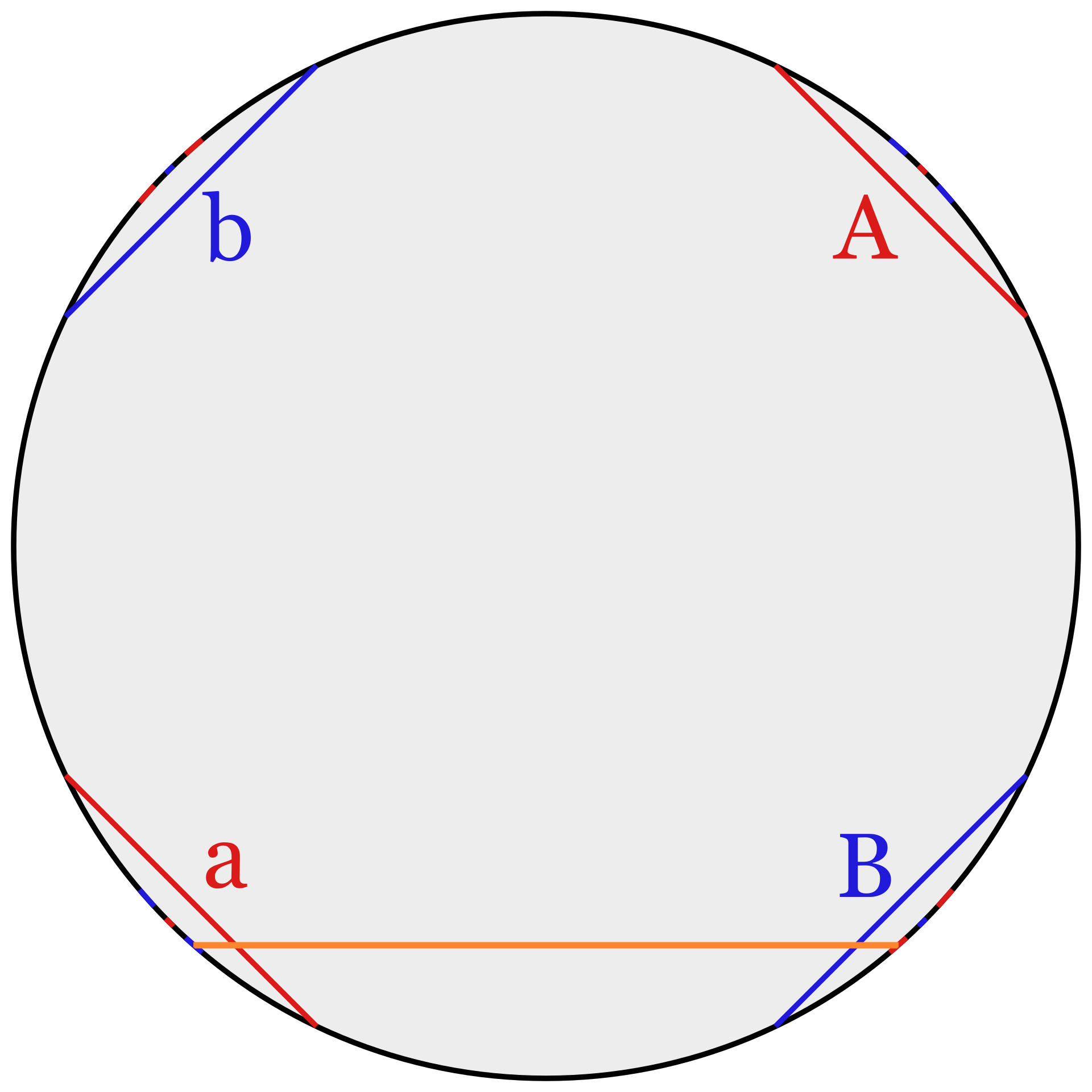}
        \captionof{figure}{$\gamma_2(abABab)$}
    \end{minipage}
\end{center}
This motivates the creation of groupings. The preprocessed word $abABab$ may have a high beta but it is balanced out as $B^P(bABaba)=-6.52751$, $B^P(bABabb)=-6.56886$, and $B^P(bABabA)=-6.58001$. With $m=7$ and $n=6$, we get the following grouping beta distribution:
\begin{center}
    \includegraphics[width=\textwidth]{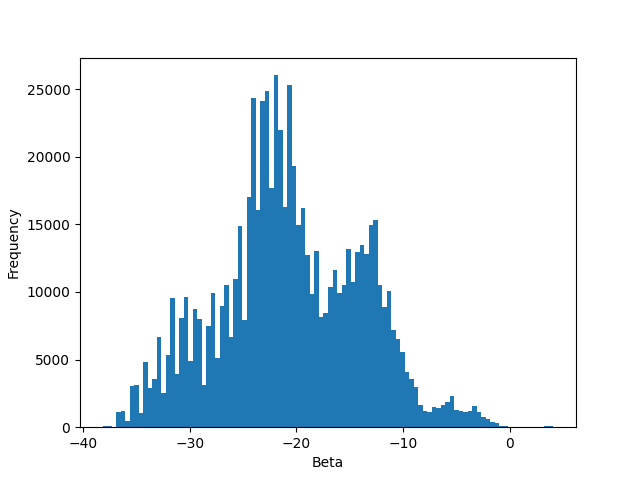}
    \captionof{figure}{Grouping Beta Distribution}
\end{center}
Of the $708588$ groupings, only $162$ or $0.023\%$ are positive. Additionally, every positive grouping contains one of $(ab)^4$, $(ba)^4$, $(AB)^4$, or $(BA)^4$. Put otherwise, we have that for all $f\in \digamma(m,n)$, $\beta^G(f)<0$ and the equation:
\[\beta^G(f)+\Xi(f)\cdot\beta^\epsilon_u<0\]
is satisfied for all $f\in \digamma(m,n)$ when $\Xi(f)=0$. Moving on, we must calculate 
\[\beta^\epsilon(v^3)=\begin{bmatrix}-4\zeta_1(v^3)\\4\zeta_2(v^3)\end{bmatrix}\cdot\begin{bmatrix}-\ell_2 (ab)\\\ell_1 (ab)\end{bmatrix}\] 
for $v\in C(ab)$. Building off of the construction of $\zeta_r(p)$, we know $\zeta_r\leq\max(||x-y||)$ for $x,y\in W_{n/2-1}\cap R$. Because we have chosen $W_{n/2-1}\cap R$ to be a line segment, then $\zeta_r\leq||x-y||$ with $x,y$ being the ends of line segment $W_{n/2-1}\cap R$. Thus, we can calculate each $\zeta_r(v^3)$ to get:
\[\beta^\epsilon(ababab)=0.91095 \quad \beta^\epsilon(bababa)=0.93002\]
\[\beta^\epsilon(ABABAB)=0.97000 \quad \beta^\epsilon(BABABA)=0.87097\]
and $\beta^{\epsilon, u}=0.97000$. We can then have a computer iterate through each $f\in \digamma(m,n)$, find $\Xi(f)$, and verify the equation:
\[\beta^G(f)+\Xi(f)\cdot\beta^{\epsilon, u}<0\]
In this case, we see that this equation is satisfied for all $f\in \digamma(m,n)$. Hence, it follows from \autoref{main-theorem} that $\Omega(ab)$ is the set of optimizers.

\subsection{Algorithm Effectiveness}

To test the robustness of the algorithm, consider the family of representations where $S$ is a once punctured torus with a generating set $X=\{a,b\}$ for $\pi_1(S)$, where:
\[\rho_1(a)=\begin{bmatrix}e^{r_1/2}&0\\0&e^{-r_1/2}\end{bmatrix} \qquad \rho_1(b)=\left(\frac{1}{\sqrt{2}}\begin{bmatrix}
    1&-1\\1&1
\end{bmatrix}\right)\cdot\begin{bmatrix}e^{q_1/2}&0\\0&e^{-q_1/2}\end{bmatrix}\cdot\left(\frac{1}{\sqrt{2}}\begin{bmatrix}
    1&-1\\1&1
\end{bmatrix}\right)^{-1}\]
\[\rho_2(a)=\begin{bmatrix}e^{r_2/2}&0\\0&e^{-r_2/2}\end{bmatrix} \qquad \rho_2(b)=\left(\frac{1}{\sqrt{2}}\begin{bmatrix}
    1&-1\\1&1
\end{bmatrix}\right)\cdot\begin{bmatrix}e^{q_2/2}&0\\0&e^{-q_2/2}\end{bmatrix}\cdot\left(\frac{1}{\sqrt{2}}\begin{bmatrix}
    1&-1\\1&1
\end{bmatrix}\right)^{-1}\]
It follows that the translation length of $\rho_i(a),\rho_i(b)$ is $r_i,q_i$ respectively as conjugation does not effect translation length. In particular, $\rho_i(a)$ has attracting fixed point $1$ and repelling fixed point $-1$ in the Beltrami-Klein Model. Because the matrix
\[\frac{1}{\sqrt{2}}\begin{bmatrix}
    1&-1\\1&1
\end{bmatrix}\]
takes $-1\to i$ and $1\to -i$, then $\rho_i(b)$ has attracting fixed point $-i$ and repelling fixed point $i$. Thus the axis of $\rho_i(a),\rho_i(b)$ meet at a right angle for all values $r_i,q_i$.

Let's fix the first representation to some parameters, say $r_1=q_1=4$. Now we can vary the second representations parameters, and use this space to test the algorithm. We can preliminarily sample the space to get some initial guesses at what the optimizers may be. To do this, you can look at all reduced period words of length $k$, and pick the word with the highest stretch ratio. The following graph shows the results. It is important to note that while each square is filled in, we are only looking at a single pair of representations in each region.

\begin{figure}[ht!]
    \centering
    \includegraphics[width=0.7\linewidth]{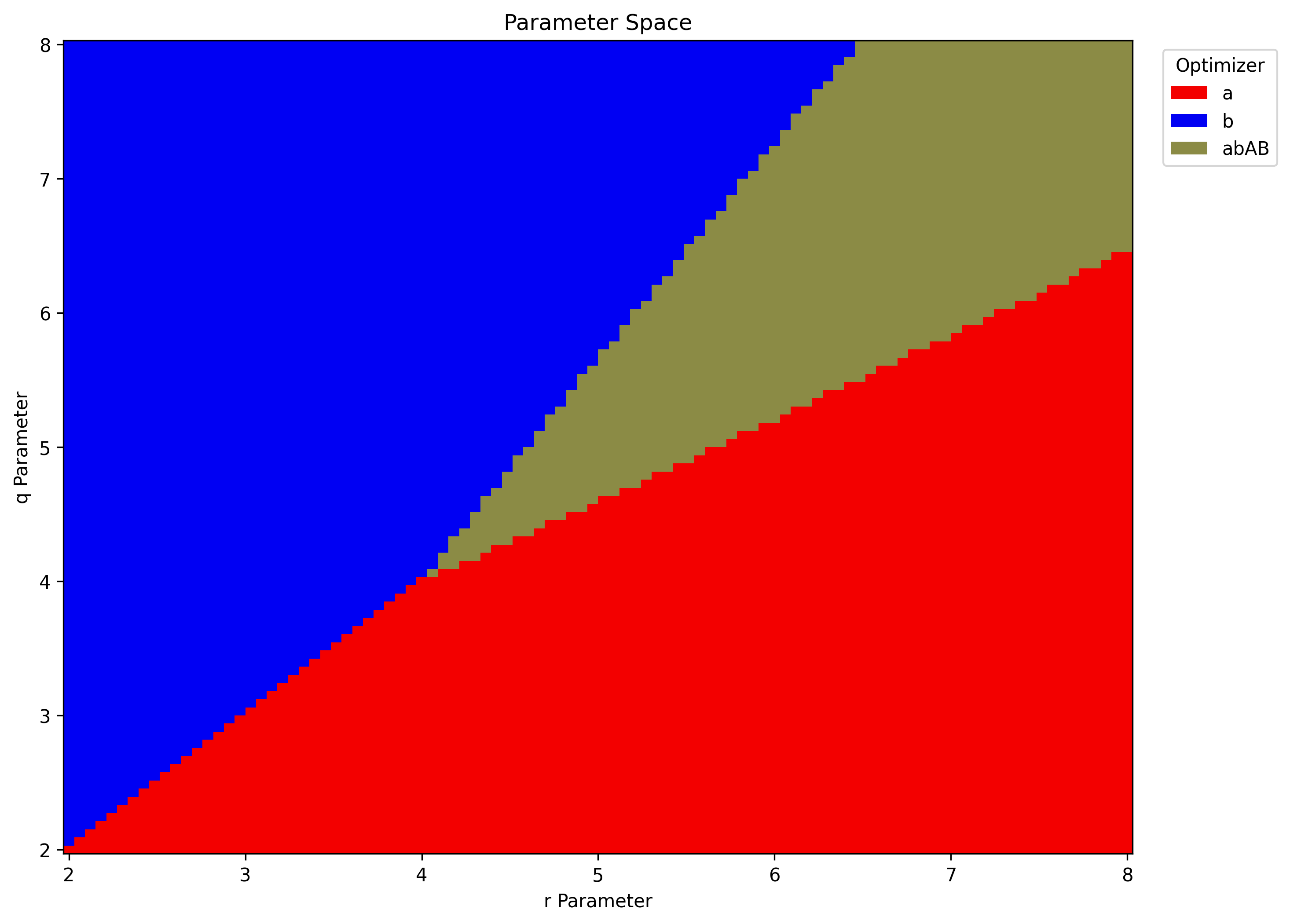}
\end{figure}

We set $n=4$ and $m=7$. In the same way we iterated over the parameter space to get an initial guess for the optimizer, we can apply our algorithm to each point. From the continuity of stretch ratios, we should see that the algorithm has difficulty certifying pairs of representations close to the boundaries of our guessed optimizer regions as there will be words with stretch ratios close to the optimizer. For each grouping $g\in F(7,4)$, we can calculate the certification expression $\beta^G(f) + \Xi(f)\cdot\beta^{\epsilon, u}$. By \autoref{main-theorem}, if every grouping $g\in F(7,4)$ has $\beta^G(f) + \Xi(f)\cdot\beta^{\epsilon, u}<0$, then we have certified our guess for the optimizer given by our preliminary testing. Below is a graph of $\max\{\beta^G(f) + \Xi(f)\cdot\beta^{\epsilon, u} \ | \ g\in F(7,4)\}$ for each pair of representations.

\begin{figure}[ht!]
    \centering
    \includegraphics[width=0.7\linewidth]{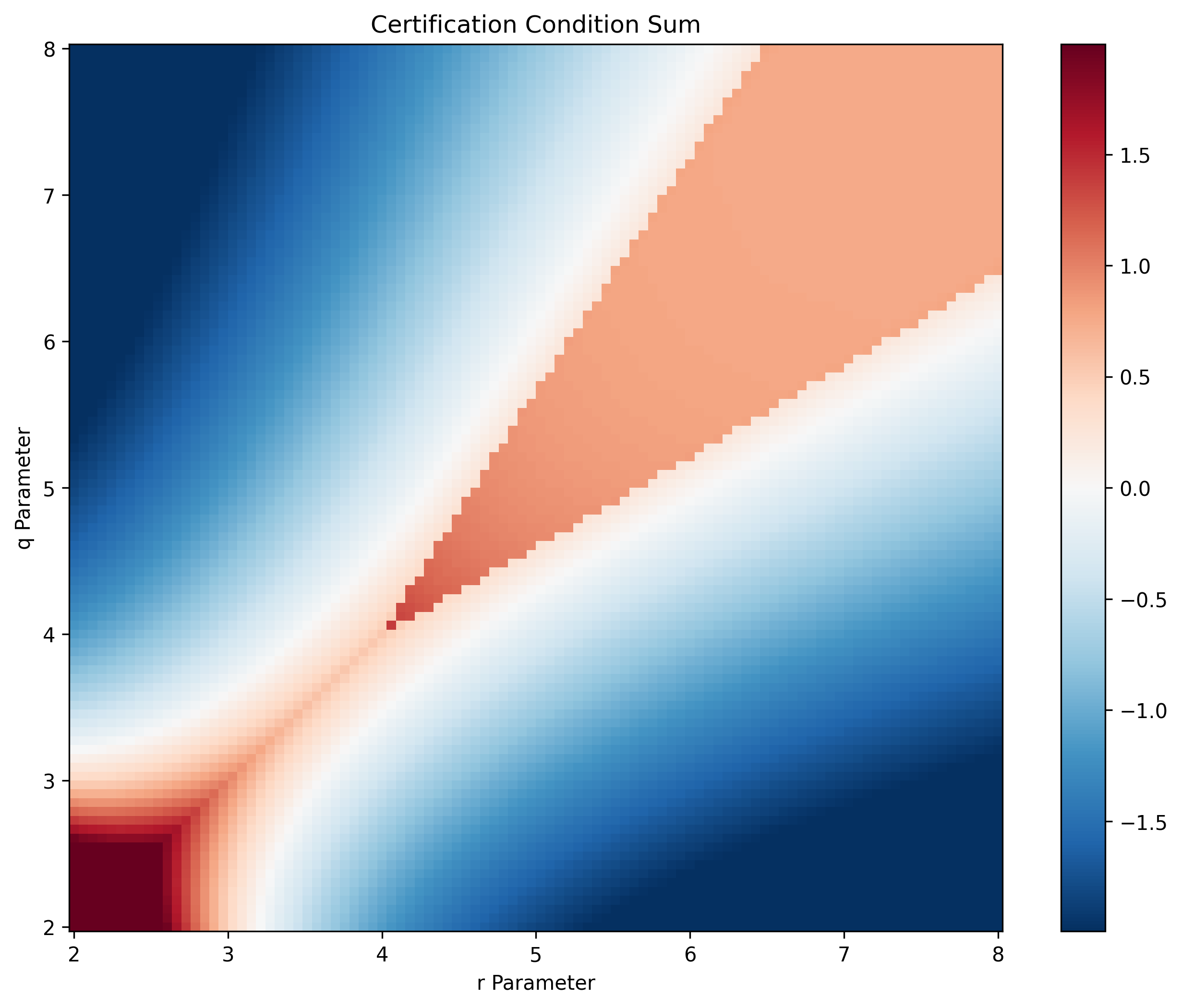}
\end{figure}

If a square is tinted blue, then the pair of representations associated to the square was certified by the algorithm. Conversely, if a square is tinted red, then the algorithm failed to certify the optimizer for our particular choice of $m,n$. In our example, there are two major reasons why a pair of representations failed to certify. One reason can be seen in the below chart where we plotted $\text{avg}\{\max L_2(p)-\min L_2(p)\} \ | \ p\in P(4)\}$ for all pair of representations.

\begin{figure}[ht!]
    \centering
    \includegraphics[width=0.7\linewidth]{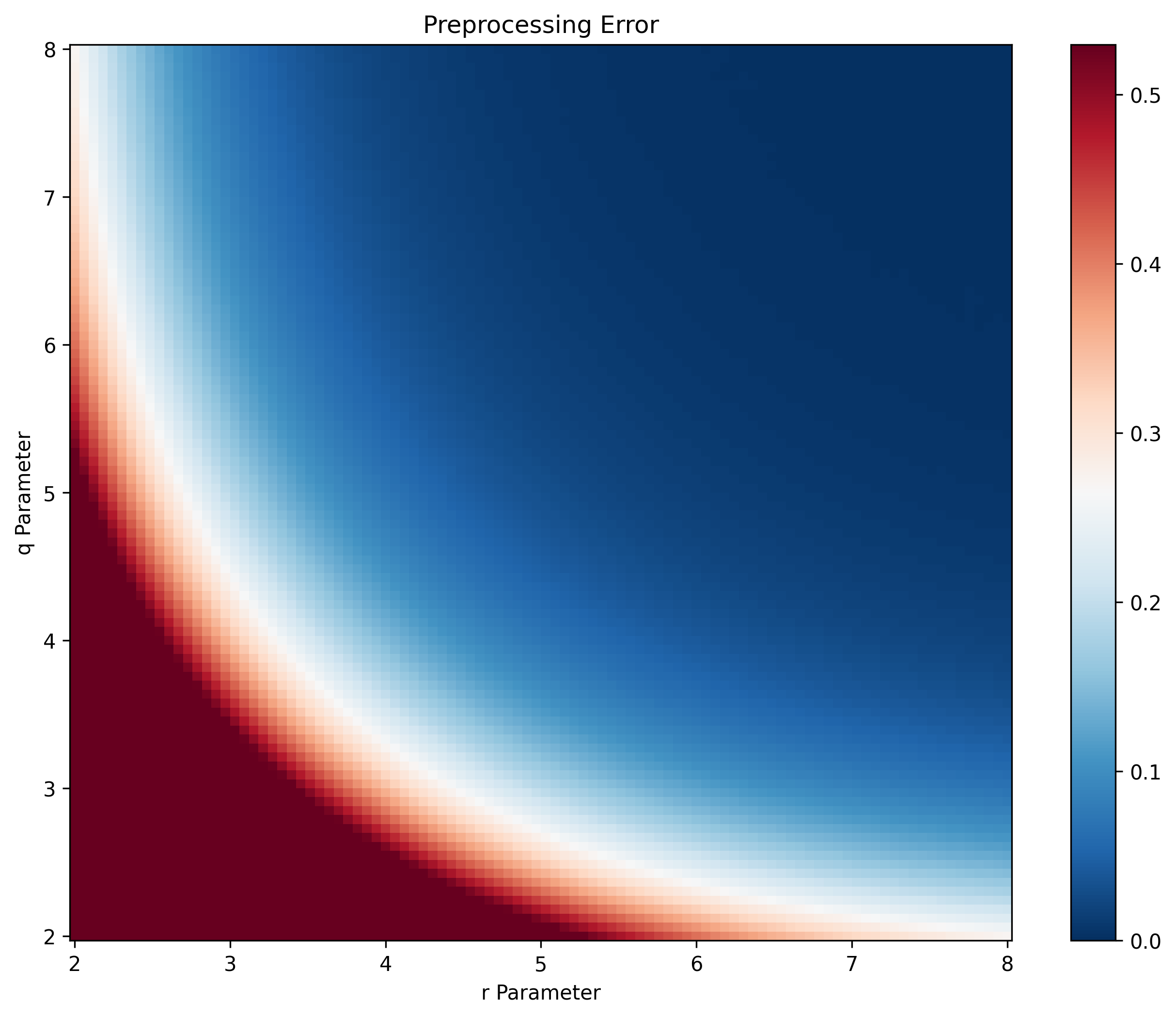}
\end{figure}

We can see that when $r_2,q_2$ are low, then $n=4$ does not give good approximations for $L_2(p)$. Thus in areas where there is a close competition for the optimizing curve, like for instance near the diagonal, the error overpowers the data and the algorithm cannot tell the optimizer has the highest stretch ratio. However, this is not the only potential difficulty. The algorithm also struggled to certify when our guess optimizer was $abAB$ even though the preprocessing error was low over this region. Furthermore, if we chart $\max\{\beta^G(f) \ | \ f\in F(7,4)\}$, we see that the $\beta^G(f)<0$ for most calculated pairs of representations in this region as shown below.

\begin{figure}[ht!]
    \centering
    \includegraphics[width=0.7\linewidth]{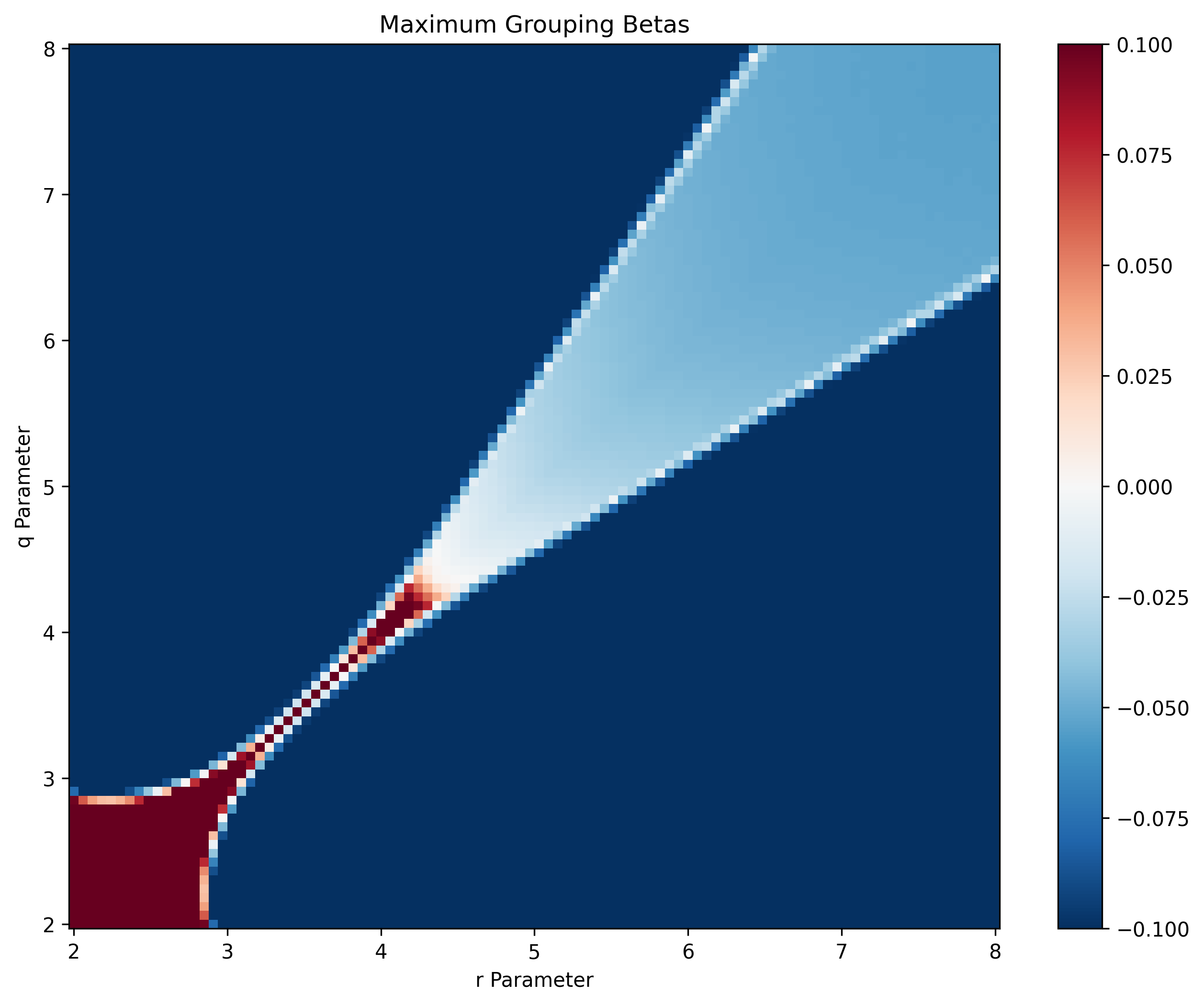}
\end{figure}

The reason why the algorithm struggled in this region comes down to $\beta^{\epsilon, u}$. We see that when the guessed optimizer switches to $abAB$, the geometry makes $\beta^{\epsilon, u}$ rise significantly. This makes cutting the optimizer down very expensive so groupings $f\in \digamma(m,n)$ that have several sections of the optimizer will have a high $\Xi(f)\cdot\beta^{\epsilon, u}$.

\begin{figure}[ht!]
    \centering
    \includegraphics[width=0.7\linewidth]{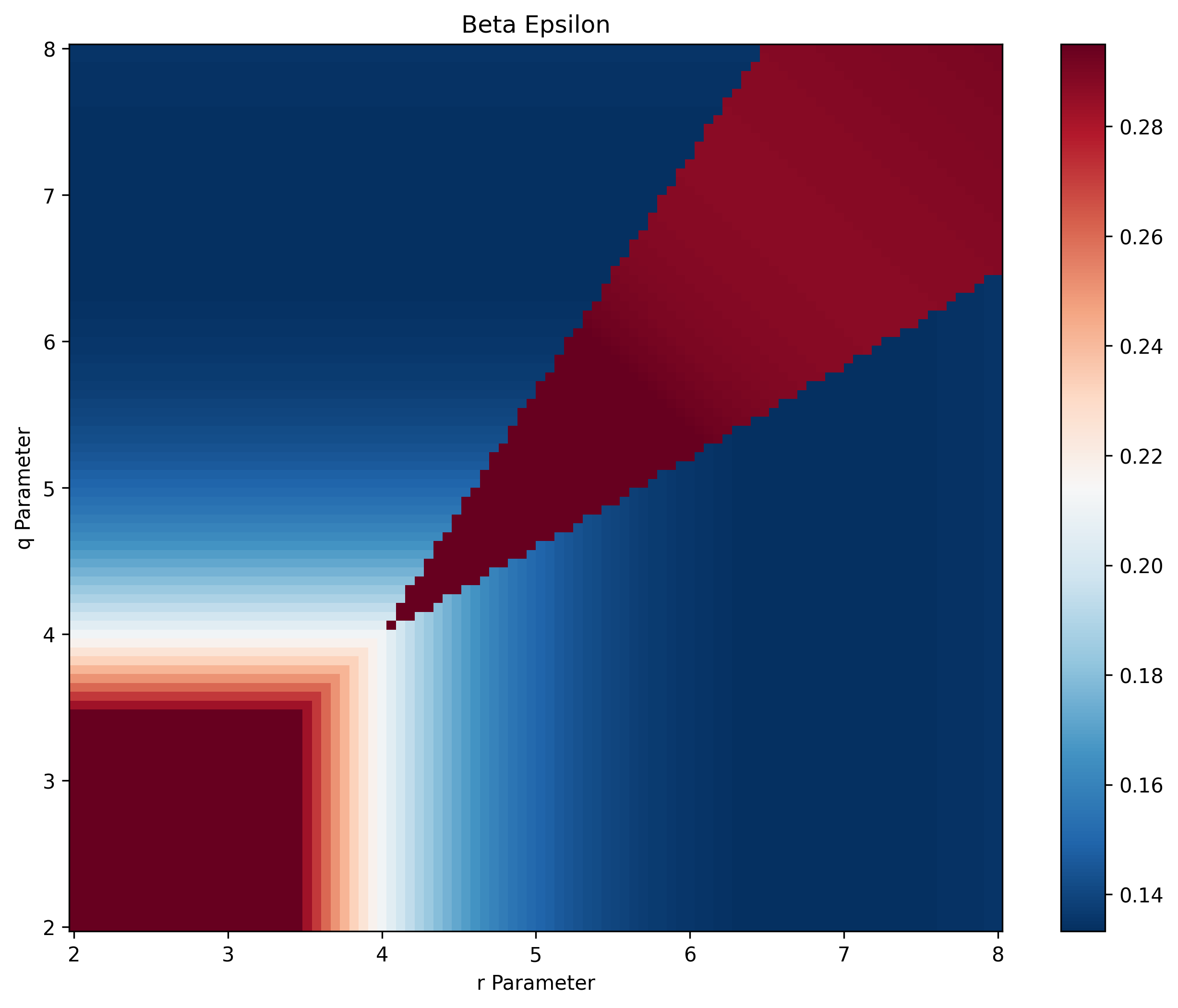}
\end{figure}

Consider the word $f=aBAbabABaBAb$. We find that when $r_2=q_2=8$, $f$ has the highest beta with $\beta^G(f)=-0.109634$. However, we find that $\beta^{\epsilon, u}=0.290893$ and $\Xi(f)=3$ so we have $\beta^G(f)+\Xi(f)\cdot\beta^{\epsilon, u}=0.763046\not<0$. Thus $f$ is one of the $24$ words that violates the certification condition. Increasing $m$ will likely not fix the problem as you could repeat permutations of the optimizer and evidently accrue positive beta. The problem is that the cutting cost $\beta^{\epsilon, u}$ is too big and prevents the computer from distinguishing between $f$ and the true optimizer $abAB$. Even though the preprocessing error is low, we must lower $\beta^{\epsilon, u}$ by increasing $n$ if we want to certify representations in this region.

\subsection{Optimizing $\beta^\epsilon$}

It is important to note that the algorithm, as written in this paper, has room for optimizations. For example, there are ways to get a better upper bound for $\beta^{\epsilon, u}$, so we could certify the optimizer region $abAB$ at $n=4,m=7$. In the pursuit of brevity, we omitted these details as they are not necessary for the theoretical understanding of the paper. However, we will now explore one optimization of $\beta^{\epsilon, u}$ as it is particularly useful for calculations.

The current formulation for $\beta^\epsilon$ relies heavily on the triangle inequality, which is a crude approximation as it does not leverage the geometry of the geodesics to get a good bound. We can use our preprocessed words to get a better estimate. Let $n,k$ be a positive even integer with $k \ | \ n$ and consider words $w,z,z'\in W$ of the form:
\[w=w_0\dots w_{k-1}\quad z=z_0\dots z_{i}w^{n/k + \alpha}\quad z'=z_0\dots z_{i}w^{n/k}\]
We have seen that \autoref{preprocessed-closing-lemma-corollary} implies
\[\beta(z)\leq \beta(z')+\alpha\cdot\beta(w)+\beta^\epsilon(w^{n/k})\]
One alternative way to do this is to leverage our preprocessed words. We write $w^{n/k}=w_0\dots w_{n-1}$. First note that:
\[V^W(z)=V^W(z_0\dots z_{i}w^{n/k + \alpha})=V^G(w_1\dots w_{n-1}z_0\dots z_{i}w_0\dots w_{n-2})+V^G(w^{n/k+\alpha})\]
\[V^W(z')=V^W(z_0\dots z_{i}w^{n/k})=V^G(w_1\dots w_{n-1}z_0\dots z_{i}w_0\dots w_{n-2})+V^G(w_0\dots w_{n-1})\]
Now consider the grouping $g=w^{\alpha}w_0\dots w_{n-2}$. It is not too hard to see that $V^G(g)=V^W(w^\alpha)$ and we get:
\[V^G(w^{n/k+\alpha})=V^G(w^{\alpha}w_0\dots w_{n-2}w_{n-1})=V^W(w^{\alpha})+V^G(w_0\dots w_{n-1})\]
We can substitute this into our original equations to get that:
\begin{align*}
    V^W(z)&=V^G(w_1\dots w_{n-1}z_0\dots z_{i}w_0\dots w_{n-2})+V^W(w^{\alpha})+V^G(w_0\dots w_{n-1})\\
    &=V^W(z')+V^W(w^{\alpha})=V^W(z')+\alpha\cdot V^W(w)
\end{align*}
Because $\beta^W(x)$ is defined as the sum of $\beta^P(p)$ over all preprocessed words $p$ contained in $x$, it follows that:
\[\beta^W(z)=\beta^W(z')+\alpha\cdot\beta^W(w)\]
This is great because $\beta^W(w)$ is a value that is acquired using the geometry of the geodesics. Thus we typically see that $\beta^W(w)$ is a much smaller bound than $\beta^\epsilon(w^{n/k})$ if $\beta^W(w)$ is even positive. However if $w$ is the optimizer, then $\beta^W(w)>0$ so our error term can be arbitrarily large by changing $\alpha$. The solution is combine both $\beta^\epsilon$ and $\beta^W(w)$. Choose $\mu$ such that $w^{n/k+\mu}$ is of even length and can be thought of as a preprocessed word. If $\alpha<\mu$ then we can just apply the argument show above to get:
\[\beta^W(z)=\beta^W(z')+\alpha\cdot\beta^W(w)\]
If $\alpha>\mu$, then we can write $z=z_0\dots z_iw^{n/k+\mu+(\alpha-\mu)}$ and \autoref{preprocessed-closing-lemma-corollary} implies:
\begin{align*}
    \beta(z)&\leq \beta(z_0\dots z_iw^{n/k+\mu})+(\alpha-\mu)\cdot\beta(w)+\beta^\epsilon(w^{n/k+\mu})\\
    &\leq \beta^W(z_0\dots z_iw^{n/k+\mu})+(\alpha-\mu)\cdot\beta(w)+\beta^\epsilon(w^{n/k+\mu})\\
    &= \beta^W(z')+\mu\cdot\beta^W(w)+(\alpha-\mu)\cdot\beta(w)+\beta^\epsilon(w^{n/k+\mu})
\end{align*}
Combining the two cases, if $\beta^W(w)>0$ then $\alpha\cdot\beta^W(w)\leq\mu\cdot\beta^W(w)$ for $\alpha\leq\mu$. Therefore, the error from the first case is always less than the error from the second case so we get that our new correction term is:
\[\beta^{\epsilon}_\mu(w^{n/k})=\mu\cdot\beta^W(w)+(\alpha-\mu)\cdot\beta(w)+\beta^\epsilon(w^{n/k+\mu})\]
where $\beta^{\epsilon}_0=\beta^\epsilon$ and if $w$ is the optimizer, then:
\[\beta^{\epsilon}_\mu(w)=\mu\cdot\beta^W(w)+\beta^\epsilon(w^{n/k+\mu})\]
Similar as before, we define $\beta^{\epsilon, u}_\mu = \max\{\beta^\epsilon_\mu(v^{n/k}) \ | \ v\in \Omega(u)\}$. As $\beta^W(w)$ is typically significantly smaller than $\beta^\epsilon(w^{n/k})$, this allows us to trade preprocessing error for triangle inequality error. Returning to the previous example when $r_2=q_2=8$, we find that:
\[\beta^{\epsilon, u}_0=\beta^{\epsilon, u}=0.290893 \qquad \beta^{\epsilon, u}_1=0.005791 \qquad \beta^{\epsilon, u}_2=0.010745\]
We see that most of the error in $\beta^{\epsilon, u}_0$ comes from the triangle inequality. Because $\beta^\epsilon$ decays exponentially then most of the error in $\beta^{\epsilon, u}_1,\beta^{\epsilon, u}_2$ is from preprocessing error. Picking the lowest correction term of the three, we can now certify representations with optimizer $abAB$ as shown below:

\begin{figure}[ht!]
    \centering
    \includegraphics[width=0.8\linewidth]{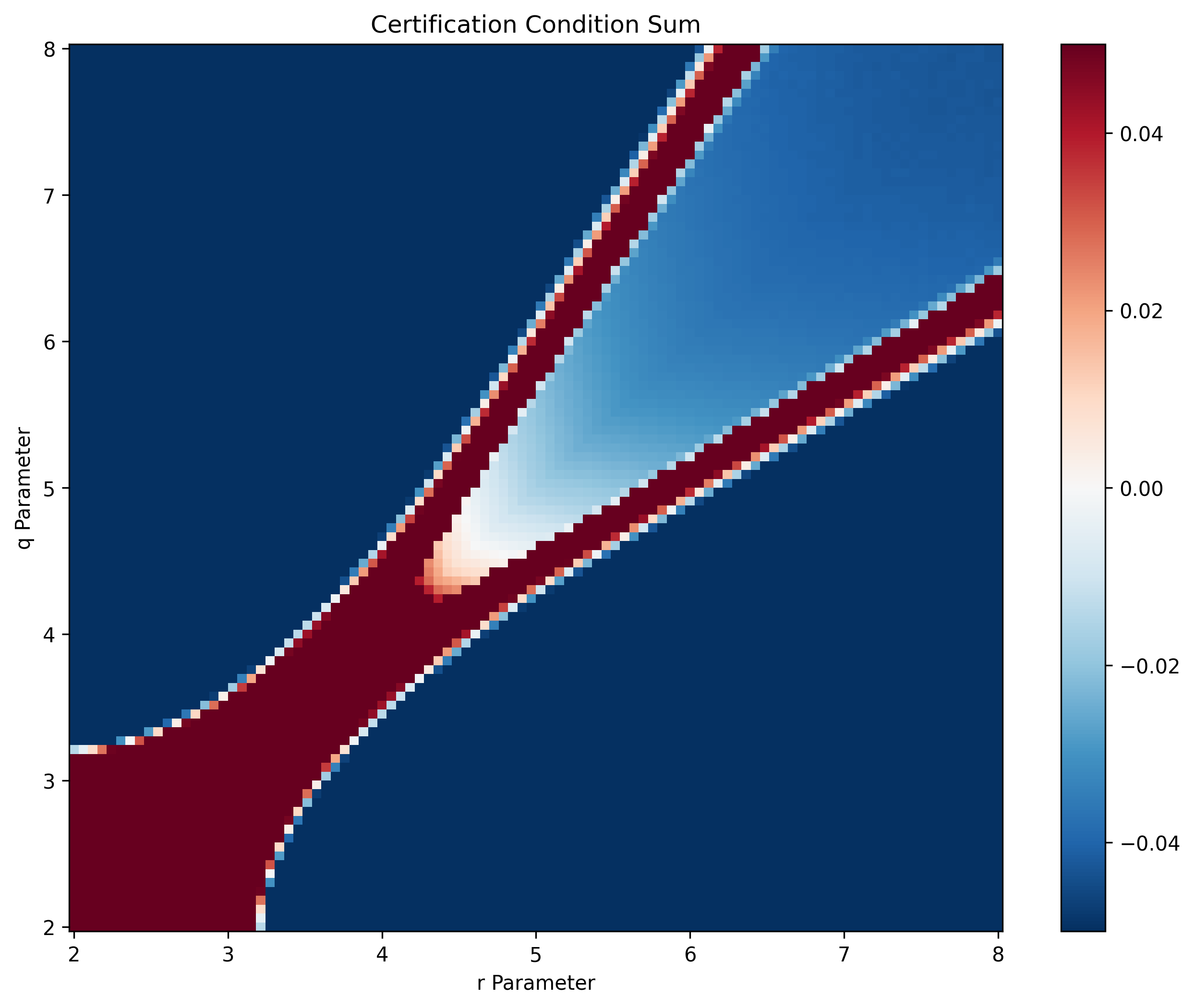}
\end{figure}

\printbibliography

\end{document}